\documentclass{article}
\usepackage{booktabs}
\usepackage{comment}
\usepackage[utf8]{inputenc}
\usepackage[table]{xcolor}

\usepackage{float}

\usepackage{enumitem}

\usepackage[numbers]{natbib}
\usepackage{arxiv}
\usepackage{float}
\usepackage[utf8]{inputenc}
\usepackage[T1]{fontenc}
\usepackage{hyperref}
\usepackage[table]{xcolor}
\usepackage{multirow}
\usepackage{url}
\usepackage{booktabs}
\usepackage{amsfonts}
\usepackage{nicefrac}
\usepackage{microtype}
\usepackage{lipsum}
\usepackage{graphicx}
\usepackage{amsmath}
\usepackage{amsthm}
\usepackage{amsthm, amsmath, amssymb}
\usepackage{hyperref}
\usepackage{mathrsfs}
\usepackage{graphicx}
\usepackage{comment}
\usepackage[normalem]{ulem}
\usepackage{booktabs}
\usepackage{graphicx}

\usepackage{subcaption}

\newtheorem{theorem}{Theorem}[section]
\newtheorem{lemma}[theorem]{Lemma}

\newtheorem{example}[theorem]{Example}

\theoremstyle{definition}

\newtheorem{Definition}[theorem]{Definition}

\newtheorem{remark}{Remark}[section]

\graphicspath{ {./images/} }

\usepackage{xcolor}
\everymath{\displaystyle}

\title{Block Schwarz methods and preconditioning strategies using Generalized locally Toeplitz tools - part II: analysis of the preconditioned matrix-sequences and numerical validation}

\author{Abdessadek Rifqui\thanks{Corresponding author}\\
	\footnotesize Vanguard Center, University Mohammed VI Polytechnic, Rabat Morocco (abdessadek.rifqui@um6p.ma)\\[10pt]
	Ahmed Ratnani\\
	\footnotesize Vanguard Center, University Mohammed VI Polytechnic, Rabat Morocco (ahmed.ratnani@um6p.ma)\\[10pt]
	Stefano Serra-Capizzano\\
	\footnotesize Department of Science and High Technology, University of Insubria, Como, Italy (s.serracapizzano@uninsubria.it)\\[-2pt]
	\footnotesize Department of Information Technology, Uppsala University, Uppsala, Sweden (stefano.serra@it.uu.se)}
\date{}

\begin{document}
\maketitle
\begin{abstract}
In a twin paper, part I with respect to the present work, a study of the additive and multiplicative Schwarz methods has been presented within the framework of domain decomposition techniques, by investigating the spectral properties of classical and restricted Schwarz preconditioning matrix-sequences, with emphasis on their convergence behavior and on the effect of transmission operators. In order to rigorously describe and analyze the convergence behavior, we have employed the theory of generalized locally Toeplitz (GLT) sequences, which provides a robust framework for studying the asymptotic spectral distribution of the discretized operators arising from Schwarz iterations.
In the current work, we focus our attention on the preconditioned matrix-sequences again with the help of the GLT theory, by giving a general criterion for having a spectral and singular value clustering at one. This allows a unified and systematic understanding of how the spectrum evolves with mesh refinement and overlap size, with respect to both classical Schwarz methods and new proposals suggested by the theory. The presented results enable the prediction of the remarkable efficiency of block additive/multiplicative Schwarz preconditioners for GLT sequences, as further illustrated through a wide choice of numerical experiments.

\end{abstract}


\section{Introduction}

Basic Finite Difference and Finite Element discretizations of partial differential equations (PDEs) in $d$-dimensional domains, $d\ge 1$, typically lead to $d$-level banded matrices, such as $d$-level tridiagonal or $d$-level pentadiagonal systems. In Isogeometric Analysis (IgA)~\cite{hughes2005}, these structures remain of $d$-level type, but they become of larger bandwidth due to the higher continuity of spline bases, resulting in large, highly structured, and spectrally rich matrices. As the spline degree \(p\) increases (\(p\)-refinement), the system matrices gain more nonzero entries per row at any of the $d$ levels, significantly increasing computational cost. This makes the design of robust and scalable solvers for high-degree spline discretizations both challenging and essential, motivating ongoing research in efficient iterative methods~\cite{Donatelli2017, Buffa2017, Sangalli2016, Collieretall,Takacs2015}. Similar remarks apply to Finite Elements of higher degree, where the bandwidth remains fixed but the scalar entries are replaced by blocks of fixed size depending on the degree and on $d$: hence we have again an increase of the structural complexity for solving the associated linear systems \cite{GSS,RymaNLAA}.

Schwarz methods play a fundamental role in solving PDEs numerically. They decompose the computational domain into subdomains and solve local problems exactly or approximately within each subdomain. In the classical Schwarz formulation, Dirichlet conditions are imposed on the artificial interfaces between subdomains~\cite{Mathew2008,Smith1996,Toselli2005, quarteroni1999domain}. Algebraic interpretations of classical Schwarz methods have been instrumental in understanding their structure and guiding extensions~\cite{Tang1992,Griebel1995,Frommer1999,Benzi2001}. In particular, additive and multiplicative Schwarz methods, as well as their corresponding preconditioners, are algebraically equivalent to block Jacobi and block Gauss--Seidel methods, respectively, with the addition of subdomain overlap.

However, the convergence analysis of the related iterative solvers show difficulties. Often the matrix-size is large, but, more interestingly, the request of robustness of the methods with respect to problem and discretization parameters implies that the convergence analysis should be done parametrically, i.e. at least with respect to the fineness parameter $h=h_n$ (or parameters in the $d$ level setting), the latter tending to zero as we require more and more accurate solutions. From a matrix-theoretic perspective, the fact that $h=h_n$ tends to zero corresponds to the fact that the matrix-size $d_n$ tends to infinity. In other words, the analysis can be framed naturally from the point of view of asymptotic linear algebra \cite{BG-book,G.Barbarino}, and in fact we are not interested to the single matrix $A_n$, but to the whole sequence of matrices \(\{A_n\}_n\) with $A_n$ of size \(d_n \times d_n\), \(d_n \to \infty\) as \(n \to \infty\).

When considering the discretization of a PDE with constant coefficients, uniform meshing, on a Cartesian domain, Dirichlet boundary conditions, we end up with $d$-level Toeplitz structures, sometimes also of block type when considering Finite Elements of high order, Isogeometric Analysis of intermediate regularity, Discontinuous Galerkin; see \cite{Barbarino2020,Barbarino2020-bis} and references therein. However, this represents a special case and the violation of any of the conditions listed above spoils the Toeplitzness of the underlying coefficient matrices.
In particular, while the change in the boundary conditions can be seen as an asymptotically low-rank correction of the Toeplitz structure, the other changes leads to matrix-sequences of non Toeplitz global structure, but still with hidden local Toeplitzness.
The theory of generalized locally Toeplitz (GLT) sequences provides a unified framework for analyzing spectral and singular value distributions of matrix-sequences with a (possibly hidden) Toeplitz-like structure, as arising in the approximation of PDEs under general conditions;
see \cite{barbarino2022systematic,Barbarino2020,Barbarino2020-bis,garoni2017generalized,garoni2018generalized} for the general theory and \cite{garoni2025introduction,glt-tutorial,garoni2019multilevel} for application oriented surveys. Such sequences naturally arise in the discretization of differential and integral equations \cite{SerraCapizzano2006,garoni2017generalized,garoni2018generalized}, and their study has led to deep connections with function spaces, spectral approximation, and operator theory~\cite{G.Barbarino}. The spectral and singular value distributions of a GLT sequence plays a central role in:
(i) assessing the spectral accuracy of discretizations~\cite{bianchi2021spectral}, (ii) verifying preservation of the average spectral gap~\cite{BianchiSerraCapizzano2018}, and
(iii) predicting eigenvalue distributions analytically~\cite{garoni2018generalized}. Moreover, GLT-based analysis enables precise convergence estimates for iterative solvers such as Krylov methods~\cite{SerraCapizzano2006, garoni2017generalized, garoni2018generalized}.
More importantly, the GLT allows one to suggest and analyze ad hoc innovative preconditioning strategies, multigrid operators, and multi-iterative methods.
In this direction a clear example is given by the design of multigrid and multi-iterative solvers for high degree Isogeometric analysis in which the preconditioned Krylov preconditioning is directly suggested by the GLT analysis \cite{Donatelli2017}; see also \cite{Takacs2015} for a complementary approach based on the study of ad hoc approximation spaces.

\ \\
\noindent
\subsubsection*{Main Contributions}
\noindent

Under the assumption that $\{A_n\}_n$ is a matrix-sequence arising from the discretization of an elliptic problem or, more generally, that $\{A_n\}_n$ may denote any block-structured matrix-sequence admitting a GLT symbol $\kappa(\mathbf{x},\boldsymbol{\theta})$, with $\kappa(\mathbf{x},\boldsymbol{\theta})$ invertible almost everywhere in its definition domain, we give the following contributions.

\begin{itemize}
\item In agreement with the relation $\{P_n\}_n\sim_{\mathrm{GLT}} \kappa(\mathbf{x},\boldsymbol{\theta})$ proven in \cite{twin}, except for the case of additive Schwarz with overlapping, we show that the preconditioned matrix-sequences associated with all the other Schwarz methods satisfy
\[
\{P_n^{-1}A_n\}_n\sim_{\mathrm{GLT}} 1,
\]
thereby providing a rigorous spectral-distribution justification for the use of the related preconditioned methods.
\item For the additive Schwarz with overlapping, we prove that $\{P_n^{-1}A_n\}_n$ admits a GLT symbol which is not the constant $1$, so that the restricted version represents a solution for recovering the GLT symbol equal to $1$ and hence the weak clustering at $1$ of the preconditioned matrix-sequence.
\item The GLT analysis provides also constructive suggestions on new variants of the previous techniques showing the same key property $\{P_n^{-1}A_n\}_n\sim_{\mathrm{GLT}} 1$ for the preconditioned matrix-sequences.
\end{itemize}
As illustrated in our work, the relation $\{P_n^{-1}A_n\}_n\sim_{\mathrm{GLT}} 1$ allows to conclude the clustering at $1$ of the singular values and also of the eigenvalues, under the additional assumption of positive definiteness of the preconditioners $P_n$ and of positive semi-definiteness of the coefficient matrices $A_n$. We remind that a theory of convergence of (preconditioned) conjugate gradients based on distribution results via potential theory can be found in \cite{superlinear-potential1,superlinear-potential2}.
Of course, outliers can be present and they can drastically deteriorate the performances of $P_n$ as preconditioner, especially if they approach the zero.
We take care of this case as well, by proving various computationally affordable strategies: in this direction we mention that this work starts to answer to new research lines indicated in \cite{GLH}.

\subsubsection*{Organization of the Work}

In Section \ref{sec2:block prec} we introduce block preconditioners which are used in the context of domain decomposition techniques.
Section~\ref{sec3:glt th} is devoted to introduce the axioms that characterize the GLT theory and other tools recently developed for block structures.

In Section~\ref{sec4:glt prec}, we analyze a family of Schwarz block preconditioners within the GLT framework. Leveraging a preliminary result on the positivity of matrix-valued GLT symbols.

Section~\ref{sec5:unified glt} presents our main results: a unified GLT-based analysis of Schwarz block preconditioners for Toeplitz and general GLT sequences. We prove that block Jacobi, block Gauss--Seidel, additive, restricted, and multiplicative Schwarz preconditioners all preserve the GLT symbol of the underlying sequence. As a consequence, the preconditioned matrices exhibit spectral clustering at \(1\), {and this is an indication of the} rapid convergence of Krylov methods. These results provide the first comprehensive GLT-theoretic justification for the effectiveness of Schwarz-type preconditioners.

In Section~\ref{sec6:num}, we present numerical experiments that validate our theoretical predictions, showing that the proposed Schwarz operators perform effectively both as standalone iterative methods and as preconditioners within Krylov solvers. Finally, Section~\ref{sec7:end} concludes the paper and discusses future research directions.

\section{Iterative methods with classical block preconditioners}\label{sec2:block prec}
The main objective of this study is to design and analyze an optimal solver based on the
domain decomposition method for the linear system
\begin{equation}
	A_n u = F,
	\label{eq:linear_system}
\end{equation}
where $A_n$ is a square matrix of size $d_n \times d_n$.

In general, the global matrix $A_n$ exhibits a block-tridiagonal structure associated with a decomposition
of the computational domain $\Omega$ into $\nu$ overlapping or non-overlapping subdomains $\Omega_1,\ldots,\Omega_\nu$, $\Omega=\cup_{i=1}^\nu \Omega_i$.
In the context of the present work we consider mainly $\Omega=[0,1]$, $\Omega_i=[\alpha_i,\beta_i]$, $\alpha_i<\beta_i$, $i=1,\ldots,\nu$.

\begin{figure}[h!]
	\centering
	\includegraphics[width=0.6\textwidth]{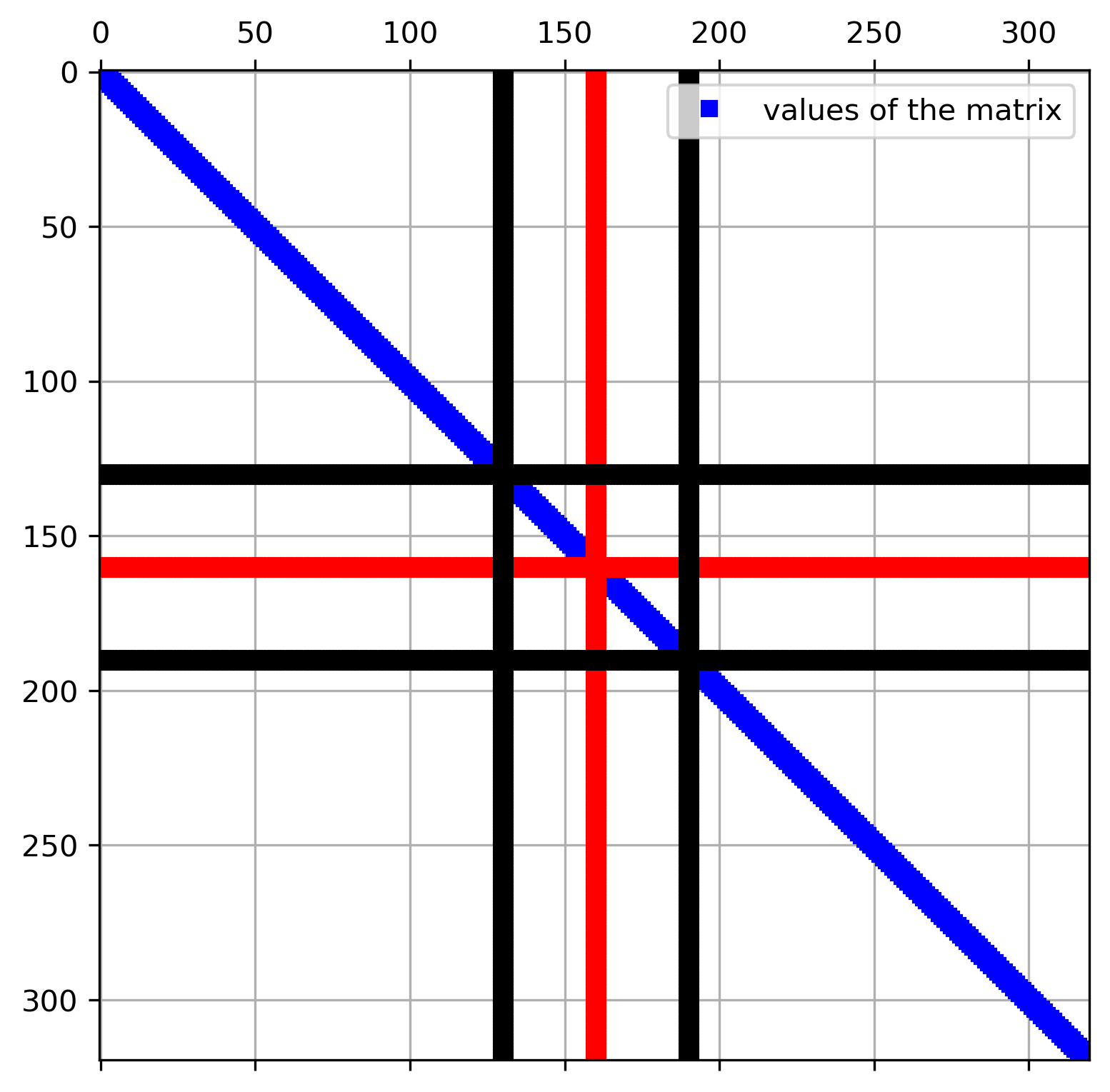}
	\caption{A $320 \times 320$ band matrix partitioned into $4 \times 4$ blocks, with block sizes ${n_1} = {n_4} = 130$ and ${n_2} = {n_3} = 30$.}
	
	\label{fig:matrix_spy}
\end{figure}

The latter decomposition leads to a block-structured linear system of the form
\begin{equation}\label{eq:general_matrix_nu}
	A_n =
	\begin{bmatrix}
		A_{11} & A_{12} & O      & \cdots & O \\
		A_{21} & A_{22} & A_{23} & \ddots & \vdots \\
		O      & A_{32} & A_{33} & \ddots & O \\
		\vdots & \ddots & \ddots & \ddots & A_{3(\nu-1),3\nu-2} \\
		O      & \cdots & O & A_{3\nu-2,3(\nu-1)} & A_{3\nu-2,3\nu-2}
	\end{bmatrix},
\end{equation}
where each block $A_{ij}$ is of dimension ${n_i} \times {n_j}$, and the total size satisfies
\[
d_n = \sum_{i=1}^{3\nu-2} {n_i}.
\]
The diagonal blocks $A_{ii}$ correspond to the discrete operators on each subdomain $\Omega_i$,
while the off-diagonal blocks $A_{i,i+1}$ and $A_{i+1,i}$ encode the coupling between neighboring overlapping or non-overlapping subdomains.
\paragraph{Particular case: $\boldsymbol{\nu = 2}$.}
For a decomposition into two overlapping subdomains, the global matrix exhibits a four-block structure:
\begin{equation}\label{MatDecom_dom}
	A_n =
	\begin{bmatrix}
		A_{11} & A_{12} & O      & O \\
		A_{21} & A_{22} & A_{23} & O \\
		O      & A_{32} & A_{33} & A_{34} \\
		O      & O      & A_{43} & A_{44}
	\end{bmatrix},
\end{equation}
where each block $A_{ij}$ has dimension {$n_i \times n_j$} for $i,j=1,\dots,4$, and
$d_n = \sum_{i=1}^{4} {n_i}= \sum_{i=1}^{2} d_{i}(n), \ \ d_1(n)=n_1+ n_2, d_2(n)=n_3+ n_4$.
This structure is typically unbalanced, with
\[
{n_1} \gg {n_2}
\quad \text{and} \quad
{n_4} \gg {n_3},
\]
reflecting large interior subdomains and comparatively small overlapping regions. In this respect the number of grid points contained in $\Omega_1$ is exactly $d_1(n)+n_3$ and those contained in $\Omega_2$ is equal to $n_2+d_2(n)$, while $n_2$ grid points belong to $S_1$, $n_3$ grid points belong to $T_{1}$ with $S_1\cup T_{1}=\Omega_1 \cap \Omega_{2}$, $S_1\cap T_1=\emptyset$; see Remark \ref{rem:non and overlap with nu subd} for the general case of $\nu$ subdomains.
The considered configuration is the one schematically illustrated in Figure~\ref{fig:matrix_spy}, which shows the sparsity pattern of the global matrix for the two-subdomain overlapping decomposition.
\begin{itemize}
	\item We first consider the following \textbf{ diagonal block} (without overlap):
	\begin{equation}\label{no overlap nu-2}
		\displaystyle
		\mathrm{BlockDiag}_{d_1(n),d_2(n)}(A_n) =
		\begin{bmatrix}
			A_{1} & O \\
			O     & A_{2}
		\end{bmatrix},
	\end{equation}
	where each block \(A_i\) is given by
	\begin{equation}\label{block2x2}
		A_1 =
		\begin{bmatrix}
			A_{11} & A_{12} \\
			A_{21} & A_{22}
		\end{bmatrix},
		\quad \text{and} \quad
		A_2 =
		\begin{bmatrix}
			A_{33} & A_{34} \\
			A_{43} & A_{44}
		\end{bmatrix},
	\end{equation}
	which are square but not necessarily of the same size. The operators $\mathrm{BlockDiag}(\cdot)$ are studied in some detail in \cite{GLH} in connection with the new class of generalized locally Hankel matrix-sequences.
	
	\vspace{1em}
	The corresponding \textbf{block Jacobi preconditioner} $P_n$ is that defined in (\ref{no overlap nu-2}) and we have
	\begin{equation}\label{BJ:block}
		P^{-1}_n = \left(P_{BJ, n}^{(\nu = 2)}(A_n) \right)^{-1}:=
		\left(\mathrm{BlockDiag}_{d_1(n),d_2(n)}(A_n)\right)^{-1} =
		\begin{bmatrix}
			A_{1}^{-1} & O \\
			O           & A_{2}^{-1}
		\end{bmatrix}
		= \sum_{j = 1}^{\nu = 2} R_j^{T} A_{j}^{-1} R_j,
	\end{equation}
	where the restriction operators are defined as
	\begin{equation}\label{resti:BJ BG}
		R_1 = [I_{d_1(n)} \quad O],
		\qquad
		R_2 = [O \quad I_{d_2(n)}],
	\end{equation}
	of respective dimensions \((n_1 + n_2) \times d_n\) and \((n_3 + n_4) \times d_n\), $d_1(n)=n_1+n_2$, $d_2(n)=n_3+n_4$.
	For each $i=1,\ldots,\nu$, the transposes \(R_i^T\) act as \textbf{prolongation operators}. The terminology is standard in the multigrid literature.
	
	\vspace{1em}
	The standard \textbf{block Jacobi iteration} using these two blocks (\(\nu=2\)) has the iteration operator
	\begin{equation}
		T_n = T_{BJ, n}^{(\nu = 2)}(A_n) := I - \left(P_{BJ, n}^{(\nu = 2)}\right)^{-1} A_n.
	\end{equation}
	For a given initial vector \(u_0\), the iterative scheme is expressed as
	\[
	u^{k+1} = T_n u^k + P^{-1}_nF,
	\qquad k = 0, 1, 2, \dots,
	\]
	and converges linearly with an asymptotic convergence factor \(\rho(T_n)\), the spectral radius of the iteration operator.
	Later, we will analyze the spectral features of the matrix-sequence $\{T_n\}$ in detail, using the GLT theory.
	
	\item Similarly, using the $\mathrm{BlockTril}(\cdot)$ operators studied in \cite{GLH}, the \textbf{block Gauss-Seidel preconditioner} (without overlap) is defined as
	\begin{eqnarray*}
		P^{-1}_n & = & \left(P_{BGS, n}^{(\nu = 2)}(A_n)\right)^{-1}:=
		\left(\mathrm{BlockTril}_{d_1(n),d_2(n)}(A_n)\right)^{-1} = \\
		& = & 	\begin{bmatrix}
			A_{1} & O \\
			A_1'  & A_{2}
		\end{bmatrix}^{-1}
		=
		\left( I - \prod_{j=\nu=2}^{1} \big(I - R_j^{T} A_{j}^{-1} R_j A_n \big) \right) A_n^{-1},
	\end{eqnarray*}
	where the coupling block \(A_1'\) is given by
	\[
	A_1' =
	\begin{bmatrix}
		O & A_{32} \\
		O & O
	\end{bmatrix},
	\]
	and the blocks \(A_1\), \(A_2\) as well as the restriction operators \(R_1\) and \(R_2\) are the same as in the previous block Jacobi definition.
	Again, the standard \textbf{block Gauss-Seidel iteration} using these two blocks (\(\nu=2\)) has the iteration operator
	\begin{equation}
		T_n = T_{BGS, n}^{(\nu = 2)} (A_n):= I - \left(P_{BGS, n}^{(\nu = 2)}\right)^{-1} A_n = \prod_{j=\nu=2}^{1} \big(I - R_j^{T} A_{j}^{-1} R_j A_n\big) .
	\end{equation}
	\item Consider now the same blocks \eqref{block2x2} with overlap. Using the same notation, the blocks with overlap can be written as
	\begin{equation}\label{block Schwarz}
		A_1 =
		\begin{bmatrix}
			A_{11} & A_{12} & O \\
			A_{21} & A_{22} & A_{23} \\
			O      & A_{32} & A_{33}
		\end{bmatrix},
		\quad \text{and} \quad
		A_2 =
		\begin{bmatrix}
			A_{22} & A_{23} & O \\
			A_{32} & A_{33} & A_{34} \\
			O      & A_{43} & A_{44}
		\end{bmatrix}.
	\end{equation}
	
	The corresponding restriction operators are
	\begin{equation}\label{eq:restriction}
		R_1 = [I_{d_1(n)+n_3} \quad O],
		\qquad
		R_2 = [O \quad I_{n_2+d_2(n)}],
	\end{equation}
	
	with respective dimensions \((n_1 + n_2 + n_3) \times d_n\) and \((n_2 + n_3 + n_4) \times d_n\).
	
	Using this notation, the \textbf{block additive} and \textbf{block multiplicative Schwarz preconditioners} are defined as
	\begin{equation}\label{eq:add_mul_pre}
		\left(P_{BAS, n}^{(\nu = 2)} (A_n)\right)^{-1}:= \sum_{j=1}^{\nu = 2} R_j^{T} A_{j}^{-1} R_j,
		\qquad
		\left(P_{BMS, n}^{(\nu = 2)}(A_n)\right)^{-1} :=
		\left( I - \prod_{j=\nu=2}^{1} \big(I - R_j^{T} A_{j}^{-1} R_j A_n \big) \right) A_n^{-1},
	\end{equation}
	respectively.
	
	\begin{remark}\label{rem:no overlap ie BJ-BGS}
		Comparing these blocks, one concludes that the classical Schwarz preconditioners can be regarded as a generalization of \textbf{block Jacobi} or \textbf{block Gauss-Seidel} preconditioners, with the addition of overlap. In Section \ref{sec4:glt prec}, when considering the theoretical analysis, we show how to interpret the overlapping case in terms of a combination of several \textbf{block Jacobi} or \textbf{block Gauss-Seidel} preconditioners, respectively, acting simultaneously: this is the key for using the GLT theoretical machinery in our setting.
	\end{remark}
	
	\item From the explicit expression of the preconditioners \eqref{eq:add_mul_pre}, one can explicitly write the iteration operators for the additive and multiplicative Schwarz methods as
	\begin{align}\label{add_mul_pre}
		T_{\text{BAS}, n}^{(\nu = 2)}(A_n) &= I - \sum_{i=1}^{2} R_i^T A_i^{-1} R_i A_n, \\ \label{mul_pre_only}
		T_{\text{BMS}, n}^{(\nu = 2)} (A_n) &= \prod_{i=2}^{1} \left(I - R_i^T A_i^{-1} R_i A_n\right),
	\end{align}
	respectively.
	
	The additive Schwarz iteration (with overlap) associated with the operator $T_{\text{BAS}, n}^{\nu=2}$ is \textbf{not convergent}{: for overlapping subdomains it holds that $I \le \sum_{i=1}^{2} R_i^T R_i \le 2I$, with constants that cannot be improved, and in fact every canonical vector $e_j$ with $j$ in the overlap satisfies $T_{\text{BAS}, n}^{(\nu=2)}(A_n)\,e_j=-e_j$, so that $\rho\big(T_{\text{BAS}, n}^{(\nu=2)}(A_n)\big)\ge 1$; see Remark~\ref{rem:BAS regimes}.} To address this, one commonly introduces a relaxation parameter $0 < \gamma < 1$. However, an alternative approach is provided by the \textbf{restricted additive Schwarz (RAS)} method \cite{GanderRas, CaiSarkis1999, frommer2001algebraic}.
	In the theoretical section we will show the GLT theory gives an explanation on the reason why one should expect that RAS is faster than the additive Schwarz method with relaxation parameter $\gamma$.

	The RAS method uses the local solvers with overlap, employing the standard restriction operators $R_i$, but uses \emph{prolongation operators without overlap} $\tilde{R}_i^T$, defined as
	\begin{equation}
		\widetilde{R}_1 =
		\begin{bmatrix}
			I_{d_1(n)} & O \\
			O & O
		\end{bmatrix},
		\qquad
		\widetilde{R}_2 =
		\begin{bmatrix}
			O & O \\
			O & I_{d_2(n)}
		\end{bmatrix},
		\label{eq:restricted-operators}
	\end{equation}
	which have the same dimensions as those of $R_i$ in \eqref{eq:restriction}, $i=1,2$. Here, the identity in $ \widetilde{R}_1$ is of order $d_1(n)= n_1+ n_2$, and in $ \widetilde{R}_2$ of order $d_2(n)=n_3 + n_4$. These operators select only the variables without overlap, so that $\sum_{i}\widetilde{R}_i^T R_i = I$, eliminating double counting of variables in the overlap. Under certain assumptions, there is no need for a relaxation parameter to ensure convergence. With this notation, the RAS iteration operator is
	\begin{equation}\label{eq:T_Ras}
		T_{\text{BRAS}, n}^{(\nu = 2)}(A_n) = I - \sum_{i=1}^{\nu=2}  \widetilde{R}_i^T A_i^{-1} R_i A_n.
	\end{equation}
	
	Similarly, the \textbf{restricted multiplicative Schwarz (RMS)} \cite{nabben2002convergence} iteration operator is defined as
	\begin{equation}
		T_{\text{BRMS}, n}^{(\nu = 2)}(A_n) = \prod_{i=\nu=2}^{1} \left(I -  \widetilde{R}_i^T A_i^{-1} R_i A_n\right)
		= \left(I -  \widetilde{R}_2^T A_2^{-1} R_2 A_n\right)\left(I -  \widetilde{R}_1^T A_1^{-1} R_1 A_n \right).
	\end{equation}
\end{itemize}

\begin{remark}\label{rem:no need restriction in multiplicative}
	{For} the multiplicative Schwarz {method,} the use of $\tilde{R}_i^T$ is not strictly necessary to avoid double counting; the RMS method is included here for completeness; see Theorem \ref{overlapping theorem - positive-M} for the related analysis.
\end{remark}

\begin{remark}\label{rem:non and overlap with nu subd}
	By recalling the setting at beginning of Section \ref{sec2:block prec}, the general case of $\nu$ non-overlapping subdomains $\Omega_1,\ldots,\Omega_\nu$, $[0,1]=\Omega=\cup_{i=1}^\nu \Omega_i$, $\Omega_i=[\alpha_i,\beta_i]$, $\alpha_i<\beta_i$, $i=1,\ldots,{\nu}$, is described by the conditions $\beta_i=\alpha_{i+1}$, $i=1,\ldots,{\nu-1}$.
	The general case of $\nu$ overlapping subdomains is described by the conditions $\alpha_i<\alpha_{i+1}$ and $\beta_i<\beta_{i+1}$, $i=1,\ldots,\nu-1$ - (this ensures that a subdomain is not a subset of another) - and there exists $j$ such that $\alpha_{j+1}<\beta_j$: the set of the indices $j\in \{1,\ldots,\nu-1\}$ such that $\alpha_{j+1}<\beta_j$ is called ${\cal OV}$. Furthermore we require $\beta_i < \alpha_{i+2}$, $i=1,\ldots,\nu-2$; otherwise the set $\Omega_{i+1} \subset \Omega_i \cup \Omega_{i+2}$ would be redundant.
	When we write that there is overlapping we mean that $\#{\cal OV}\ge 1$; conversely, $\#{\cal OV}=0$ if and only if there is no overlapping.
	
	In addition, we denote by $a_i$ the characteristic function defined on $[0,1]$ of the domain $\Omega_i=[\alpha_i,\beta_i]$, $i=1,\ldots,
	\nu$. In the case of overlapping, it is also useful to define the sets $S_i, T_{i}$ with $S_i\cup T_{i}=\Omega_i \cap \Omega_{i+1}$, $S_i\cap T_i=\emptyset$, where the sets $\Omega_i$, $S_i$, $T_i$  contain $d_i(n)+n_{3i-4}+n_{3i}$ grid points, $n_{3i-1}$ grid points, {$n_{3i}$} grid points respectively, $i=1,\ldots, \nu-1$, with the convention that $n_j=0$ if $j\le 0$ or $j\ge 3\nu+1$. {When the partition $(n_1(n),\ldots,n_{3\nu-2}(n))$ depends on $n$, in the asymptotic analysis the sets $\Omega_i$, $S_i$, $T_i$ and the functions $a_i$ refer to the limit sets determined by the proportions $\omega_j=\lim_{n\to\infty}n_j(n)/d_n$, $j=1,\ldots,3\nu-2$; see Remark~\ref{rem:BAS regimes} and \cite[Theorem~7.3]{GRS2026}.}
	
	The latter precise setting allows to describe the general RAS and RMS iteration operators as
	\begin{equation}
		T_{\text{BRAS}, n}^{(\nu)}(A_n) = I - \sum_{i=1}^{\nu}  \widehat{R}_i^T A_i^{-1} R_i A_n
	\end{equation}
	and
	\begin{equation}
		T_{\text{BRMS}, n}^{(\nu)}(A_n) = \prod_{i=\nu}^{1} \left(I -  \widehat{R}_i^T A_i^{-1} R_i A_n\right),
	\end{equation}
	$\widehat{R}_i=\widetilde{R}_i$ if $i\in {\cal OV}$ and $\widehat{R}_i={R}_i$ if $i\notin {\cal OV}$.
\end{remark}

\begin{remark}\label{rem:symmetric restrictions}
	When a real symmetric (or Hermitian) problem is considered, it is a good numerical choice to preserve the real symmetry (or the Hermitian character) in the design of a preconditioner. In this spirit, the symmetrized version of the RAS iteration matrices is defined as
	\begin{equation}
		T_{\text{BRAS-sym}, n}^{(\nu)}(A_n) = I - \sum_{i=1}^{\nu}  \widehat{R}_i^T A_i^{-1} \widehat{R}_i A_n,
	\end{equation}
	with $\widehat{R}_i=D_i{R}_i$ such that $\sum_{i=1}^{\nu} \widehat{R}_i^T{R_i}$ is the identity and $D_i$ are diagonal.
	Unfortunately, by considering the corresponding expression $\prod_{i=\nu}^{1} \left(I -  \widehat{R}_i^T A_i^{-1} \widehat{R}_i A_n\right)$, we obtain a variation of the RMS iteration matrices which are still non-symmetric, while the formulation
	\begin{equation}
		T_{\text{BRMS-sym}, n}^{(\nu)}(A_n) = T^TT, \ \ \ \ T=T_{\text{BRMS}, n}^{(\nu)}(A_n)
	\end{equation}
	is.
	
	In all the previous reasoning, in order to apply the GLT theory, the diagonal weight matrices $D_i$, $i=1,\ldots,\nu$, are chosen as diagonal sampling matrices; see Section \ref{sec3:glt th}.
	
\end{remark}

\section{Overview of the Theory of GLT Sequences}\label{sec3:glt th}

In the present section, we provide a concise overview of the main tool that we use in this paper, i.e., the theory of GLT matrix-sequences, which is instrumental in analyzing the spectral distribution of additive and multiplicative Schwarz methods and their variants, including the restricted versions. For brevity, we present only the results that are directly needed in this work. For readers new to the subject, we refer to \cite{glt-tutorial,garoni2019multilevel,garoni2025introduction}, while more advanced treatments can be found in \cite{barbarino2022systematic,Barbarino2022, Barbarino2020,Barbarino2020-bis,garoni2017generalized, garoni2018generalized}.

We remind that GLT matrix-sequences in their various degrees of generality
($r$-block, $d$-level, reduced) virtually contain any approximation of (systems of) integral equations, partial and fractional differential equations, via local numerical methods also with nonsmooth variable coefficients and either irregular bounded or moving or unbounded domains/manifolds. Here for local numerical methods we mean Finite Volumes, Finite Differences, Finite Elements, Isogeometric Analysis, etc and with the only restriction that the gridding can be approximated by a graded mesh;
see \cite{gacs,Barbarino2020-bis,graded meshes on nonrect,Donatelli2017,doro,dumbser,garoni2018generalized,glt-ratnani,RymaNLAA} and references therein for several examples. As a further observation, we mention that all the examples considered in Section \ref{sec6:num} lead to GLT matrix-sequences.
\\
\\
\textbf{Singular Value and Spectral Distribution of a Sequence of Matrices.}
Let \(\mu_k\) denote the Lebesgue measure on \(\mathbb{R}^k\). Throughout this paper, standard terminology from measure theory (such as "measurable set", "measurable function", "almost everywhere (a.e)", etc.) always refers to the Lebesgue measure. A matrix-valued function
\[
f : D \subset \mathbb{R}^k \longrightarrow \mathbb{C}^{s \times s}
\]
is said to be measurable (respectively, continuous, continuous a.e., in \(\mathbb{L}^{1}(D)\), etc.) if each of its components
\[
f_{ij} : D \longrightarrow \mathbb{C}, \quad i,j = 1, \dots, s,
\]
is measurable (respectively, continuous, continuous a.e., in \(\mathbb{L}^{1}(D)\), etc.). For every \(x, y \in \mathbb{R}\), define \(x \wedge y = \min(x, y)\). We denote by \(C_c(\mathbb{C})\) (respectively, \(C_c(\mathbb{R})\)) the space of {continuous} complex-valued (respectively, real-valued) functions with compact support. The singular values of a matrix \(A \in \mathbb{C}^{m \times n}\) are denoted by \(\sigma_i(A)\), \(i = 1, \ldots, m \wedge n\), and the eigenvalues of a matrix \(A \in \mathbb{C}^{m \times m}\) are denoted by \(\lambda_i(A)\), \(i = 1, \dots, m\). The spectrum of a matrix \(A \in \mathbb{C}^{m \times m}\) is denoted by \(\Lambda(A)\). By definition, a sequence of matrices is a sequence of the form \(\{A_n\}_n\), where \(n\) varies over an infinite subset of \(\mathbb{N}\), and each \(A_n\) is of size \(d_n \times e_n\) with both \(d_n\) and \(e_n\) tending to \(\infty\) as \(n \to \infty\).

\begin{Definition}[\textbf{Singular value and spectral distribution of a sequence of matrices\label{def:singular_spectral_distribution}}]
	\leavevmode
	\begin{itemize}
		\item Let $\{A_n\}_n$ be a sequence of matrices with $A_n$ of size $d_n \times e_n$, and let
		$f : D \subset \mathbb{R}^k \to \mathbb{C}^{s \times t}$ be measurable with
		$0 < \mu_k(D) < \infty$.
		
		We say that $\{A_n\}_n$ has a \emph{singular value distribution} described by $f$, and we write
		\[
		\{A_n\}_n \sim_{\sigma} f,
		\]
		if
		\[
		\lim_{n \to \infty}
		\frac{1}{d_n \wedge e_n}
		\sum_{i=1}^{d_n \wedge e_n}
		F\big(\sigma_i(A_n)\big)
		=
		\frac{1}{\mu_k(D)}
		\int_D
		\left(
		\frac{1}{s \wedge t}
		\sum_{i=1}^{s \wedge t}
		F\big(\sigma_i(f(x))\big)
		\right)
		dx,
		\quad \forall\, F \in C_c(\mathbb{R}).
		\]
		
		\item Let $\{A_n\}_n$ be a sequence of square matrices with $A_n$ of size $d_n \times d_n$, and let
		$f : D \subset \mathbb{R}^k \to \mathbb{C}^{s \times s}$ be measurable with
		$0 < \mu_k(D) < \infty$.
		
		We say that $\{A_n\}_n$ has a \emph{spectral (or eigenvalue) distribution} described by $f$, and we write
		\[
		\{A_n\}_n \sim_{\lambda} f,
		\]
		if
		\[
		\lim_{n \to \infty}
		\frac{1}{d_n}
		\sum_{i=1}^{d_n}
		F\big(\lambda_i(A_n)\big)
		=
		\frac{1}{\mu_k(D)}
		\int_D
		\left(
		\frac{1}{s}
		\sum_{i=1}^{s}
		F\big(\lambda_i(f(x))\big)
		\right)
		dx,
		\quad \forall\, F \in C_c(\mathbb{C}).
		\]
	\end{itemize}
\end{Definition}

For the well-posedness of {Definition~\ref{def:singular_spectral_distribution}}, we require the following lemma.

\begin{lemma} [\cite{Barbarino2020}, Lemma 2.1]
	Let $f : D \subseteq \mathbb{R}^k \to \mathbb{C}^{s \times s}$ be a measurable function, and
	let $g : \mathbb{C}^s \to \mathbb{C}$ be continuous and symmetric in its $s$ arguments,
	that is,
	\[
	g(\lambda_1, \ldots, \lambda_s) = g(\lambda_{\rho(1)}, \ldots, \lambda_{\rho(s)})
	\quad \text{for all permutations } \rho \text{ of } \{1, \ldots, {s}\}.
	\]
	Then, the mapping
	\[
	x \mapsto g\big(\lambda_1(f(x)), \ldots, \lambda_s(f(x))\big)
	\]
	is well-defined (independently of the ordering of the eigenvalues of $f(x)$) and measurable.
	
	As a consequence:
	\begin{itemize}
		\item the mapping $x \mapsto g\big(\sigma_1(f(x)), \ldots, \sigma_s(f(x))\big)$ is measurable;
		\item for every continuous function $F : \mathbb{C} \to \mathbb{C}$, the mappings
		\[
		x \mapsto \sum_{i=1}^s F\big(\lambda_i(f(x))\big)
		\quad \text{and} \quad
		x \mapsto \sum_{i=1}^s F\big(\sigma_i(f(x))\big)
		\]
		are measurable;
		\item for all $p \in [1, \infty]$, the mapping $x \mapsto \|f(x)\|_p$ is measurable.
	\end{itemize}
\end{lemma}

\begin{lemma}\label{set-bar}
	
	Let $\{A_n\}_n$ be a sequence of square matrices and let $f : D \subset \mathbb{R}^k \to \mathbb{C}^{s \times s}$ be measurable with $0 < \mu_k(D) < \infty$. If $\{A_n\}_n \sim_\lambda f$ and $\Lambda(A_n)$ is contained in $S \subset \mathbb{C}$ for all $n$, then
	$
	\Lambda(f) \subset \bar{S} \; \text{a.e.}
	$
\end{lemma}
\begin{proof}
	See Lemma 2.3 and Corollary 2.15 in \cite{Barbarino2020}.
\end{proof}

\textbf{Informal meaning of the singular value and eigenvalue distribution {in Definition~\ref{def:singular_spectral_distribution}}.}
Assume that $f$ admits $s$ eigenvalue functions $\lambda_i(f(x))$, $i = 1, \ldots, s$,
which are continuous almost everywhere on $D$.
Then, the eigenvalues of $A_n$, except possibly for $o(d_n)$ outliers,
can be partitioned into $s$ subsets of approximately equal cardinality.
For sufficiently large $n$, the eigenvalues in the $i$-th subset
are approximately equal to the samples of the $i$-th eigenvalue function
$\lambda_i(f(x))$ evaluated on a uniform grid over the domain $D$, $i=1,\ldots,s$.

For example:
\begin{itemize}
	\item If $k = 1$, $d_n = n s$, $f$ is continuous, $D = [a, b]$, and assuming there are no outliers, then
	the eigenvalues of $A_n$ are approximately given by
	\[
	\lambda_i\!\left(f\!\left(a + \frac{j(b-a)}{n}\right)\right),
	\qquad j = 1, \ldots, n, \quad i = 1, \ldots, s,
	\]
	for sufficiently large $n$.
	
	\item If $k = 2$, $d_n = n^2 s$, $f$ is continuous, $D = [a, b] \times [c, d]$,
	and assuming there are no outliers, then the eigenvalues of $A_n$ are approximately given by
	\[
	\lambda_i\!\left(
	f\!\left(
	a + \frac{j_1(b - a)}{n},\,
	c + \frac{j_2(d - c)}{n}
	\right)\right),
	\qquad j_1, j_2 = 1, \ldots, n, \quad i = 1, \ldots, s,
	\]
	for sufficiently large $n$.
\end{itemize}

The same interpretation extends naturally to higher dimensions, $k \ge 3$, and to more general domains $D$ with $\mu_k(D)\in (0,\infty)$: of course for more general domains $D$ we have to compare with uniform samplings and hence we necessarily need that $D$ is measurable according to Peano-Jordan i.e. its characteristic function is Riemann integrable; see e.g. \cite[pp. 398--399]{SerraCapizzano2003}.
An entirely analogous reasoning applies to the singular value distribution as well.

It is worth mentioning that after preconditioning the main goal is to obtain an asymptotic spectral distribution of the preconditioned matrix-sequence  $\{P_n^{-1}A_n\}_n$ as $1$, since this is an indication of the good performance of the related preconditioned Krylov solver; see Theorem \ref{th:classtring} and Remark \ref{rem:iterpretations}. Of course the number of the outliers and their asymptotic behavior have to be estimated and this is often a further difficult task.

\textbf{Zero-distributed sequences.}
A \emph{zero-distributed sequence} is a sequence of matrices $\{Z_n\}_n$ such that
$\{Z_n\}_n \sim_\sigma 0$, i.e.,
\[
\lim_{n \to \infty} \frac{1}{d_n \wedge e_n}
\sum_{i=1}^{d_n \wedge e_n} F\big(\sigma_i(Z_n)\big) = F(0),
\quad \forall F \in C_c(\mathbb{R}),
\]
where $d_n \times e_n$ is the size of $Z_n$.

\textbf{Toeplitz sequences.}
Let $f : [-\pi, \pi] \to \mathbb{C}^{s \times s}$ be a function in $L^1([-\pi, \pi])$.
Its Fourier coefficients $\{f_k\}_{k \in \mathbb{Z}}$ are defined by
\begin{equation}\label{eq:fourier_coeff}
	f_k = \frac{1}{2\pi} \int_{-\pi}^{\pi} f(\theta) e^{-ik\theta} \, d\theta \in \mathbb{C}^{s \times s},
	\quad k \in \mathbb{Z},
\end{equation}
where the integrals are computed componentwise.

The $n$-th (block) Toeplitz matrix generated by $f$ is the $ns \times ns$ matrix
$T_n(f)$ defined as
\[
T_n(f) = [f_{i-j}]_{i,j=1}^n.
\]

Any sequence of matrices of the form $\{T_{d_n}(f)\}_n$, with $d_n \to \infty$ and
$f : [-\pi, \pi] \to \mathbb{C}^{s \times s}$ in $L^1([-\pi, \pi])$, is referred to as
a \emph{(block) Toeplitz sequence} generated by $f$.

\textbf{Sequences of diagonal sampling matrices.}
Let $a : [0, 1] \to \mathbb{C}^{s \times s}$.
The $n$-th (block) diagonal sampling matrix generated by $a$ is the $ns \times ns$
(block) diagonal matrix $D_n(a)$ defined as
\[
D_n(a) = \operatorname{diag}\big(\{a(i/n)\}_{i=1}^n\big).
\]
Any sequence of matrices of the form $\{D_{d_n}(a)\}_n$, with $d_n \to \infty$ and
$a : [0, 1] \to \mathbb{C}^{s \times s}$, is referred to as a \emph{sequence of (block) diagonal sampling matrices generated by $a$}.

The construction of the GLT sequences is based on the notion of approximating class of sequences. Recently, this notion has been revisited in order to handle in a natural way also the case of approximations of PDEs on either moving or unbounded domains; see \cite{gacs}.

\textbf{GLT Sequences.} In the current section, we collect the properties of GLT sequences that are needed in this paper.
Throughout this paper, we denote by $I_s$ the $s \times s$ identity matrix.

Before formulating these properties, we introduce some notation and terminology.

Throughout this paper, we denote by $O_{s,t}$ the $s \times {t}$ zero matrix. The matrix $O_{s,s}$ is denoted by $O_s$.
If the size is clear from the context, we often write $O$ instead of $O_{s,t}$ or $O_s$. If $A$ is a matrix, we denote by $A^\dagger$ the Moore--Penrose pseudoinverse of $A$.
For our purposes, it is relevant that $A^\dagger = A^{-1}$ whenever $A$ is invertible. For more details on the pseudoinverse, see \cite{Golub2013}. When $A$ is singular, as in \cite{frommer_nabben_szyld_2008,nabben_szyld_2007}, our framework remains valid provided that the associated GLT symbol is invertible a.e. The properties of GLT sequences that we need in this paper are listed below; for the corresponding proofs,
see \cite{Barbarino2020}.

{We write $\{X_n\}_n \sim_{\mathrm{GLT}} \kappa$ to indicate that $\{X_n\}_n$ is a GLT sequence with symbol $\kappa : [0,1] \times [-\pi, \pi] \to \mathbb{C}^{s \times s}$. The GLT class is constructed via approximating classes of sequences (see \cite{Barbarino2020}); here we only use the properties GLT0*--GLT4* below, which relate $\sim_{\mathrm{GLT}}$ to the distributions $\sim_\sigma$ and $\sim_\lambda$ of Definition~\ref{def:singular_spectral_distribution}.}

\textbf{GLT0*.} Let $\{X_n\}_n$ be a sequence of matrices, with $X_n$ of size $d_n s \times d_n s$ for some fixed positive integer $s$ and some positive integer sequence $\{d_n\}_n$ tending to $\infty$, and let $\kappa, \xi : [0,1] \times [-\pi, \pi] \to \mathbb{C}^{s \times s}$ be measurable.
\begin{itemize}
	\item If $\{X_n\}_n \sim_\text{GLT} \kappa$ and $\kappa = \xi$ a.e., then $\{X_n\}_n \sim_\text{GLT} \xi$.
	\item If $\{X_n\}_n \sim_\text{GLT} \kappa$ and $\{X_n\}_n \sim_\text{GLT} \xi$, then $\kappa = \xi$ a.e.
\end{itemize}

\textbf{GLT1*.} Let $\{X_n\}_n$ be a sequence of matrices, with $X_n$ of size $d_n s \times d_n s$ for some fixed positive integers $s$ and some positive integer sequence $\{d_n\}_n$ tending to $\infty$, and let $\kappa : [0, 1] \times [-\pi, \pi] \to \mathbb{C}^{s \times s}$ be measurable.

\begin{itemize}
	\item If $\{X_n\}_n \sim_\text{GLT} \kappa$, then $\{X_n\}_n \sim_\sigma \kappa$.
	\item If $\{X_n\}_n \sim_\text{GLT} \kappa$ and the matrices $X_n$ are Hermitian, then $\kappa$ is Hermitian a.e., and $\{X_n\}_n \sim_\lambda \kappa$.
\end{itemize}

\textbf{GLT2*.} Let $s$ be a positive integer and let $\{d_n\}_n$ be a positive integer sequence tending to $\infty$. Then,

\begin{itemize}
	\item $\{T_{d_n}(f)\}_n \sim_\text{GLT} \kappa(x, \theta) = f(\theta)$ if $f : [-\pi, \pi] \to \mathbb{C}^{s \times s}$ belongs to $L^1([-\pi, \pi])$;
	\item $\{D_{d_n}(a)\}_n \sim_\text{GLT} \kappa(x, \theta) = a(x)$ if $a : [0, 1] \to \mathbb{C}^{s \times s}$ is continuous a.e.;
	\item For every sequence of matrices $\{Z_n\}_n$ with $Z_n$ of size $d_n s \times d_n s$, we have $\{Z_n\}_n \sim_\text{GLT} \kappa(x, \theta) = {O_s}$ if and only if $\{Z_n\}_n \sim_\sigma 0$.
\end{itemize}
\textbf{GLT3*.} Let $\{X_n\}_n$, $\{Y_n\}_n$ be sequences of matrices, with $X_n,Y_n$ of size $d_n s \times d_n s$ for some fixed positive integers $s$ and some positive integer sequence $\{d_n\}_n$ tending to $\infty$, and let $\kappa, \xi : [0,1] \times [-\pi, \pi] \to \mathbb{C}^{s \times s}$
be measurable. Suppose that $\{X_n\}_n \sim_\text{GLT} \kappa$ and $\{Y_n\}_n \sim_\text{GLT} \xi$. Then,

\begin{itemize}
	\item $\{X_n^*\}_n \sim_\text{GLT} \kappa^*$;
	\item $\{\alpha X_n + \beta Y_n\}_n \sim_\text{GLT} \alpha \kappa + \beta \xi$ for every $\alpha, \beta \in \mathbb{C}$;
	\item $\{X_n Y_n\}_n \sim_\text{GLT} \kappa \xi$;
	\item $\{X_n^\dagger\}_n \sim_\text{GLT} \kappa^{-1}$ if $\kappa$ is invertible a.e.;
	\item $\{f(X_n)\}_n \sim_\text{GLT} f(\kappa)$ if the matrices $X_n$ are Hermitian and $f : \mathbb{C} \to \mathbb{C}$ is continuous (for functions of matrices and related results see \cite{Higham2008,bhatia}).
\end{itemize}

\textbf{GLT4*.} Let $\{X_n\}_n$ be a sequence of matrices, with $X_n$ of size $d_n s \times d_n s$ for some fixed positive integer $s$ and some positive integer sequence $\{d_n\}_n$ tending to $\infty$, and let $\kappa : [0,1] \times [-\pi, \pi] \to \mathbb{C}^{s \times s}$ be measurable. Suppose that there exists a sequence of sequences of matrices $\{\{X_{n,m}\}_n\}_m$ with $X_{n,m}$ of size $d_n s \times d_n s$ such that

\begin{itemize}
	\item $\{X_{n,m}\}_n \sim_\text{GLT} \kappa_m$ for some measurable $\kappa_m : [0,1] \times [-\pi, \pi] \to \mathbb{C}^{s \times s}$,
	\item $\kappa_m \to \kappa$ a.e. on $[0,1] \times [-\pi, \pi]$,
	\item $\{X_{n,m}\}_n \xrightarrow{\text{a.c.s.}} \{X_n\}_n$.
\end{itemize}

Then, $\{X_n\}_n \sim_\text{GLT} \kappa$.

We remind that the topological notion of \emph{approximating classes of sequences} (a.c.s.) is the cornerstone of an asymptotic approximation theory for sequences of matrices, that has been developed since the last 30 years and which represents the operative tool for building the GLT theory; see \cite{acs} for the first explicit definition, \cite[Chapter~5]{garoni2017generalized} for a general treatment, and \cite{gacs} for an extension and new results.

\section{Schwarz Methods with GLT Preconditioning}\label{sec4:glt prec}

The objective of the current section is to introduce and discuss Theorem~\ref{th:classtring}, which will be used in Section~\ref{sec5:unified glt} to provide a theoretical justification for the efficiency of classical block preconditioners in Section~\ref{sec2:block prec} applied to GLT sequences. To establish this result, we first need the following lemma. Throughout this paper, we adopt the abbreviations HPD and HPSD to be {Hermitian} positive definite and Hermitian positive semi-definite matrices, respectively.

\begin{lemma}\label{lem:HPSD}
	Let $\{A_n\}_n$ be a sequence of HPSD matrices, with $A_n$ of size $d_n s$ for some fixed positive integer $s$ and some positive integer sequence $\{d_n\}_n$ tending to $\infty$, and let $\kappa : [0,1] \times [-\pi,\pi] \to \mathbb{C}^{s \times s}$ be measurable. If $\{A_n\}_n \sim_{\text{GLT}} \kappa$, then $\kappa$ is HPSD a.e.
\end{lemma}

\begin{proof}
	Since the matrices $A_n$ are Hermitian, we know from \textbf{GLT1*.} that $\kappa$ is Hermitian a.e. and $\{A_n\}_n \sim_\lambda \kappa$.
	Since the matrices $A_n$ are positive semi-definite, $\Lambda(A_n) \subset [0,\infty)$ for all $n$. Hence, by Lemma~\ref{set-bar}, $\Lambda(\kappa) \subset [0,\infty)$ a.e.
	Thus, $\kappa$ is HPSD a.e.
\end{proof}

\begin{theorem}\label{th:classtring}
	Let $\{A_n\}_n$ be a sequence of Hermitian matrices, with $A_n$ of size $d_n s$ for some fixed positive integer $s$ and some positive integer sequence $\{d_n\}_n$ tending to $\infty$, and let $\{P_n\}_n$ be a sequence of HPD matrices, with $P_n$ of size $d_n s$. Suppose that $\{A_n\}_n \sim_{\text{GLT}} \kappa$ and $\{P_n\}_n \sim_{\text{GLT}} \xi$, where $\kappa, \xi : [0,1] \times [-\pi,\pi] \to \mathbb{C}^{s \times s}$ are measurable and $\xi$ is invertible a.e. Then, the sequence of preconditioned matrices $P_n^{-1} A_n$ satisfies
	\[
	\{P_n^{-1} A_n\}_n \sim_{\text{GLT}} \xi^{-1} \kappa, \quad
	\{P_n^{-1} A_n\}_n \sim_{\sigma} \xi^{-1} \kappa, \quad
	\{P_n^{-1} A_n\}_n \sim_{\lambda} \xi^{-1} \kappa.
	\]
\end{theorem}

\begin{proof}
	By Axiom \textbf{GLT3*.}, fourth part, and by the assumptions, we know that $\{P_n^{-1}\}_n \sim_{\text{GLT}} \xi^{-1}$ and hence by Axiom \textbf{GLT3*.}, third part, it follows the first claim that is
	\[
	\{P_n^{-1} A_n\}_n \sim_{\text{GLT}} \xi^{-1} \kappa.
	\]
	Therefore the relation $\{P_n^{-1} A_n\}_n \sim_{\sigma} \xi^{-1} \kappa$ is now a direct consequence of Axiom \textbf{GLT1*.}, first part, and hence the second fact is proven.
	
	Unfortunately, Axiom \textbf{GLT1*.}, second part cannot be used because in general $P_n^{-1} A_n$ fails to be Hermitian.
	However $\{P_n^{-1} A_n\}_n \sim_{\lambda} \xi^{-1} \kappa$ if and only if $\{P_n^{-1/2} A_nP_n^{-1/2}\}_n \sim_{\lambda} \xi^{-1/2} \kappa \xi^{-1/2}$, since $P_n^{-1} A_n$ is similar to $P_n^{-1/2} A_nP_n^{-1/2}$ for every $n$ and $\xi^{-1} \kappa$ is similar to $\xi^{-1/2} \kappa \xi^{-1/2}$ a.e.
	Now the proof is concluded since $\{P_n^{-1/2} A_nP_n^{-1/2}\}_n \sim_{\lambda} \xi^{-1/2} \kappa \xi^{-1/2}$ because all the matrices are Hermitian and
	$\{P_n^{-1/2} A_nP_n^{-1/2}\}_n \sim_{\text{GLT}}  \xi^{-1/2} \kappa \xi^{-1/2}$ is a consequence of \textbf{GLT3*.}, fifth part, with $f(z)=z^{1/2}$, followed by Axiom \textbf{GLT3*.}, fourth part, and finally by invoking Axiom \textbf{GLT3*.}, third part, two times.
	
\end{proof}

We notice that Lemma \ref{lem:HPSD} and Theorem \ref{th:classtring} allow that the coefficient matrix sequence is made of HPSD matrices (possibly singular), as long as the symbol is invertible almost everywhere: by virtue of Axiom \textbf{GLT1*.} and of Definition \ref{def:singular_spectral_distribution}, this means that $o(d_n)$ possible zero eigenvalues are allowed. The latter observation is important because we can consider the general setting described e.g. in \cite{nabben_szyld_2007,frommer_nabben_szyld_2008}.

We finally remark that Lemma \ref{lem:HPSD} and Theorem \ref{th:classtring} are extensively used in the next section.

\section{One-Level GLT Sequences}\label{sec5:unified glt}

In the following, we restrict our attention to the one-level case of GLT sequences, corresponding to the setting $s = t \ge  1$ introduced earlier.
The statements and the mathematical derivations are done in the case of $s=t=1$. The general case of $s=t>1$ is treated in Remark \ref{s-t>1} and it is not academical since methods such as Discontinuous Galerkin, high order Finite Elements, Isogeometric Analysis with intermediate regularity, and hybrid methods lead to block structures and to matrix-valued GLT symbols \cite{GSS,doro,dumbser,tom}.

\begin{theorem}\label{non overlapping theorem}
	Let $\nu \geq 1$, be a fixed integer, and let $\{d_n\}_n$ be a sequence of positive integers tending to $\infty$. For every $n$, let
	\[
	(n_1, \ldots, n_{3\nu-2}) = (n_1(n), \ldots, n_{3\nu-2}(n))
	\]
	be a partition of $d_n$. Assume that $\left\{ A_n \right\}_n\sim_{\mathrm{GLT}} \kappa$ for some measurable function $\kappa$. Then
	\[
	\left\{ \operatorname{P_{\star, n}^{(\nu)}}(A_{n}) \right\}_n \sim_{\mathrm{GLT}} \kappa,
	\]
	where $\star \in \{\mathrm{BJ},\,\mathrm{BAS},\,  \mathrm{BGS},\, \mathrm{BMS} \}$ and with $\nu$ non-overlapping subdomains.
	Furthermore, under the same notations and under the assumption that $\kappa$ is invertible a.e., we have
	\[
	\left\{ P_n^{-1} A_n\right\}_n\sim_{\mathrm{GLT},\sigma} 1, \ \ \left\{T_n=I_{d_n}-P_n^{-1} A_n\right\}_n\sim_{\mathrm{GLT},\sigma} 0
	\]
	with $P_n=\operatorname{P_{\star, n}^{(\nu)}}(A_{n})$.
	Finally $\left\{ P_n^{-1} A_n\right\}_n\sim_{\lambda} 1$ and $\left\{T_n=I_{d_n}-P_n^{-1} A_n\right\}_n\sim_{\lambda} 0$ whenever $P_n$ is HPD and $A_n$ is HPSD{, which is the case for $\star\in\{\mathrm{BJ},\mathrm{BAS}\}$. For $\star\in\{\mathrm{BGS},\mathrm{BMS}\}$ the matrices $P_n$ are not Hermitian; if $A_n$ is banded with half-bandwidth $b=o(d_n)$, the same eigenvalue relations hold, see Remark~\ref{rem:low rank}}.
\end{theorem}

\begin{proof}
	First of all we observe that the block Jacobi (BJ) preconditioning and the block Gauss Seidel (BGS) preconditioning coincide with the block additive
	Schwarz (BAS) and with the block multiplicative Schwarz (BMS) preconditioning, of course also in their restricted version, since there is no overlapping among the $\nu$ subdomains; see Remark \ref{rem:no overlap ie BJ-BGS}.
	
	Hence the claimed results regarding the matrix-sequences $\left\{ \operatorname{P_{\star, n}^{(\nu)}}(A_{n}) \right\}_n$ and $\left\{ P_n^{-1} A_n\right\}_n$ with $P_n=\operatorname{P_{\star, n}^{(\nu)}}(A_{n})$ can be found in \cite[Theorem 4.1 and Theorem 4.2]{GLH} (also in the more general version of rectangular GLT symbols) and by Theorem \ref{th:classtring} (see also \cite[Remark 4.1]{GLH}) for the {preconditioned} matrix-sequences.
	
	It remains to consider the iteration matrix-sequences $\left\{T_n=I_{d_n}-P_n^{-1} A_n\right\}_n$. Now the relation $\left\{T_n=I_{d_n}-P_n^{-1} A_n\right\}_n\sim_{\mathrm{GLT}} 0$ is a consequence of Axiom  \textbf{GLT3*.}, second part and of Axiom \textbf{GLT2*.}, first part, since $T_{d_n}(1)$ is the identity matrix, while Axiom  \textbf{GLT1*.} leads to $\left\{T_n=I_{d_n}-P_n^{-1} A_n\right\}_n\sim_{\sigma} 0$. Finally, following
	Lemma \ref{lem:HPSD} and Theorem \ref{th:classtring}, again by Axiom  \textbf{GLT1*.} $\left\{T_n=I_{d_n}-P_n^{-1} A_n\right\}_n\sim_{\lambda} 0$ {when $A_n$ is HPSD and $P_n$ is HPD, which is the case in the block Jacobi setting ($\star\in\{\mathrm{BJ},\mathrm{BAS}\}$). For $\star\in\{\mathrm{BGS},\mathrm{BMS}\}$ and banded $A_n$ we refer to Remark~\ref{rem:low rank}.}
	
\end{proof}

The overlapping is definitely more involved and for that we need new ideas as already indicated in Remark \ref{rem:no overlap ie BJ-BGS}. For making them crystal clear, the proof of the subsequent three theorems contains all the details in the simplest case of two subdomains i.e. $\nu=2$. Theorem \ref{overlapping theorem - negative} contains a negative result concerning the block additive Schwarz preconditioning with overlapping, while its restricted version shows again the desired behavior. As anticipated in Remark \ref{rem:no need restriction in multiplicative}, the block multiplicative Schwarz does {not} need to be corrected.

\begin{theorem}\label{overlapping theorem - negative}
	Let $\nu \geq {2}$ be a fixed integer, and let $\{d_n\}_n$ be a sequence of positive integers tending to $\infty$. For every $n$, let
	\[
	(n_1, \ldots, n_{3\nu-2}) = (n_1(n), \ldots, n_{3\nu-2}(n))
	\]
	be a partition of $d_n$. Assume that $\left\{ A_n \right\}_n\sim_{\mathrm{GLT}} \kappa$ for some measurable function $\kappa$, invertible a.e. Then
	\[
	\left\{ \operatorname{P_{\star, n}^{(\nu)}}(A_{n}) \right\}_n \sim_{\mathrm{GLT}} \psi=\frac{\kappa}{\sum_{i=1}^\nu a_i},
	\]
	where $\star = \mathrm{BAS}$, with $\nu$ subdomains {$\Omega_i$ independent of $n$, overlapping on sets of positive measure, i.e., $|\Omega_i\cap\Omega_{i+1}|>0$ and $n_{3i-1}(n)+n_{3i}(n)\sim|\Omega_i\cap\Omega_{i+1}|\,d_n$ for $i\in{\cal OV}$,} and with $a_i$ being the characteristic function of
	$\Omega_i$, $i=1,\ldots,\nu$.
	Furthermore, under the same notations, we have
	\[
	\left\{ P_n^{-1} A_n\right\}_n\sim_{\mathrm{GLT},\sigma} \frac{\kappa}{\psi}, \ \
	\left\{T_n=I_{d_n}-P_n^{-1} A_n\right\}_n\sim_{\mathrm{GLT},\sigma} 1-\frac{\kappa}{\psi}
	\]
	with $P_n=\operatorname{P_{\star, n}^{(\nu)}}(A_{n})$ and $\left\|1-\frac{\kappa}{\psi}\right\|_\infty=1${, where $\|\cdot\|_\infty$ denotes the essential supremum. For overlaps that vanish as $n\to\infty$, see Remark~\ref{rem:BAS regimes}}.
\end{theorem}

\begin{proof}
	For the proof of the first part refer to \cite[Theorem 4.2]{twin}. Now we consider the case of $\nu=2$ with the notations introduced in Remark \ref{rem:non and overlap with nu subd} so that
	\[
	\left\{ \operatorname{P_{\star, n}^{(\nu)}}(A_{n}) \right\}_n \sim_{\mathrm{GLT}} \psi=\frac{\kappa}{(a_1+a_2)}.
	\]
	Therefore, by the assumption that $\kappa$ invertible a.e., by Axiom  \textbf{GLT3*.}, part 4 and part 3, we deduce
	$\left\{ P_n^{-1} A_n\right\}_n\sim_{\mathrm{GLT}}{a_1+a_2}=\frac{\kappa}{\psi}$ and by using Axiom  \textbf{GLT2*.}, part 2 {(with $a\equiv 1$)}, and Axiom  \textbf{GLT3*.}, part {2}, we obtain $\left\{T_n=I_{d_n}- P_n^{-1} A_n\right\}_n\sim_{\mathrm{GLT}}1-{(a_1+a_2)}=1-\frac{\kappa}{\psi}$. Now the use of \textbf{GLT1*.} concludes the proof for the BAS method  with $\nu=2$, since $a_1(x)+a_2(x)=1$ for $x\notin \Omega_1 \cap \Omega_2$ and $a_1(x)+a_2(x)=2$ for $x\in \Omega_1 \cap \Omega_2$ so that{, $\Omega_1\cap\Omega_2$ having positive measure,} $\left\|1-\frac{\kappa}{\psi}\right\|_\infty={1}$.
	
	The case of $\nu>2$ subdomains follows the same steps, taking into consideration the admissibility conditions in Remark \ref{rem:non and overlap with nu subd}.
\end{proof}

\begin{remark}[Fixed versus vanishing overlaps]\label{rem:BAS regimes}
	The GLT symbol in Theorem~\ref{overlapping theorem - negative} depends only on the limit proportions $\omega_j=\lim_{n\to\infty}n_j(n)/d_n$, $j=1,\ldots,3\nu-2$: moving the interfaces by $o(d_n)$ indices changes the diagonal matrices $R_i^TR_i$ only by matrices of rank $o(d_n)$, i.e., by zero-distributed sequences (see \cite[Remark~6.1]{GRS2026}). Hence, for $n$-dependent partitions, the functions $a_i$ are the characteristic functions of the limit subdomains. This agrees with \cite{GRS2026}, where the additive Schwarz preconditioners are shown to have GLT symbol $\kappa/\sum_{i=1}^{\nu}\chi_{\Omega_i}$, with $\Omega_i$ the limit sets of the subdomains \cite[Theorem~7.3, eq.~(7.18)]{GRS2026}, which reduces to $\kappa$ when the limit sets form a partition, i.e., when the overlaps vanish asymptotically \cite[eq.~(7.19) and Remark~7.2]{GRS2026}, whereas the multiplicative Schwarz preconditioners have symbol $\kappa$ in both cases \cite[eq.~(7.20)]{GRS2026}. Two regimes have to be distinguished (see also \cite[Remark~4.2 and Example~4.2]{GRS2026}).
	\begin{itemize}
		\item[(a)] \emph{Fixed geometric overlap}: $|\Omega_i\cap\Omega_{i+1}|>0$ for $i\in{\cal OV}$, with $n_{3i-1}(n)+n_{3i}(n)\sim|\Omega_i\cap\Omega_{i+1}|\,d_n$. Then $m=\sum_{i=1}^{\nu}a_i=2$ on a set of positive measure and $\{P_n^{-1}A_n\}_n\sim_{\mathrm{GLT},\sigma}m\not\equiv1$, as stated in Theorem~\ref{overlapping theorem - negative}.
		\item[(b)] \emph{Fixed algebraic overlap}: $n_{3i-1}=n_{3i}=o$ with $o$ independent of $n$ (or, more generally, $o=o(d_n)$). Then $\omega_{3i-1}=\omega_{3i}=0$, the limit subdomains overlap only at the interface points, $m=1$ a.e., $\psi=\kappa$, and $\{P_n^{-1}A_n\}_n\sim_{\mathrm{GLT},\sigma}1$, $\{T_n\}_n\sim_{\mathrm{GLT},\sigma}0$, exactly as in Theorem~\ref{non overlapping theorem}. This is the setting of all the experiments in Section~\ref{sec6:num}.
	\end{itemize}
	Both regimes can be read off an exact identity. Since $A_i=R_iA_nR_i^T$, we have $R_iA_n=A_iR_i+C_i$ with $C_i=R_iA_n(I_{d_n}-R_i^TR_i)$, and hence
	\[
	P_n^{-1}A_n=\sum_{i=1}^{\nu}R_i^TA_i^{-1}R_iA_n=I_{d_n}+E_n+L_n,\qquad
	E_n=\sum_{i=1}^{\nu}R_i^TR_i-I_{d_n},\quad
	L_n=\sum_{i=1}^{\nu}R_i^TA_i^{-1}C_i .
	\]
	The matrix $E_n$ is diagonal, with entries equal to $1$ at the overlap indices and $0$ elsewhere, so that $\mathrm{rank}\,E_n=\sum_{i\in{\cal OV}}(n_{3i-1}+n_{3i})$. If $A_n$ is banded with half-bandwidth $b$, only the rows of $C_i$ within distance $b$ from the ends of $\Omega_i$ are nonzero, so that $\mathrm{rank}\,L_n\le 2b(\nu-1)$. Moreover, $L_ne_j=0$ for every overlap index $j$ whose distance from the remaining subdomains exceeds $b$ (for $\nu=2$, for every overlap index; in all the configurations of Section~\ref{sec6:num}, for every overlap index as well), so that $e_j$ is an eigenvector of $P_n^{-1}A_n$ with eigenvalue $2$ and of $T_n$ with eigenvalue $-1$.
	
	In regime (a), $\{E_n\}_n\sim_{\mathrm{GLT}}m-1$ and $\{L_n\}_n$ is zero-distributed, which gives an elementary proof of the second part of Theorem~\ref{overlapping theorem - negative} for banded $A_n$. In regime (b), with $n_{3i-1}=n_{3i}=o$, for every $n$ the matrix $P_n^{-1}A_n$ has the eigenvalue $1$ with multiplicity at least $d_n-2(\nu-1)(o+b)$, the eigenvalue $2$ with multiplicity at least $2o(\nu-1)$, and at most $2b(\nu-1)$ further eigenvalues. Hence the overlap disappears from the GLT symbol, but it produces a number of outliers that does not depend on $n$: for the tridiagonal matrices of Example~6.1 ($b=1$) with $o=5$, there are $2(\nu-1)(o+1)=12,\,36,\,84$ outliers for $\nu=2,4,8$, in agreement with Tables~1 and~2.
	Finally, since $T_n$ has the eigenvalue $-1$ in both regimes, the unrelaxed block additive Schwarz iteration does not converge, even though $\{T_n\}_n\sim_{\mathrm{GLT}}0$ in regime (b). This is harmless when $P_{\mathrm{BAS},n}^{(\nu)}$ is used as a preconditioner within Krylov methods, which only have to handle a bounded number of outliers. For a relaxation parameter $0<\gamma<1$, the iteration matrix $I_{d_n}-\gamma P_n^{-1}A_n$ has symbol $1-\gamma m$, which is not zero a.e. in either regime, whereas $\{T_{\mathrm{BRAS},n}^{(\nu)}(A_n)\}_n\sim_{\mathrm{GLT}}0$ by Theorem~\ref{overlapping theorem - positive}: this is the GLT explanation, anticipated in Section~\ref{sec2:block prec}, of why RAS is expected to be faster than relaxed additive Schwarz.
\end{remark}

\begin{theorem}\label{overlapping theorem - positive-M}
	Let $\nu \geq 1$, be a fixed integer, and let $\{d_n\}_n$ be a sequence of positive integers tending to $\infty$. For every $n$, let
	\[
	(n_1, \ldots, n_{3\nu-2}) = (n_1(n), \ldots, n_{3\nu-2}(n))
	\]
	be a partition of $d_n$. Assume that $\left\{ A_n \right\}_n\sim_{\mathrm{GLT}} \kappa$ for some measurable function $\kappa$, invertible a.e. Then
	\[
	\left\{ \operatorname{P_{\star, n}^{(\nu)}}(A_{n}) \right\}_n \sim_{\mathrm{GLT}} \kappa,
	\]
	where $\star =\mathrm{BMS}$, with $\nu$ subdomains with overlapping and with $a_i$ being the characteristic function of
	$\Omega_i$, $i=1,\ldots,\nu$.
	Furthermore, under the same notations, we have
	\[
	\left\{ P_n^{-1} A_n\right\}_n\sim_{\mathrm{GLT},\sigma} 1, \ \
	\left\{T_n=I_{d_n}-P_n^{-1} A_n\right\}_n\sim_{\mathrm{GLT},\sigma} 0
	\]
	with $P_n=\operatorname{P_{\star, n}^{(\nu)}}(A_{n})$. Finally $\left\{ P_n^{-1} A_n\right\}_n\sim_{\lambda} 1$ and $\left\{T_n=I_{d_n}-P_n^{-1} A_n\right\}_n\sim_{\lambda} 0$ {whenever $A_n$ is banded with half-bandwidth $b=o(d_n)$; see Remark~\ref{rem:low rank}. Theorem~\ref{th:classtring} cannot be used here, since $P_n$ is not Hermitian.}
\end{theorem}

\begin{proof}
	For the multiplicative version we invoke the explicit expression in (\ref{mul_pre_only}). In fact, the proof uses the same arguments as in Theorem \ref{overlapping theorem - negative}, using again the $*$-algebra structure of the GLT matrix-sequences.
	Looking indeed at the related matrix-sequence $\left\{P_n^{-1}\right\}_n$ as in (\ref{eq:add_mul_pre}), the GLT symbol is
	\begin{eqnarray*}
		\left(1-\left(1-a_2\kappa^{-1}\kappa\right)\left(1-a_1\kappa^{-1}\kappa\right) \right) \kappa^{-1} & = &
		\left(a_1+a_2 - a_1a_2\right) \kappa^{-1} = \kappa^{-1},
	\end{eqnarray*}
	since $a_1+a_2 - a_1a_2=1$ both in the overlapping and non-overlapping setting.
	
	The case of $\nu>2$ subdomains follows the same steps, taking into consideration the admissibility conditions in Remark \ref{rem:non and overlap with nu subd}.
	
	The last part concerning the eigenvalue distribution i.e. $\left\{ P_n^{-1} A_n\right\}_n\sim_{\lambda} 1$ and $\left\{T_n=I_{d_n}-P_n^{-1} A_n\right\}_n\sim_{\lambda} 0$ is obtained {from Remark~\ref{rem:low rank}; Lemma~\ref{lem:HPSD} and Theorem~\ref{th:classtring} cannot be invoked here, since $P_n$ is not Hermitian}.
	
\end{proof}

\begin{theorem}\label{overlapping theorem - positive}
	Let $\nu \geq 1$, be a fixed integer, and let $\{d_n\}_n$ be a sequence of positive integers tending to $\infty$. For every $n$, let
	\[
	(n_1, \ldots, n_{3\nu-2}) = (n_1(n), \ldots, n_{3\nu-2}(n))
	\]
	be a partition of $d_n$. Assume that $\left\{ A_n \right\}_n\sim_{\mathrm{GLT}} \kappa$ for some measurable function $\kappa$. Then
	\[
	\left\{ \operatorname{P_{\star, n}^{(\nu)}}(A_{n}) \right\}_n \sim_{\mathrm{GLT}} \kappa,
	\]
	where $\star \in \{\mathrm{BRAS},\, \mathrm{BRMS} \}$ and with $\nu$ subdomains with overlapping.
	Furthermore, under the same notations and under the assumption that $\kappa$ is invertible a.e., we have
	\[
	\left\{ P_n^{-1} A_n\right\}_n\sim_{\mathrm{GLT},\sigma} 1, \ \ \left\{T_n=I_{d_n}-P_n^{-1} A_n\right\}_n\sim_{\mathrm{GLT},\sigma} 0
	\]
	with $P_n=\operatorname{P_{\star, n}^{(\nu)}}(A_{n})$.
	Finally $\left\{ P_n^{-1} A_n\right\}_n\sim_{\lambda} 1$ and $\left\{T_n=I_{d_n}-P_n^{-1} A_n\right\}_n\sim_{\lambda} 0$ {whenever $A_n$ is banded with half-bandwidth $b=o(d_n)$; see Remark~\ref{rem:low rank}}.
\end{theorem}

\begin{proof}
	For the proof of the first part refer to \cite[Theorem 4.4]{twin}. Now because
	\[
	\left\{ \operatorname{P_{\star, n}^{(\nu)}}(A_{n}) \right\}_n \sim_{\mathrm{GLT}} \kappa
	\]
	and because of the assumption $\left\{A_{n} \right\}_n \sim_{\mathrm{GLT}} \kappa$ with $\kappa$ invertible a.e., we deduce
	$\left\{ P_n^{-1} A_n\right\}_n\sim_{\mathrm{GLT}} 1 $, by using Axiom  \textbf{GLT3*.}, fourth part, and the assumption that $\kappa$ is invertible a.e.
	Since $I_{d_n}=T_{d_n}(1)$, the application of Axiom  \textbf{GLT3*.}, second part, implies
	$\left\{T_n=I_{d_n}- P_n^{-1} A_n\right\}_n\sim_{\mathrm{GLT}} 0$ so that the use of Axiom  \textbf{GLT1*.} concludes the proof for the singular value distribution.
	For the eigenvalue distribution results i.e. $\left\{ P_n^{-1} A_n\right\}_n\sim_{\lambda} 1$ and $\left\{T_n=I_{d_n}-P_n^{-1} A_n\right\}_n\sim_{\lambda} 0$ {we refer to Remark~\ref{rem:low rank} and \cite{G.Barbarino}: Lemma~\ref{lem:HPSD} and Theorem~\ref{th:classtring} cannot be used, since $P_n$ is not Hermitian.}
\end{proof}

\begin{remark}[Eigenvalues for non-Hermitian preconditioners]\label{rem:low rank}
	For $\star\in\{\mathrm{BGS},\mathrm{BMS},\mathrm{BRAS},\mathrm{BRMS}\}$ the preconditioners $P_{\star,n}^{(\nu)}(A_n)$ are not Hermitian, even when $A_n$ is, so that Theorem~\ref{th:classtring} cannot be used to derive the eigenvalue distribution of $\{P_n^{-1}A_n\}_n$. However, when $A_n$ is banded with half-bandwidth $b$, as in all the examples of Section~\ref{sec6:num}, a direct argument gives a stronger conclusion. With $C_i=R_iA_n(I_{d_n}-R_i^TR_i)$ as in Remark~\ref{rem:BAS regimes}, and with $Q_i\in\{R_i,\widehat R_i\}$ the prolongation used by the method, we have
	\[
	I_{d_n}-Q_i^TA_i^{-1}R_iA_n=\Delta_i-M_i,\qquad \Delta_i=I_{d_n}-Q_i^TR_i,\quad M_i=Q_i^TA_i^{-1}C_i,
	\]
	where $\Delta_i$ is diagonal with entries in $\{0,1\}$, $\mathrm{rank}\,M_i\le\mathrm{rank}\,C_i$, and $\sum_{i=1}^{\nu}\mathrm{rank}\,C_i\le 2b(\nu-1)$.
	\begin{itemize}
		\item For $\star\in\{\mathrm{BJ},\mathrm{BRAS}\}$ (and for BAS without overlap), $\sum_{i=1}^{\nu}Q_i^TR_i=I_{d_n}$, so that $P_n^{-1}A_n-I_{d_n}=\sum_{i=1}^{\nu}M_i$.
		\item For $\star\in\{\mathrm{BGS},\mathrm{BMS},\mathrm{BRMS}\}$, $\prod_{i=\nu}^{1}\Delta_i=O$, since the supports of the diagonal matrices $Q_i^TR_i$ cover all the indices, and therefore
		\[
		T_n=\prod_{i=\nu}^{1}(\Delta_i-M_i)=-\sum_{k=1}^{\nu}\Big(\prod_{i=\nu}^{k+1}(\Delta_i-M_i)\Big)M_k\Big(\prod_{i=k-1}^{1}\Delta_i\Big).
		\]
	\end{itemize}
	In all cases $\mathrm{rank}\,(P_n^{-1}A_n-I_{d_n})\le 2b(\nu-1)$, so that at least $d_n-2b(\nu-1)$ eigenvalues of $P_n^{-1}A_n$ are exactly equal to $1$, for every $n$. Consequently, if $b(\nu-1)=o(d_n)$, then $\{P_n^{-1}A_n\}_n\sim_\lambda 1$ and $\{T_n\}_n\sim_\lambda 0$, with no assumption on the Hermitian character of $P_n$ or $A_n$. This also explains the small and $n$-independent number of outliers observed for the multiplicative variants in Table~\ref{tab:cardinal4}.
	
A further possibility which is outside the scope of the present paper is to adapt the analysis on non-Hermitian perturbation devised in \cite{G.Barbarino}.
\end{remark}

\begin{remark}\label{rem:iterpretations}
	Following the {theorems} above, block Jacobi, block Gauss--Seidel, as well as block additive and block multiplicative preconditioners (with the proper corrections) are expected to be efficient for GLT sequences, with the additive and multiplicative variants generally showing superior performance.
	
	Let $\{A_n\}_n \sim_{\mathrm{GLT}} \kappa$, where $A_n$ is a square matrix of size $d_n \times d_n$ and
	$\kappa : [0,1] \times [-\pi,\pi] \to \mathbb{C}$ is measurable. Let $(n_1, \dots, n_{3\nu-2}) = (n_1(n), \dots, n_{3\nu-2}(n))$ be a partition of $d_n$ into a fixed number of blocks $\nu$, independent of $n$. Then any block preconditioner
	$P_{\star ,n}^{(\nu)}$ of Jacobi, Gauss--Seidel, restricted additive, or multiplicative type satisfies
	\begin{equation}\label{eq:symbole}
		\{ P_{\star ,n}^{(\nu)}(A_n) \}_n \sim_{\mathrm{GLT}} \kappa.
	\end{equation}
	
	Assuming that $P_{\star ,n}^{(\nu)}$ are invertible and that $\kappa$ is invertible almost everywhere,
	equation~\eqref{eq:symbole} together with GLT property $\textbf{GLT3*}$ (for $s=1$) yield
	\[
	\{ (P_{\star ,n}^{(\nu)})^{-1} A_n \}_n \sim_{\mathrm{GLT}} 1.
	\]
	The obtained spectral distribution holds whenever $A_n$ are HPSD and $\kappa$ is invertible almost everywhere. In this case, the preconditioners $P_{\star ,n}^{(\nu)}$ are also HPD (when $\star \in \{BJ, BAS\}$), and the spectral distribution follows from Theorem~\ref{th:classtring}. {For $\star\in\{\mathrm{BGS},\mathrm{BRAS},\mathrm{BMS},\mathrm{BRMS}\}$ the preconditioners are not Hermitian, and the spectral distribution follows instead from Remark~\ref{rem:low rank} when $A_n$ is banded. For $\mathrm{BAS}$ with overlap, the clustering at $1$ holds only when the overlaps vanish asymptotically; see Remark~\ref{rem:BAS regimes}.} Importantly, these spectral distributions correspond to the (weak, in the non-overlapping case for Jacobi/Gauss--Seidel) clustering of the eigenvalues at $1$ for $P_{BRAS, BGS, BMS, BRMS,n}^{(\nu)}$ (also $P_{BAS,n}^{(\nu)}$ in the non-overlapping case). Therefore, in view of the convergence properties of preconditioned Krylov methods, $P_{\star,n}^{(\nu)}$ are expected to be efficient preconditioners for $A_n$, also in view of the convergence theorems for (preconditioned) Krylov solvers in presence of distribution results for (preconditioned) matrix-sequences \cite{superlinear-potential1,superlinear-potential2}. Notice that these convergence results can be combined with the standard convergence theory either of block Jacobi methods for e.g. block diagonal dominant and irreducible matrices or of block Gauss-Seidel methods e.g. for HPD coefficient matrices.
	
	Numerical experiments supporting this claim are presented in the following Section.
\end{remark}

\begin{remark}\label{s-t>1}
	In Theorems \ref{non overlapping theorem}, \ref{overlapping theorem - negative}, \ref{overlapping theorem - positive-M}, \ref{overlapping theorem - positive} we have considered only the case of scalar-valued GLT symbols, even if the theory is available in full generality \cite{Barbarino2020,Barbarino2020-bis,GSS,GLH} as also reported in Lemma \ref{lem:HPSD} and Theorem \ref{th:classtring}.
	
	However, when considering either a Galerkin or collocation approach in {Isogeometric} Analysis with intermediate regularity, when considering hybrid methods, Discontinuous Galerkin or high order Finite Elements, we end up with matrix structures whose related matrix-sequences are of GLT nature with matrix-valued GLT symbols \cite{GSS,doro,dumbser,tom}.
	More precisely the size of the matrix-valued symbols is equal $\mu (p-k)^d$ (see the discussion in the introduction of \cite{gacs} and \cite{Barbarino2020,Barbarino2020-bis,GSS,doro,dumbser,tom}), where $d$ is the dimensionality of the physical domain, $p$ is the polynomial degree, $k$ is the global regularity of the numerical solution, $\mu$ the number of PDEs when systems of PDEs are considered in connection with the blocking approach \cite{blocking first,blocking num,JNUN - rational,JNUN - irrational,physical DD}. Furthermore, also general domains and graded meshes can be considered as
	discussed in \cite{graded meshes on nonrect,Donatelli2017,SerraCapizzano2003,SerraCapizzano2006}.

	However, looking back at Theorems \ref{non overlapping theorem}, \ref{overlapping theorem - negative}, \ref{overlapping theorem - positive-M}, \ref{overlapping theorem - positive} the generalization to matrix-valued symbols is plain since the characteristic functions used in deriving the results are scalar-valued in nature and hence they commute with any matrix-valued symbol. In the subsequent numerical section few numerical tests with matrix-valued symbols are considered for showing the adaptability of our theoretical analysis.
	
\end{remark}

\subsection{A guiding tool for new Block Schwarz methods}\label{subsec5:New Block Schwarz}
The partition of unity is very important for proving that the preconditioning matrix-sequence $\left\{P_{n} \right\}_n$  has the very same GLT symbol as the original matrix-sequence $\left\{A_{n} \right\}_n$ and this {in} turn is crucial for proving that the preconditioned matrix-sequences cluster at $1$, using Lemma \ref{lem:HPSD} and Theorem \ref{th:classtring}: this is very clear in the proof of the first part of Theorem \ref{overlapping theorem - positive} (see \cite[Theorem 4.4]{twin}).

However we must emphasize that the latter represents a guiding tool for a general recipe, when deciding restriction operators as in Remark \ref{rem:symmetric restrictions}: in fact the weight matrices can be imagined as sampling matrices whose matrix-sequences are automatically GLT matrix-sequences, whose related GLT symbols are designed with the constraint of the partition of unity (compare the proof of \cite[Theorem 4.4]{twin} and Remark \ref{rem:symmetric restrictions}).

For making things clear we consider the case two subdomains, i.e., $\nu = 2$ and we remind the terminology set in Remark \ref{rem:non and overlap with nu subd}. The crucial observation is contained in the following relationships:
\[
\widehat{R}_1^T \widehat{R}_1=
\begin{bmatrix}
	I_{{d}_1(n)} & O \\
	O & O
\end{bmatrix}=D_n(\hat a_1), \ \ \
{R}_1^T R_1=
\begin{bmatrix}
	I_{\hat{d}_1(n)} & O \\
	O & O
\end{bmatrix}=D_n(a_1),
\]
\[
\widehat{R}_2^T \widehat{R}_2=
\begin{bmatrix}
	O & O \\
	O & I_{{d}_2(n)}
\end{bmatrix}=D_n(\hat a_2), \ \ \
{R}_2^T R_2=
\begin{bmatrix}
	{O} & O \\
	O & I_{\hat{d}_2(n)}
\end{bmatrix}=D_n(a_2),
\]
$\hat{d}_2(n)=d_2(n)+n_2$, with $d_n=d_1(n)+d_2(n)$, $d_1(n)=n_1+n_2$, $d_2(n)=n_3+n_4$, so that $d_n-\hat{d}_1(n)=n_4$ and $d_n-\hat{d}_2(n)=n_1$, $\hat a_1$ being the characteristic functions of $\Omega_1\setminus S_1$, $\hat a_2$ being the characteristic functions of $\Omega_2\setminus T_1$, $S_1\cup T_1=\Omega_1\cap \Omega_2$, $S_1\cap T_1=\emptyset$, as in Remark \ref{rem:non and overlap with nu subd}.
In other words, the action of the restricted operators changes $a_1$ into $\hat a_1$ and $a_2$ into $\hat a_2$ so that $\psi={\kappa\big/\sum_{i=1}^2 a_i\hat a_i=\kappa\big/\sum_{i=1}^2 \hat a_i}$
coincides with $\kappa$, the sum $\sum_{i=1}^2 \hat a_i$ becoming again a partition of the unity as in the non-overlapping case.
More in detail, starting from $\{A_{n}\}_n\sim_{\mathrm{GLT}} \kappa$ for some measurable function $\kappa$, following (\ref{eq:T_Ras}), we find
\[
T_{\text{{BRAS}}, n}^{(\nu = 2)}(A_n) = I - \sum_{i=1}^{2} \widehat{R}_i^T A_i^{-1} R_i A_n,
\]
where
\[
\widehat{R}_1^T A_1^{-1} R_1=
\begin{bmatrix}
	I_{{d}_1(n)} & O \\
	O & O
\end{bmatrix}
\begin{bmatrix}
	A_1^{-1} & O \\
	O & O
\end{bmatrix}=
\begin{bmatrix}
	I_{{d}_1(n)} & O \\
	O & O
\end{bmatrix}
\left[\mathrm{BlockDiag}_{\hat{d}_1(n),d_n-\hat{d}_1(n)}(A_n)\right]^{-1} \begin{bmatrix}
	I_{\hat{d}_1(n)} & O \\
	O & O
\end{bmatrix},
\]
$\hat{d}_1(n)=d_1(n)+n_3$, and
\[
\widehat{R}_2^T A_2^{-1} R_2=
\begin{bmatrix}
	O & O \\
	O & I_{{d}_2(n)}
\end{bmatrix}		
\begin{bmatrix}
	O & O \\
	O & A_2^{-1}
\end{bmatrix}=
\begin{bmatrix}
	O & O \\
	O & I_{{d}_2(n)}
\end{bmatrix}			
\left[\mathrm{BlockDiag}_{d_n-\hat{d}_2(n),\hat{d}_2(n)}(A_n)\right]^{-1}
\begin{bmatrix}
	O & O \\
	O & I_{\hat{d}_2(n)}
\end{bmatrix},
\]
i.e.
\begin{eqnarray*}
	\widehat{R}_1^T A_1^{-1} R_1  & = & D_n(\hat a_1)\left[\mathrm{BlockDiag}_{\hat{d}_1(n),d_n-\hat{d}_1(n)}(A_n)\right]^{-1} D_n(a_1), \\
	\widehat{R}_2^T A_2^{-1} R_2  & = & D_n(\hat a_2)\left[\mathrm{BlockDiag}_{d_n-\hat{d}_2(n),\hat{d}_2(n)}(A_n)\right]^{-1} D_n(a_2).
\end{eqnarray*}
By Axiom \textbf{GLT2*.}, second part, we infer
\[
\left\{ D_n(a_i) \right\}_n\sim_{\mathrm{GLT}} a_i,\ \ \left\{ D_n(\hat a_i) \right\}_n\sim_{\mathrm{GLT}} \hat a_i,\quad i=1,2.
\]
Since $\left\{ A_n \right\}_n\sim_{\mathrm{GLT}} \kappa$, by \cite[Theorem 4.1]{GLH} we deduce
\[
\left\{\mathrm{BlockDiag}_{\hat{d}_1(n),d_n-\hat{d}_1(n)}(A_n) \right\}_n\sim_{\mathrm{GLT}} \kappa, \quad \
\left\{\mathrm{BlockDiag}_{d_n-\hat{d}_2(n),\hat{d}_2(n)}(A_n) \right\}_n\sim_{\mathrm{GLT}} \kappa.
\]
Therefore, using Axiom \textbf{GLT3*.}, fourth part, and Axiom \textbf{GLT3*.}, third part, we obtain
\[
\{\widehat{R}_1^T A_1^{-1} R_1\}_n\sim_{\mathrm{GLT}} \hat a_1 a_1\kappa^{-1}=\hat a_1 \kappa^{-1},
\quad\ \{\widehat{R}_2^T A_2^{-1} R_2\}_n\sim_{\mathrm{GLT}}
\hat a_2 a_2\kappa^{-1}=\hat a_2 \kappa^{-1},
\]
so that  $\left\{ \sum_{i=1}^{2} \widehat{R}_i^T A_i^{-1} R_i A_n\right\}_n\sim_{\mathrm{GLT}} \hat a_1+\hat a_2=1$, by invoking Axiom \textbf{GLT3*.}, second part and third part.
As a consequence, $\left\{\operatorname{P_{\star, n}^{(2)}}(A_{n}) \right\}_n \sim_{\mathrm{GLT}} \kappa$ and $\left\{T_{\text{BRAS}, n}^{(\nu = 2)}(A_n)\right\}_n \sim_{\mathrm{GLT}} 0$.

For a general $\nu$, as in \cite[Theorem 4.4]{twin}, we obtain $\psi={\kappa\big/\sum_{i=1}^\nu a_i\hat a_i=\kappa\big/\sum_{i=1}^\nu \hat a_i}=\kappa$, the sum $\sum_{i=1}^\nu \hat a_i$ being a partition of the unity as it happens in the non-overlapping case, the latter implying $ \left\{\operatorname{P_{\star, n}^{(\nu)}}(A_{n}) \right\}_n \sim_{\mathrm{GLT}} \kappa$,
$\left\{T_{\text{{BRAS}}, n}^{(\nu)}(A_n)\right\}_n \sim_{\mathrm{GLT}} 0$.
It is worth mentioning that the presented GLT analysis allows to translate conditions on the matrices as in {the definition of the RAS method in Section~\ref{sec2:block prec}}, i.e. $\sum_{i=1}^\nu \widetilde{R}_i^T R_i = I$, in simpler conditions for functions i.e. the partition of unity condition.

Guided by the latter derivation, instead of $\sum_{i=1}^{\nu} \widehat{R_i}^T A_i^{-1} R_i$, we can consider $\sum_{i=1}^{\nu} \widehat{\Phi_i(n)}^T A_i^{-1} \Phi_i(n)$ and we design $\widehat{\Phi_i(n)}, \Phi_i(n)$ such that
\[
\widehat{\Phi_i(n)}^T A_i^{-1} \Phi_i(n) =\widehat{U_i(n)} \left[\mathrm{BlockDiag}_{\alpha_i(n),\hat{d}_i(n),\beta_i(n)}(A_n)\right]^{-1} U_i(n)
+ Z_i(n),
\]
where $\alpha_i(n)=\sum_{j=1}^{3i-4} n_j$, $\beta_i(n)=\sum_{j=3i+1}^{3\nu-2} n_j$, $i=1,\ldots,\nu$, $\alpha_1(n)=\beta_{\nu}=0$, as in \cite[Theorem 4.4]{twin}, and
\begin{eqnarray*}
	\{\widehat{U_i(n)} \}_n & \sim_{\mathrm{GLT}} & \widehat{\phi}_i, \\
	\{{U_i(n)}\}_n & \sim_{\mathrm{GLT}} & \phi_i,
\end{eqnarray*}
and $\{{Z_i(n)}\}_n$ zero-distributed.
An admissible condition is that the support of $\phi_i$ and that of $\widehat{\phi}_i$ with respect to the variable $x$ are both contained in $\Omega_i$.
Under the admissible condition, the considered Block Schwarz preconditioning matrix-sequence leads to optimal spectral approximation of the original matrix sequence if and only if the following partition {of} unity
\[
\sum_{i=1}^{\nu} \widehat{\phi}_i\phi_i=1,
\]
holds true.
Notice that in principle $\widehat{\phi}_i$, $\phi_i$ depend on both variables $x$ and $\theta$, as prescribed by the GLT theory. In the case where $\widehat{\phi}_i$, $\phi_i$ are trigonometric polynomials in the variable $\theta$, the corresponding $\widehat{U_i(n)},  U_i(n)$ can be chosen banded, exactly as it happens for restriction operators in GLT symbol based multigrid methods (see e.g. \cite{Donatelli2017,Takacs2015} and references therein): this represents a great flexibility and an important direction to be explored more in order to define new variations of Block Schwarz additive and multiplicative methods.

\section{Numerical experiments}\label{sec6:num}

In this section we assess the efficiency of the block Jacobi, block
Gauss--Seidel, and additive/multiplicative Schwarz preconditioners for
GLT sequences, confirming the predictions of
Remark~\ref{rem:iterpretations}. Every example follows the scheme
described below.

\begin{enumerate}[label=$(\Alph*)$, ref=$(\Alph*)$, leftmargin=*, itemsep=0.6em]
	
	\item\label{it:setting}
	We fix a GLT sequence $\{A_n\}_n\sim_{\mathrm{GLT}}\kappa$, where each
	$A_n$ is an invertible matrix of size $sn^d\times sn^d$ for a fixed
	positive integer $s$, and
	\[
	\kappa:[0,1]^d\times[-\pi,\pi]^d\longrightarrow\mathbb{C}^{s\times s}
	\]
	is a measurable matrix-valued function. Most examples have $s=d=1$;
	we also report cases with $s\geq2$ and $d=2$.
	
	\item\label{it:iterations}
	{For increasing values of the number of blocks $\nu$, the matrix
		size $n$, and the overlap parameter $o$, the tables report the number
		of iterations required to solve}
	\[
	A_nx=\mathbf{1},
	\]
	{starting from $x_0=\mathbf{0}$ and stopping when the relative true
		residual satisfies}
	\[
	\frac{\|\mathbf{1}-A_nx_k\|_2}{\|\mathbf{1}\|_2}\leq10^{-6}.
	\]
	We compare the preconditioned conjugate gradient (PCG) method and the
	preconditioned GMRES (PGMRES) method, both using $P_{\star,n}^{(\nu)}$.
	{PGMRES is applied without restarting and with left
		preconditioning, and the local subdomain systems are solved directly
		by sparse LU factorization.}
		The overlap parameter $o$ is defined algebraically, according to the
		matrix partitioning illustrated in Figure~{\ref{fig:matrix_spy}}: the two
		intermediate block sizes satisfy $n_2=n_3=o$. The same convention is
		adopted in both the one- and two-dimensional settings. {Thus $o$ counts grid points (indices), not a physical length: for every pair of overlapping subdomains the partitioning has $n_{3i-1}=n_{3i}=o$, so that $\Omega_i\cap\Omega_{i+1}$ contains $2o$ grid points and has width $\approx 2o/d_n$, which vanishes as $n\to\infty$ for fixed $o$ and $\nu$, as in \cite[Examples~4.2 and~8.1]{GRS2026} (in the two-dimensional case the overlap involves the fixed number $2o(\nu-1)$ of unknowns). All the experiments therefore belong to regime (b) of Remark~\ref{rem:BAS regimes}: the overlap does not modify the GLT symbols, and it only produces a number of outliers that does not depend on $n$.} In the
		isogeometric analysis (IgA) experiments, the overlap is defined
		analogously, following the same algebraic interpretation illustrated
		in Figure~\ref{fig:matrix_spy}.
		For the IgA experiments, the matrix dimensions reported in the tables
		correspond to the numbers of free degrees of freedom after imposing
		homogeneous Dirichlet boundary conditions. Thus, they refer to the
		dimensions of the reduced stiffness matrices obtained after
		eliminating the boundary degrees of freedom.
	{Entries marked ``nac'' correspond to non-admissible
		configurations, in which $o$ would exceed the subdomain size;} see the
	admissibility conditions in Remark~{\ref{rem:non and overlap with nu subd}}.
	{Overall, the results confirm that Schwarz-type preconditioners
		accelerate the convergence of both iterative methods{; since the overlap is fixed, its effect on the iteration counts is limited to a bounded number of outliers, see Remark~\ref{rem:BAS regimes}}.} 
		\item\label{it:symbol}
	For $s>1$ we plot the graphs of the continuous eigenvalue functions
	$\lambda_i(\kappa)$, $i=1,\dots,s$, together with the eigenvalues of
	$A_n$ for a selected value of $n$. The eigenvalues of $A_n$ are split
	into $s$ subsets of equal cardinality $n^d$, and the eigenvalues of
	each subset are placed at the nodes of a uniform grid in $[0,\pi]$.
\end{enumerate}

\subsection{The 1D setting}

\begin{example}[The finite difference discretization \(s = 1\)]\label{FDD}
Consider the second-order differential problem
\begin{equation}\label{eq:S-L}
\begin{cases}
 -\bigl(a(x)\,u'(x)\bigr)' = f(x), & x\in(0,1),\\[2mm]
 u(0)=\alpha,\qquad u(1)=\beta,
\end{cases}
\end{equation}
where \(a\in C([0,1])\) and \(f\) is a given function.
To guarantee well-posedness, one typically imposes additional assumptions, for example
\[
f\in L^2(0,1),\qquad a\in C^1([0,1]),\qquad a(x)>0,\,\, \text{for all } x\in[0,1].
\]
Equation~\eqref{eq:S-L} defines an elliptic boundary-value problem. For the purposes of GLT analysis, it is sufficient to assume the weaker condition \(a \in C([0,1])\), since no further regularity is necessary.

We discretize~\eqref{eq:S-L} using the classical second-order central finite difference scheme on a uniform grid. When \(a(x)\) is constant (for example $a(x) =1,\, \forall x$), this reduces to the familiar \(({-1},\,2,\,-1)\) stencil.
Given a discretization parameter \(n\in\mathbb{N}\), define
\[
h = \frac{1}{n+1},
\qquad
x_j = jh,\quad j = 0,1,\ldots, n+1.
\]
For $j = 1, \dots, n$, we approximate $-\bigl(a(x) u'(x)\bigr)^{\prime} $  at $x=x_j$
by the classical second-order central FD formula:
\begin{align}
-\bigl(a(x) u'(x_j)\bigr)^{\prime}
&\approx -\frac{ a(x_{j+\frac{1}{2}}) u^{\prime}(x_{j+\frac{1}{2}}) - a(x_{j-\frac{1}{2}}) u^{\prime}(x_{j-\frac{1}{2}}) }{h} \notag\\
&\approx -\frac{ a(x_{j+\frac{1}{2}}) u_{j+1}
- \bigl( a(x_{j+\frac{1}{2}}) + a(x_{j-\frac{1}{2}}) \bigr) u_j
+ a(x_{j-\frac{1}{2}}) u_{j-1} }{h^2},
\label{eq:fd_approx}
\end{align}
where $u_j = u(x_j)$. This means that the nodal values of the solution $u$ satisfy the following linear system:
\begin{equation}
-a(x_{j+\frac{1}{2}})  u_{j+1} + \bigl( a(x_{j+\frac{1}{2}}) - a(x_{j-\frac{1}{2}}) \bigr) u_j + a(x_{j-\frac{1}{2}})  u_{j-1}
= h^2 f(x_j), \quad j = 1, \dots, n.
\label{eq:linear_system1}
\end{equation}
The matrix of the linear system~\eqref{eq:linear_system1} is the \(n \times n\)
tridiagonal symmetric matrix given by

\[
A_n =
\begin{bmatrix}
a_{1/2} + a_{3/2} & -a_{3/2} & 0 & \cdots & 0 \\
-a_{3/2} & a_{3/2} + a_{5/2} & -a_{5/2} & \ddots & \vdots \\
0 & -a_{5/2} & a_{5/2} + a_{7/2} & \ddots & 0 \\
\vdots & \ddots & \ddots & \ddots & -a_{n-1/2} \\
0 & \cdots & 0 & -a_{n-1/2} & a_{n+1/2} + a_{n-1/2}
\end{bmatrix},
\]
where $
a_{j+\frac{1}{2}} = a(x_j + \frac{h}{2}),
\quad j = 1, \dots, n.
$\\
Within the GLT framework, it is well established that the matrix sequence
\(\{A_n\}_n\) admits the symbol
\[
\{A_n\}_n \sim_{\mathrm{GLT}} a(x)\,\bigl(2 - 2\cos\theta\bigr).
\]
Building upon this characterization, our analysis shows that the same GLT
symbol is inherited by all classical block preconditioner sequences
\(\{P_{\star,n}^{(\nu)}\}_n\), namely,
\[
\{P_{\star,n}^{(\nu)}\}_n \sim_{\mathrm{GLT}} a(x)\,\bigl(2 - 2\cos\theta\bigr).
\]

In the non-overlapping setting, Theorem~\eqref{non overlapping theorem}
establishes the validity of this result for
\[
\star \in \{\mathrm{BJ}, \mathrm{BAS}, \mathrm{BGS}, \mathrm{BMS}\}.
\]
This theoretical prediction is fully corroborated by the numerical
experiments, for the variable coefficient case
\(a(x)=1+x^2\), see Figures~\ref{fig:FD_VC 1}--\ref{fig:FD_VC 7}.

For the overlapping additive,
Theorem~\eqref{overlapping theorem - negative} applies, yielding
\[
\star \in \{\mathrm{BAS}\}.
\]
Once again, the predicted GLT behavior is in excellent agreement with the
observed spectral distributions for \(a(x)=1+x^2\), see Figure~\ref{fig:FD_VC 3}.

In the overlapping multiplicative case,
Theorem~\eqref{overlapping theorem - positive-M} ensures the preservation of the GLT symbol for
\[
\star \in \{\mathrm{BMS}\}.
\]
The numerical evidence confirms this result for the variable coefficient
case \(a(x)=1+x^2\), see Figure~\ref{fig:FD_VC 9}.

Finally, concerning the \emph{restricted overlapping variants},
Theorem~\eqref{overlapping theorem - positive} applies, covering
\[
\star \in \{\mathrm{BRAS}, \mathrm{BRMS}\}.
\]
The corresponding numerical experiments once more validate the theoretical
analysis for \(a(x)=1\), see Figures~\ref{fig:FD 1}--\ref{fig:FD 6}, and for
\(a(x)=1+x^2\), see Figures~\ref{fig:FD_VC 5}--\ref{fig:FD_VC 10}.

\begin{figure}[H]
    \centering
    \includegraphics[width=0.49\textwidth]{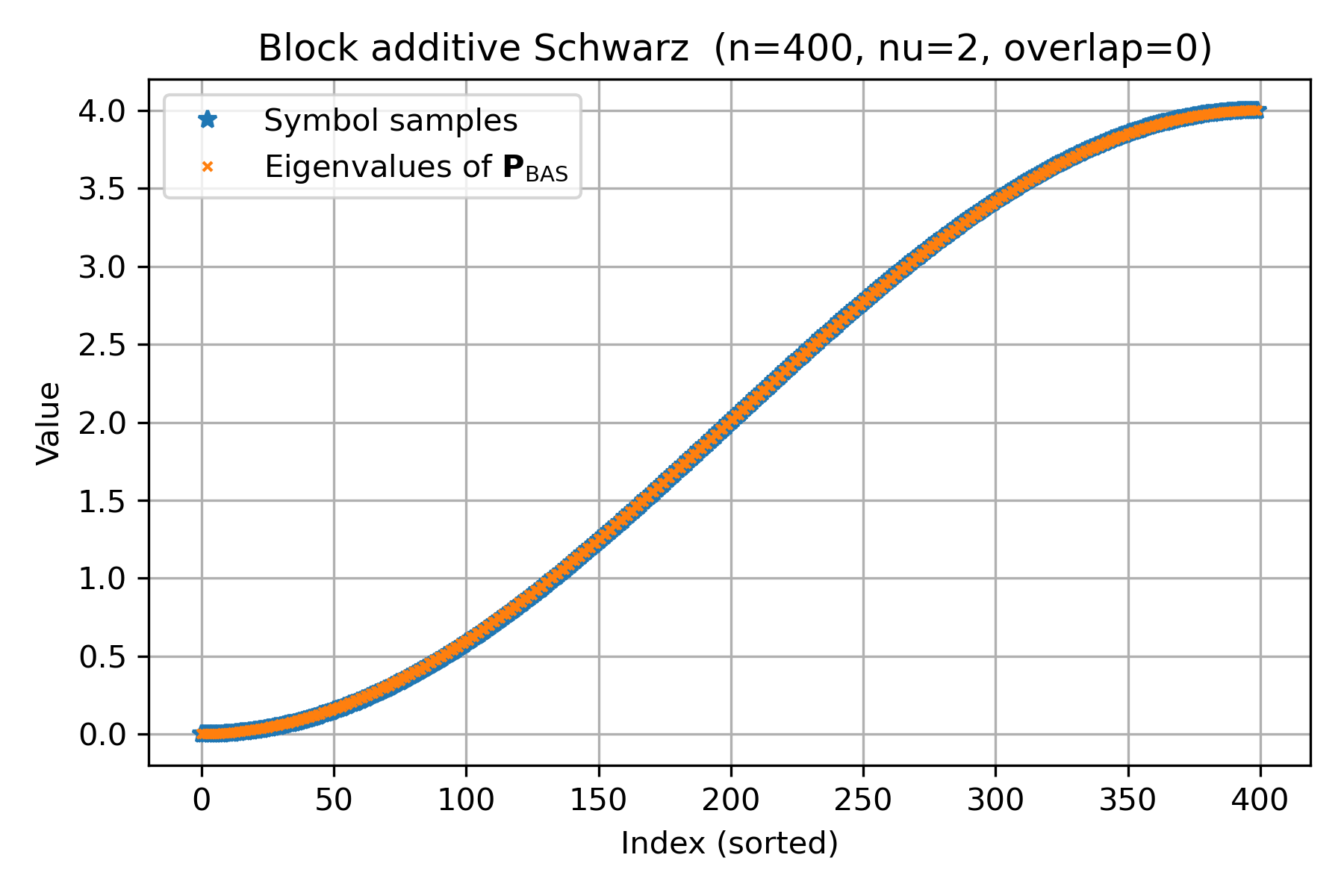}
    \includegraphics[width=0.49\textwidth]{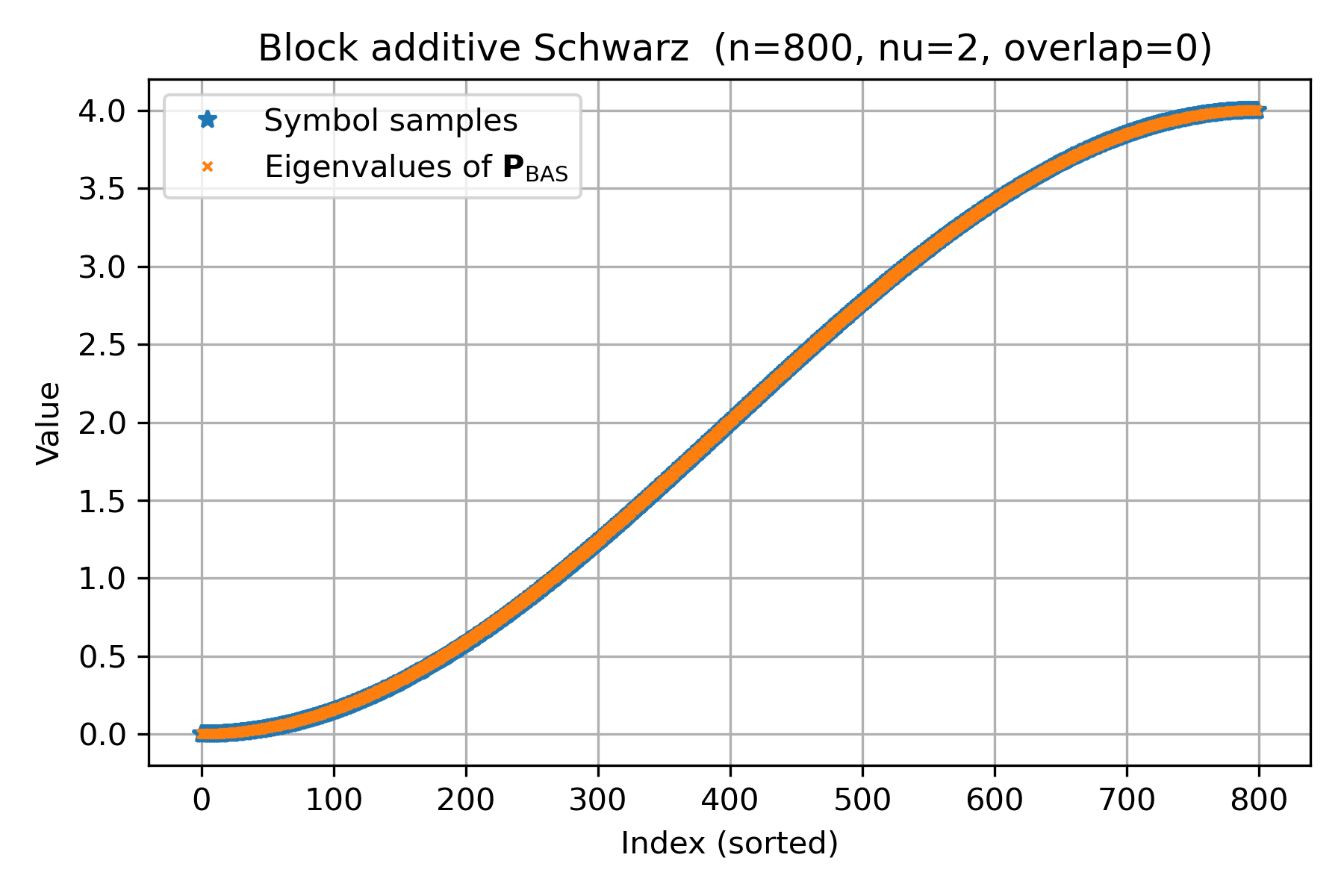}
    \caption{Comparison between the GLT symbol \((2 - 2 \cos \theta)\) and the eigenvalues of the block additive Schwarz preconditioner $P_{\mathrm{BAS},n}^{(\nu)}$ without overlap.
Left: $n=400$, $\nu=2$.
Right: $n=800$, $\nu=2$.}

    \label{fig:FD 1}
\end{figure}

\begin{figure}[H]
    \centering
    \includegraphics[width=0.49\textwidth]{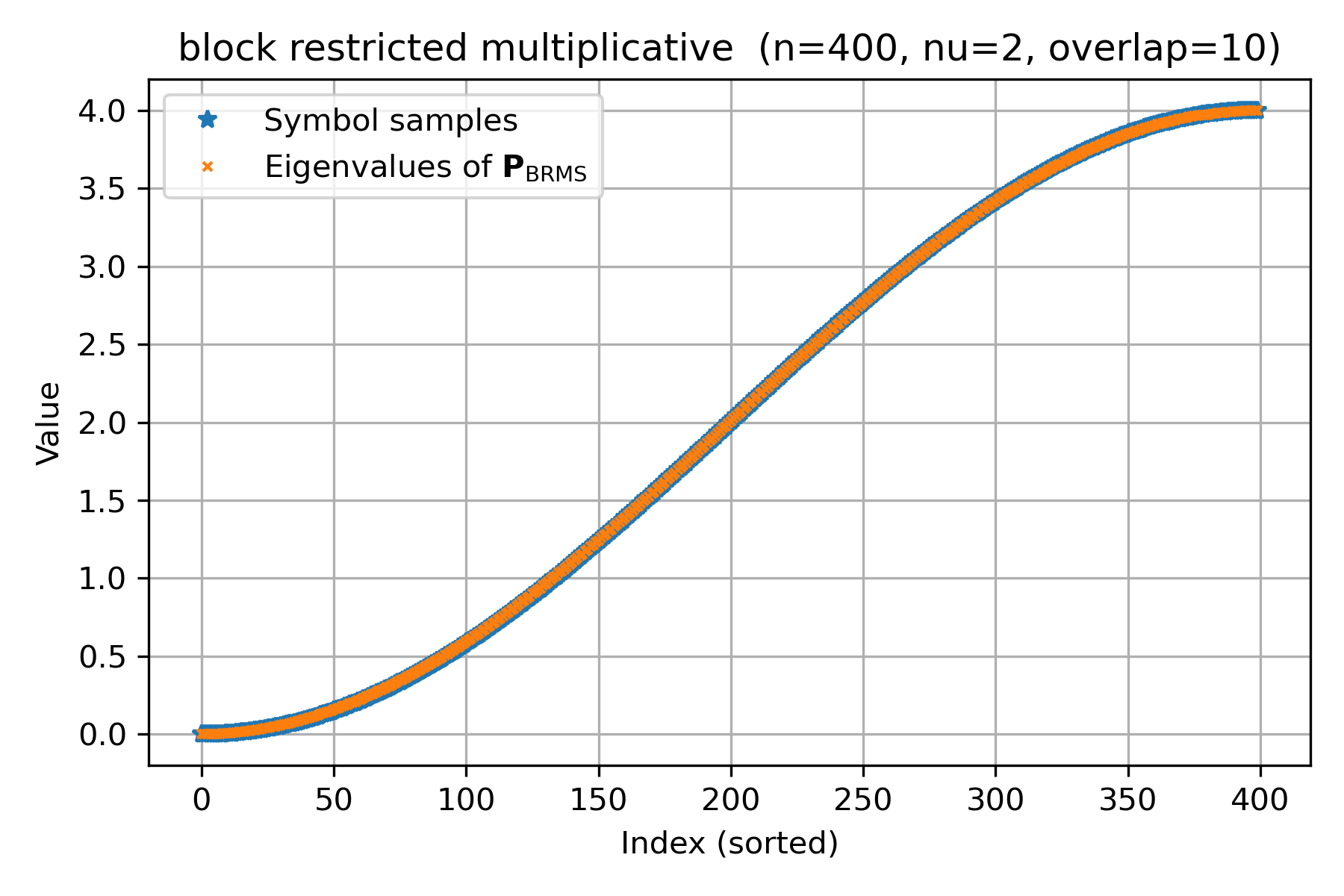}
    \includegraphics[width=0.49\textwidth]{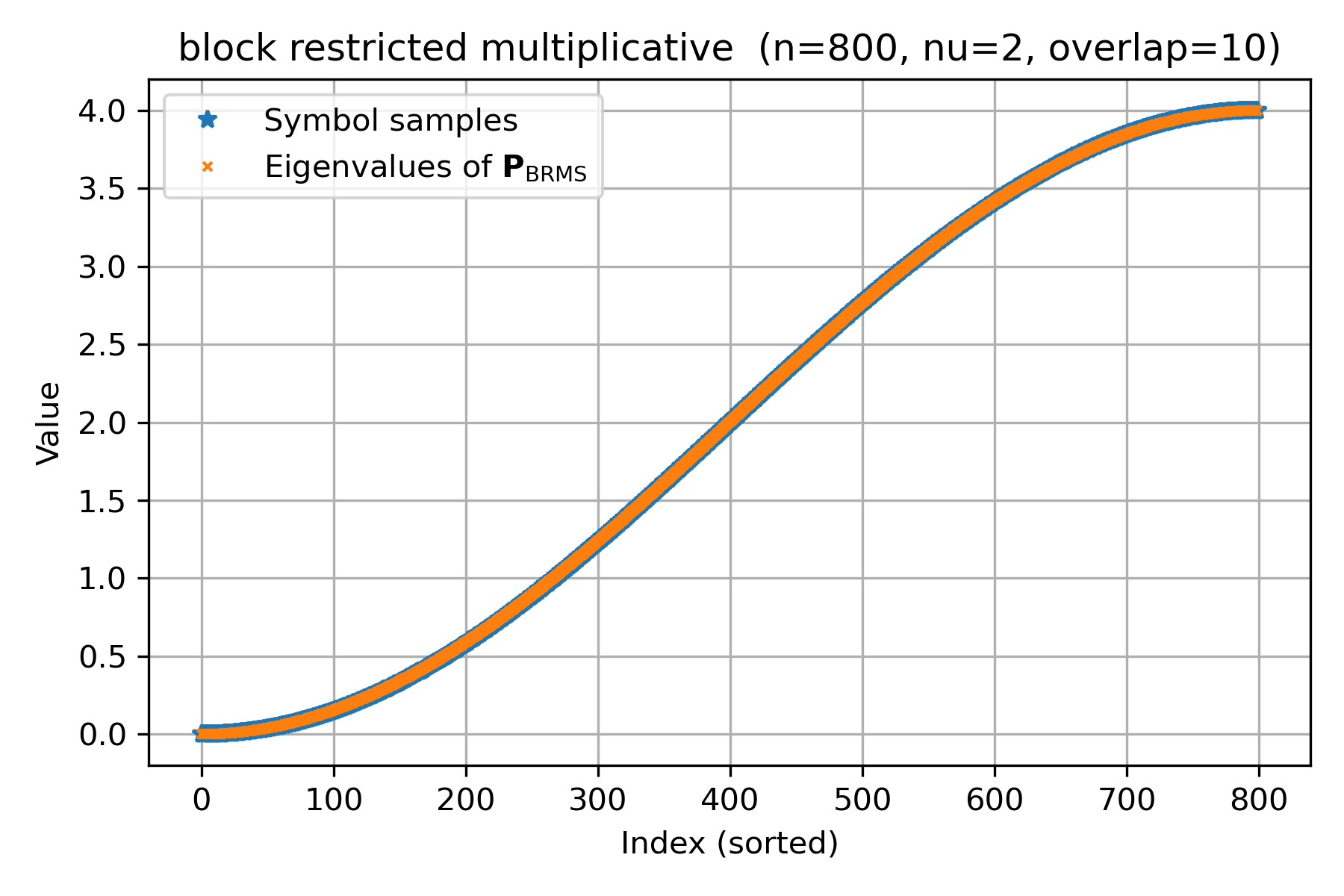}
    \caption{Comparison between the GLT symbol \((2 - 2 \cos \theta)\) and the eigenvalues of block restricted multiplicative Schwarz preconditioner $P_{\mathrm{BRMS},n}^{(\nu)}$ with overlap $o=10$.
Left: $n=400$, $\nu=2$.
Right: $n=800$, $\nu=2$.}

    \label{fig:FD 6}
\end{figure}

\begin{figure}[H]
    \centering
    \includegraphics[width=0.49\textwidth]{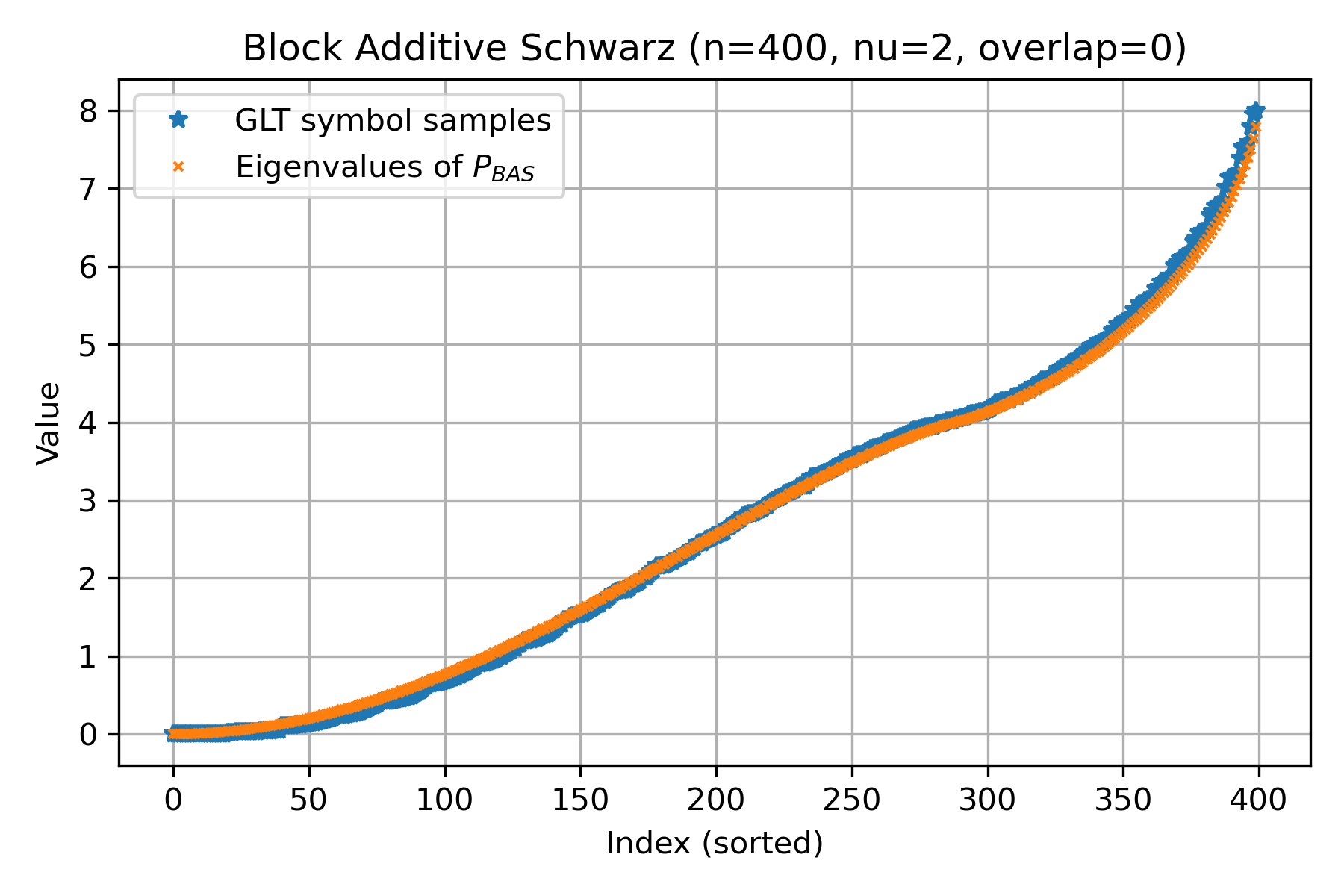}
    \includegraphics[width=0.49\textwidth]{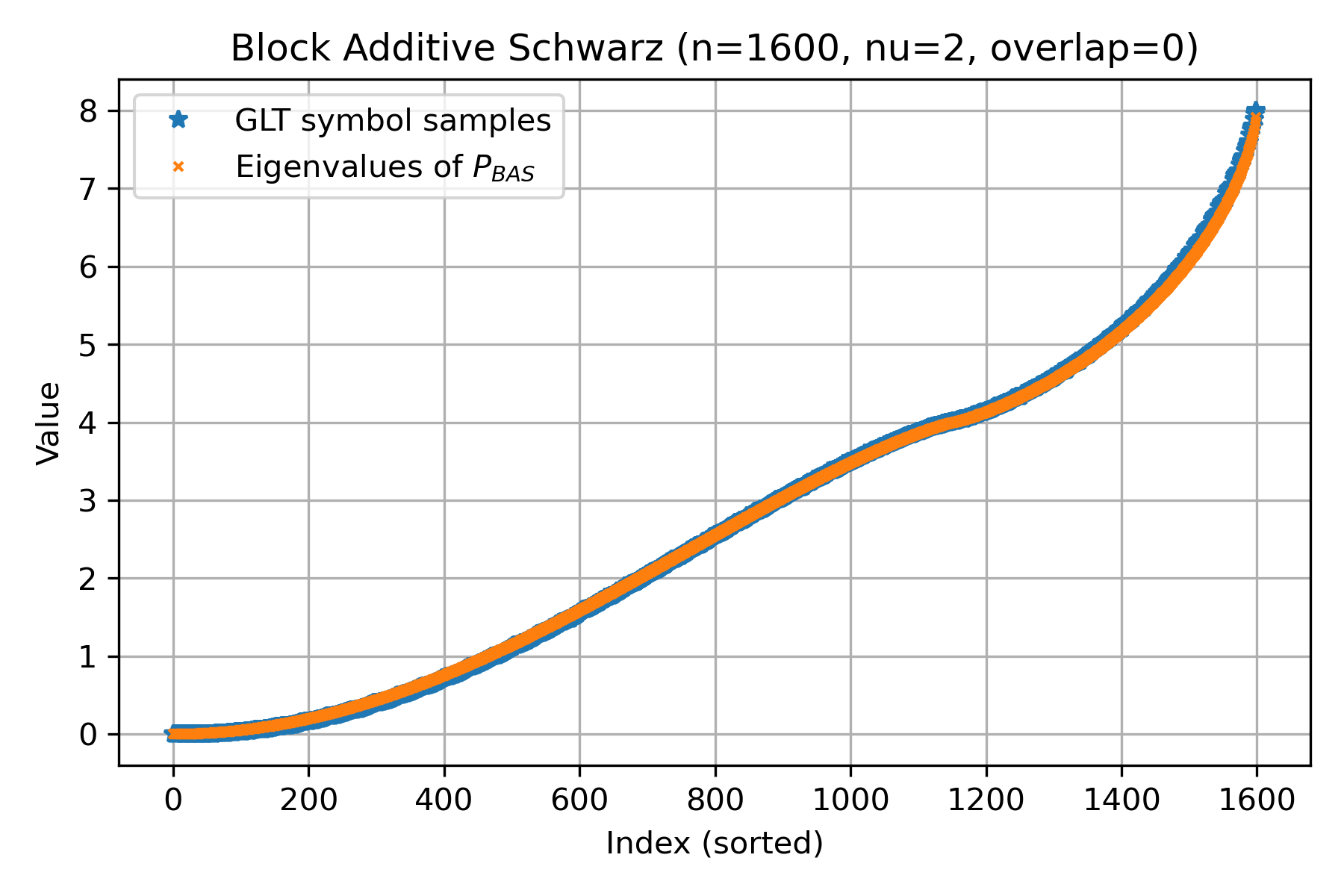}
    \caption{Comparison between the GLT symbol $(1+x^2)\,(2 - 2 \cos \theta)$ and the eigenvalues of the block additive Schwarz preconditioner \(P_{\mathrm{BAS},n}^{(\nu)}\) without overlap.
Left: $n=400$, $\nu=2$. Right: $n=1600$, $\nu=2$.
}

    \label{fig:FD_VC 1}
\end{figure}

\begin{figure}[H]
    \centering
    \includegraphics[width=0.49\textwidth]{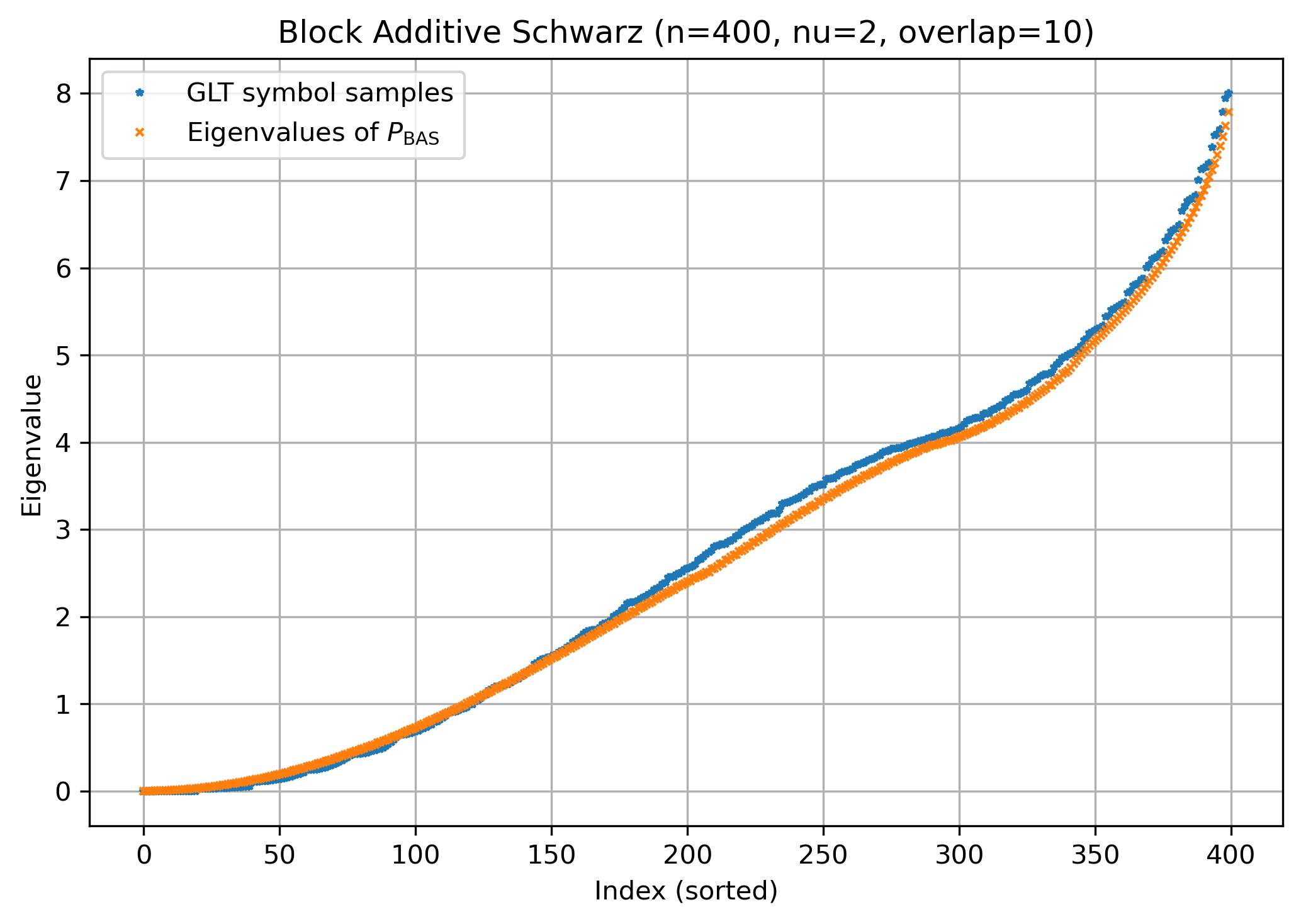}
    \includegraphics[width=0.49\textwidth]{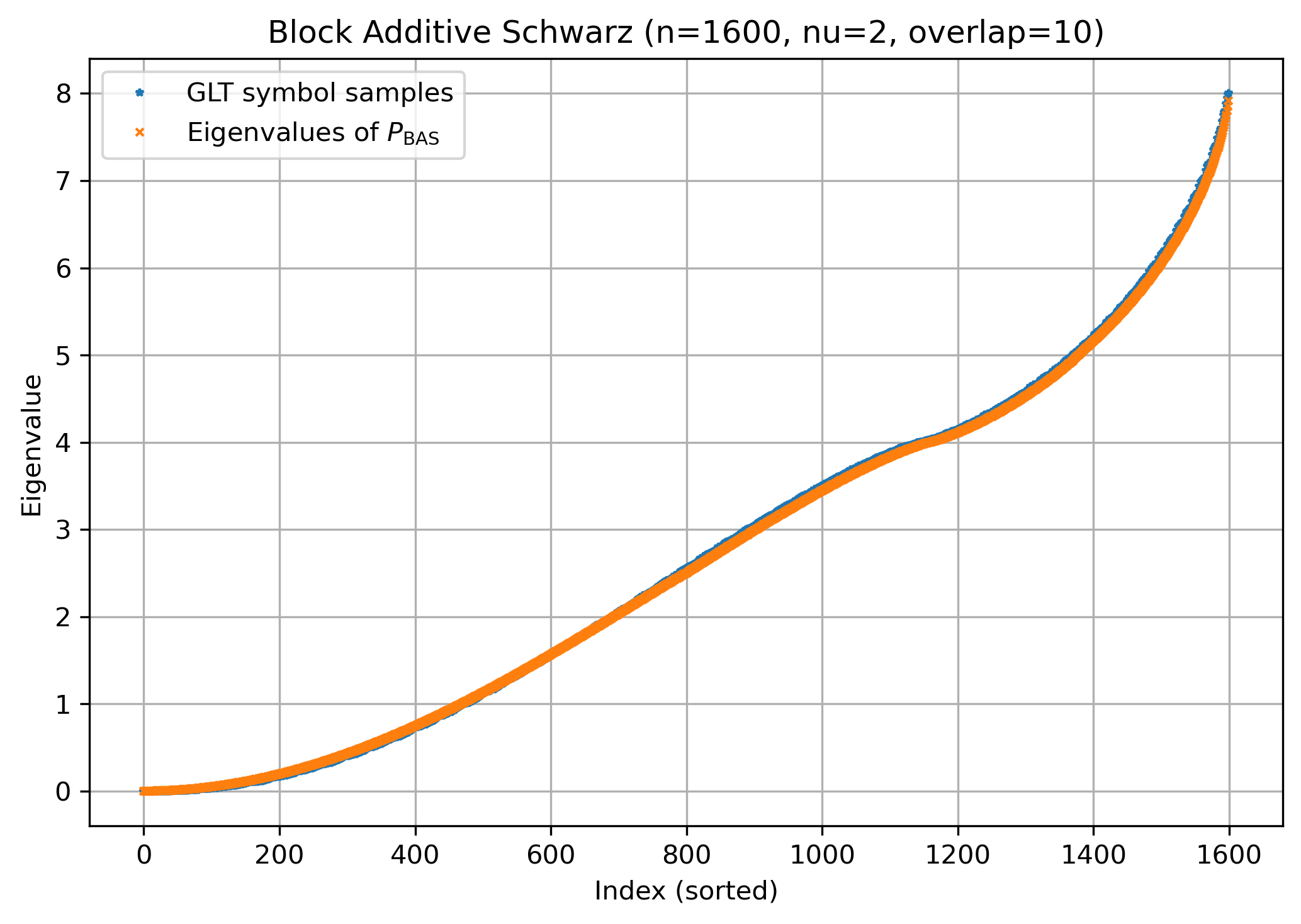}
    \caption{{Comparison between the GLT symbol \((1+x^2)\,(2 - 2 \cos \theta)\) and the eigenvalues of the block additive Schwarz preconditioner \(P_{\mathrm{BAS},n}^{(\nu)}\) with overlap $o=10$. Left:$n=400$, $\nu=2$. Right: $n=1600$, $\nu=2$.}}

    \label{fig:FD_VC 3}
\end{figure}

\begin{figure}[H]
    \centering
    \includegraphics[width=0.49\textwidth]{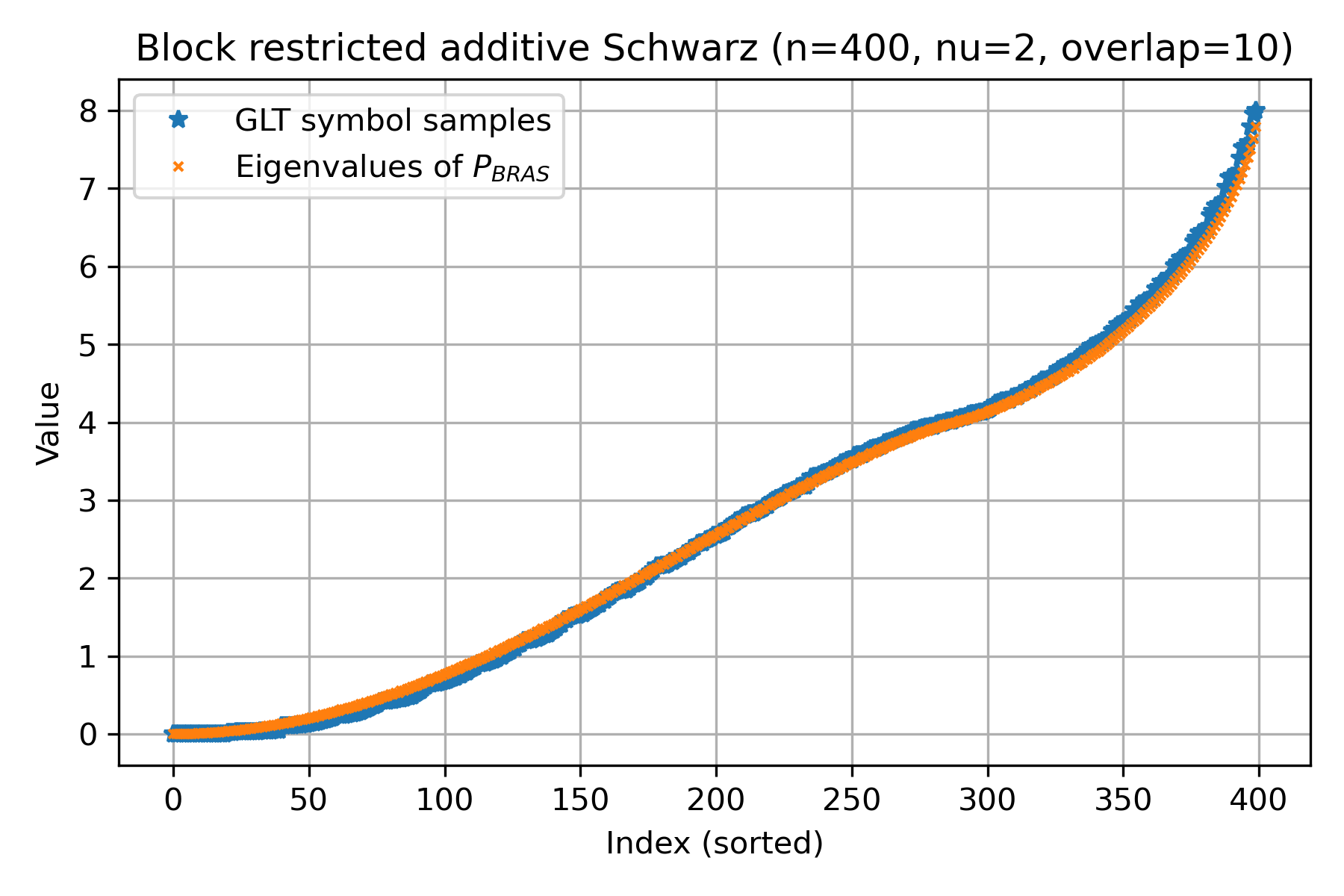}
    \includegraphics[width=0.49\textwidth]{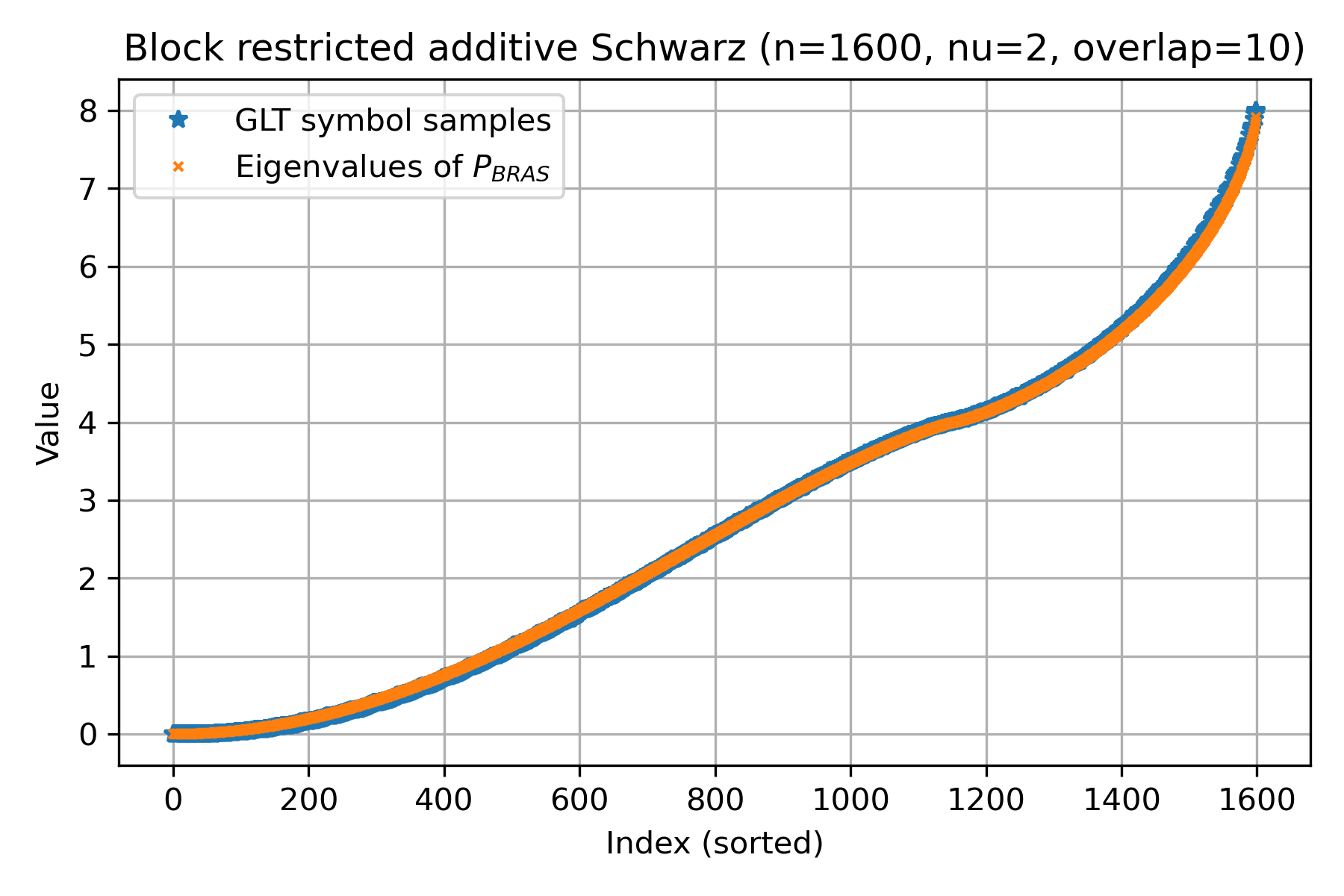}
    \caption{Comparison between the GLT symbol \((1+x^2)\,(2 - 2 \cos \theta)\) and the eigenvalues of the block restricted additive Schwarz preconditioner \(P_{\mathrm{BRAS},n}^{(\nu)}\) with overlap $o=10$.
Left: $n=400$, $\nu=2$. Right: $n=1600$, $\nu=2$.}

    \label{fig:FD_VC 5}
\end{figure}

\begin{figure}[H]
    \centering
    \includegraphics[width=0.49\textwidth]{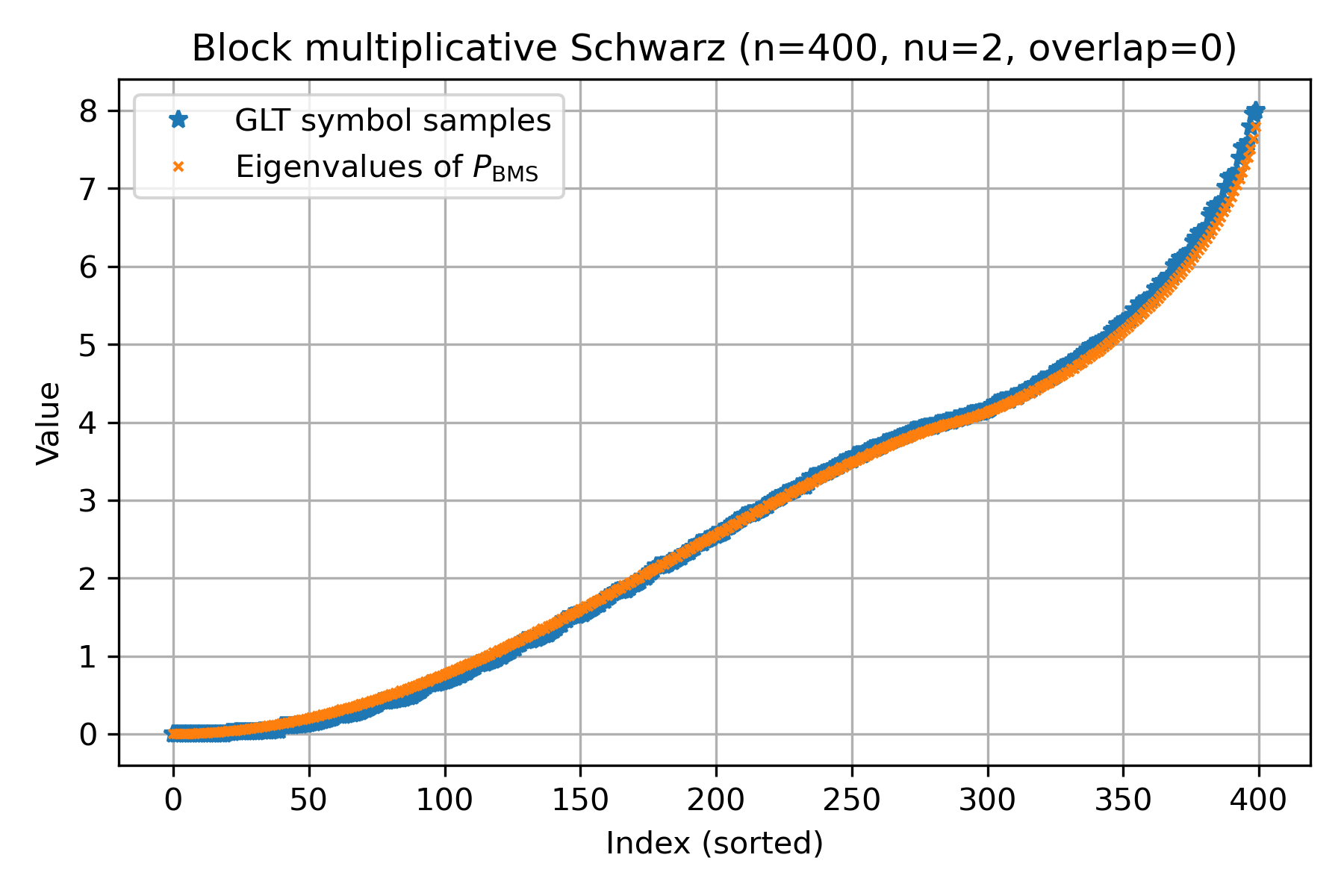}
    \includegraphics[width=0.49\textwidth]{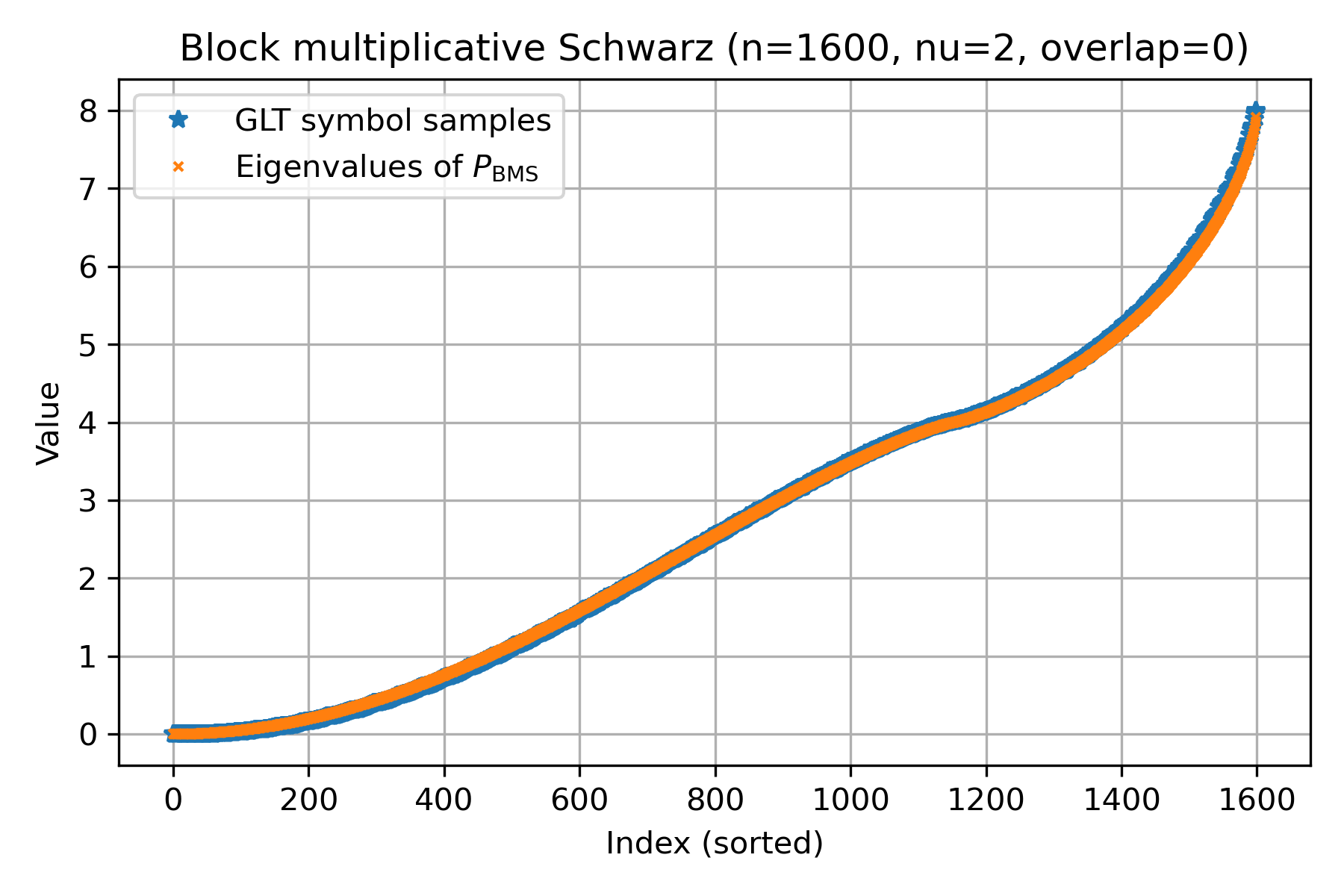}
    \caption{Comparison between the GLT symbol \((1+x^2)\,(2 - 2 \cos \theta)\) and the eigenvalues of the block multiplicative Schwarz preconditioner \(P_{\mathrm{BMS},n}^{(\nu)}\) without overlap.
Left: $n=400$, $\nu=2$. Right: $n=1600$, $\nu=2$.}

    \label{fig:FD_VC 7}
\end{figure}

\begin{figure}[H]
    \centering
    \includegraphics[width=0.49\textwidth]{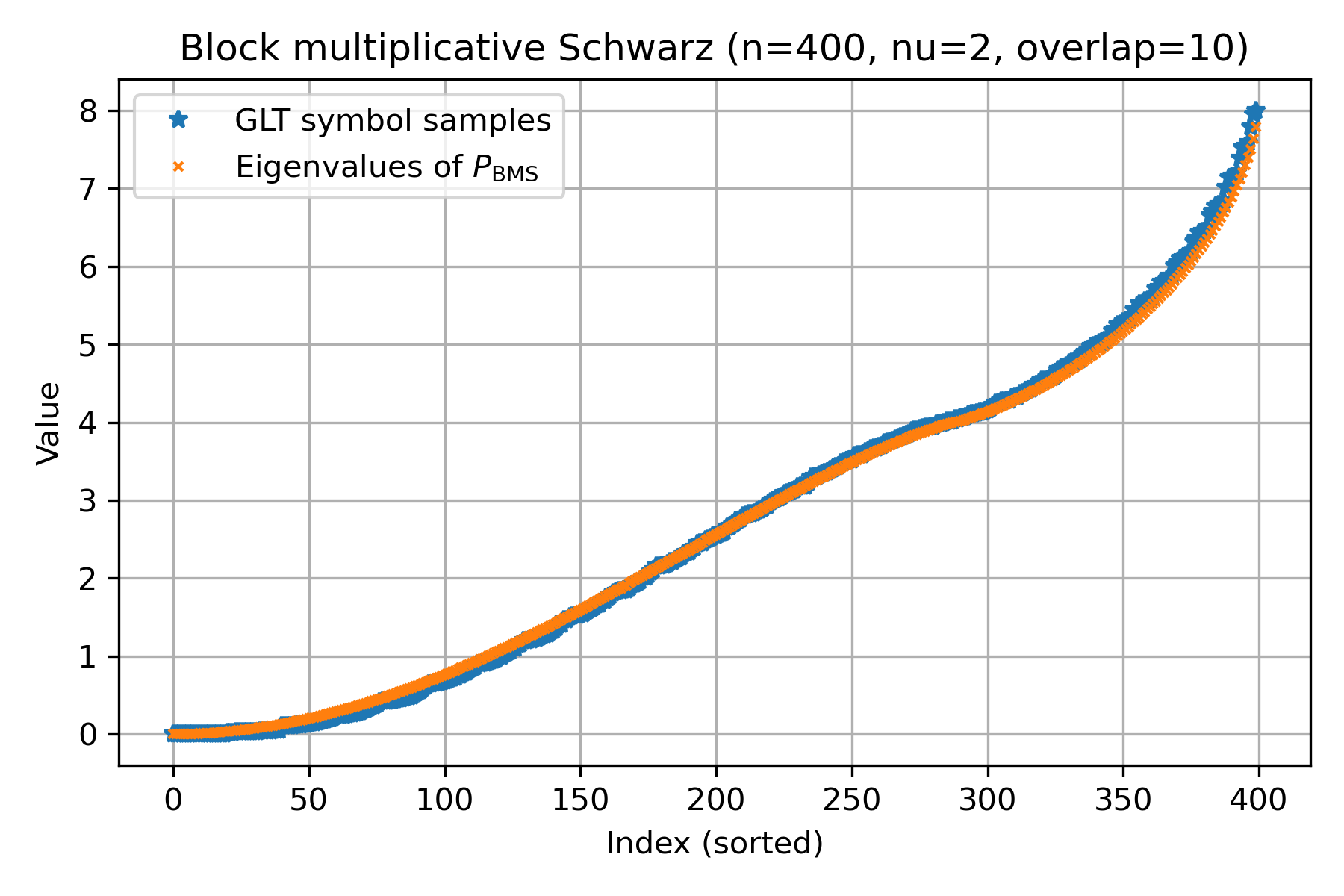}
    \includegraphics[width=0.49\textwidth]{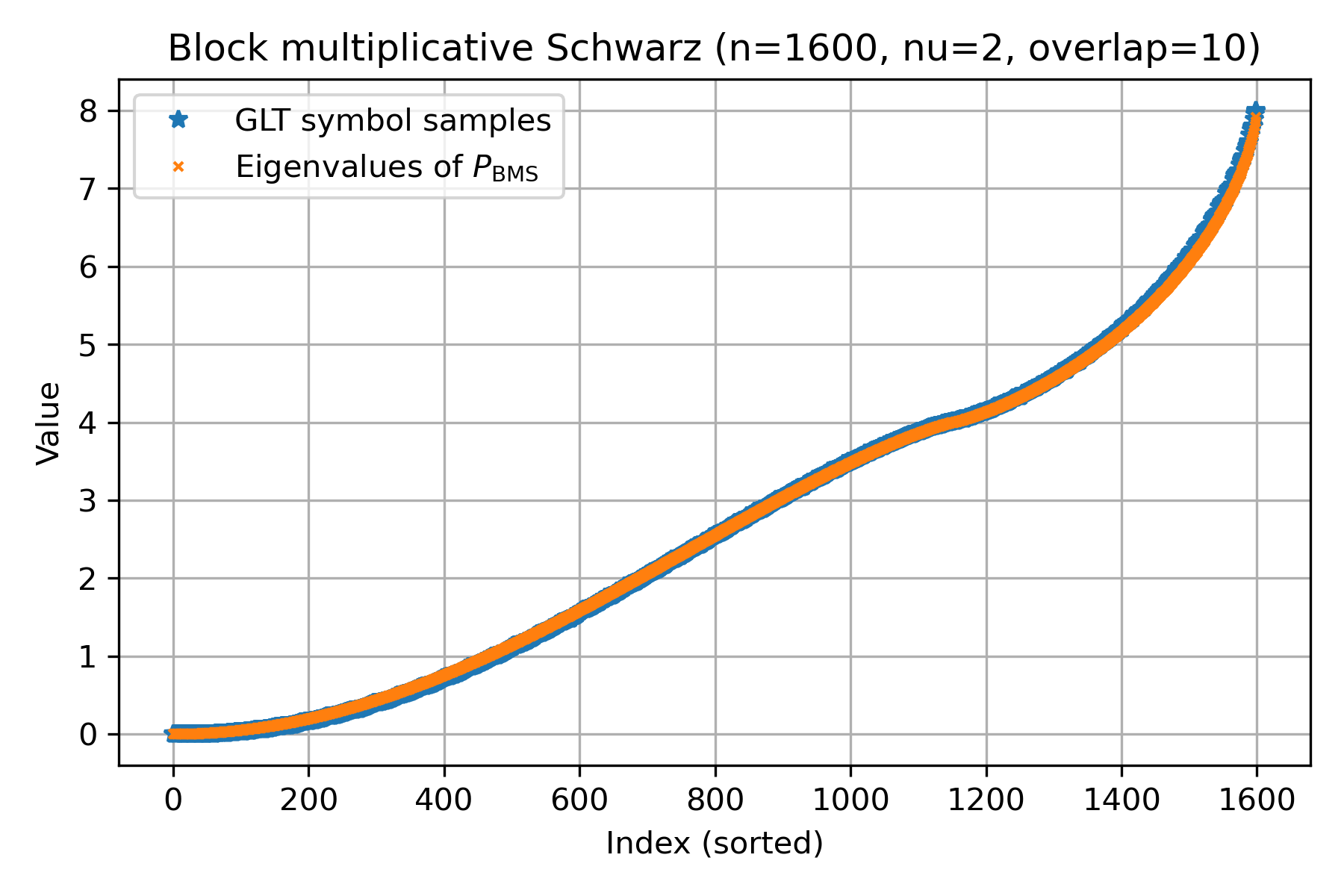}
    \caption{Comparison between the GLT symbol \((1+x^2)\,(2 - 2 \cos \theta)\) and the eigenvalues of the block multiplicative Schwarz preconditioner \(P_{\mathrm{BMS},n}^{(\nu)}\) with overlap $o=10$.
Left: $n=400$, $\nu=2$. Right: $n=1600$, $\nu=2$.}

    \label{fig:FD_VC 9}
\end{figure}

\begin{figure}[H]
    \centering
    \includegraphics[width=0.49\textwidth]{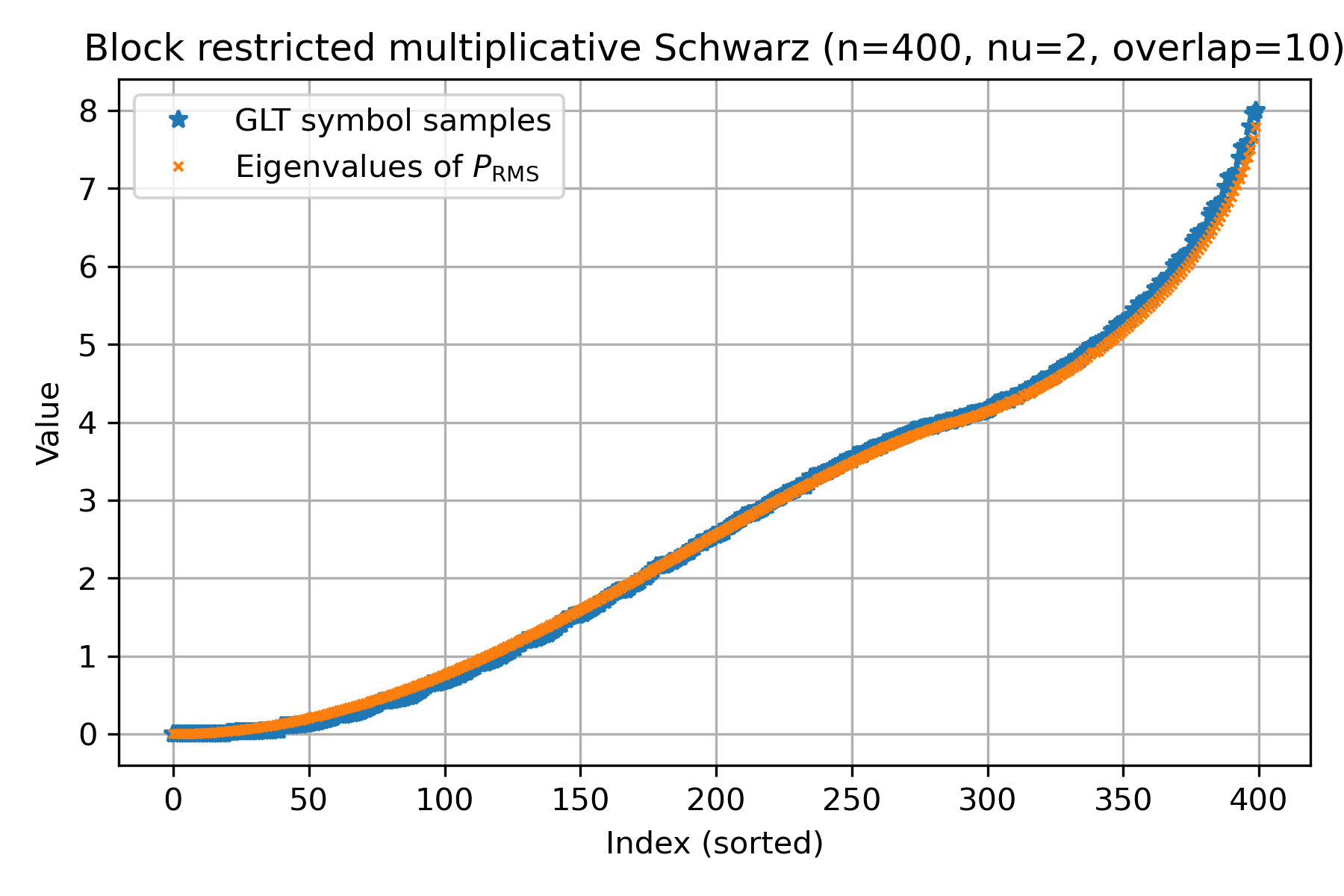}
    \includegraphics[width=0.49\textwidth]{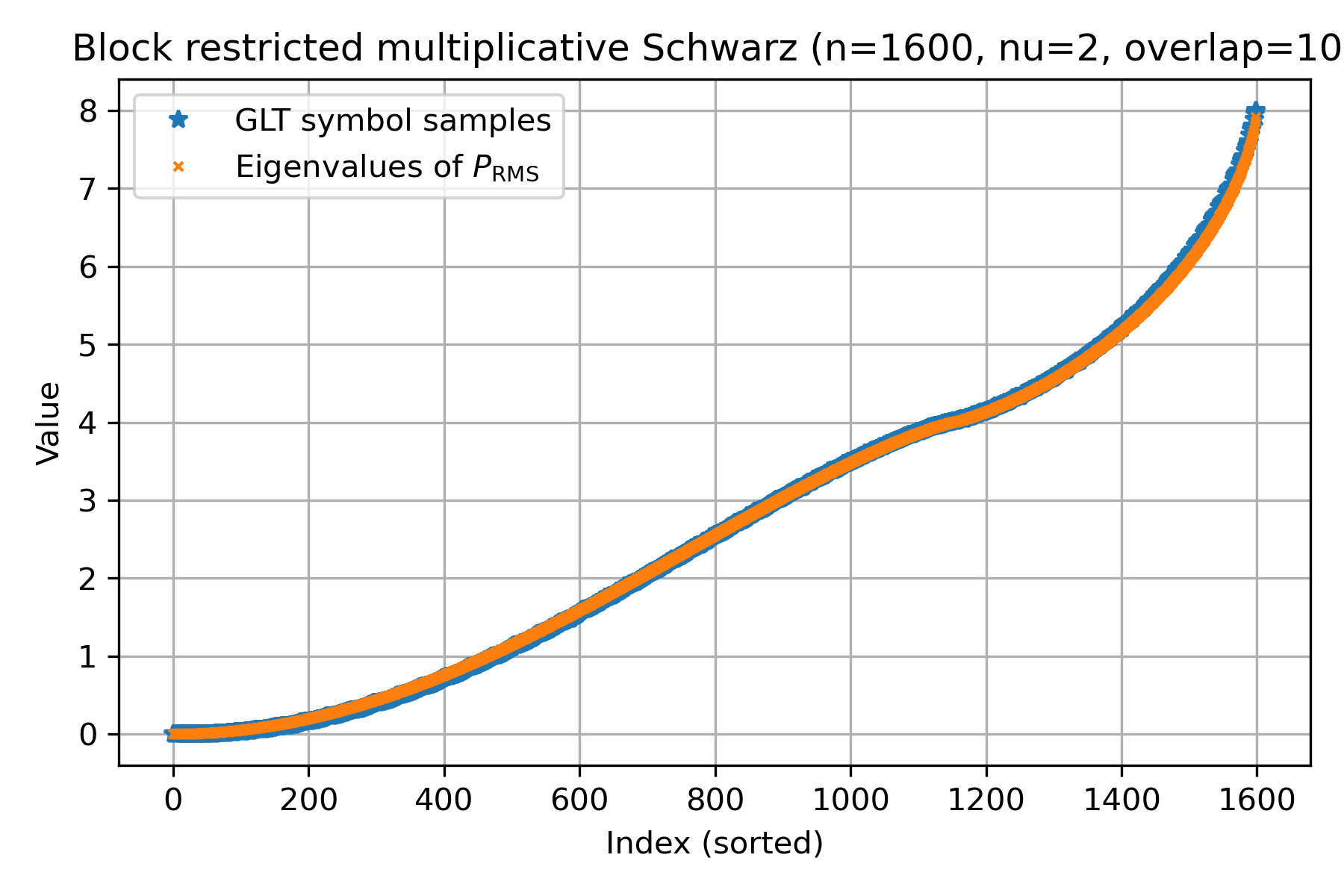}
    \caption{Comparison between the GLT symbol \((1+x^2)\,(2 - 2 \cos \theta)\) and the eigenvalues of the block restricted multiplicative Schwarz preconditioner \(P_{\mathrm{BRMS},n}^{(\nu)}\) with overlap $o=10$.
Left: $n=400$, $\nu=2$. Right: $n=1600$, $\nu=2$.}

    \label{fig:FD_VC 10}
     \end{figure}

Tables~\ref{tab:cardinal1}--\ref{tab:cardinal3} report the clustering of
eigenvalues of \(\left\{  (P_{\star, n}^{(\nu)}(A_n))^{-1} A_n \right\}_n\) around $1$, measured by

\[
\frac{\#\{j : |\lambda_j((P_{\star, n}^{(\nu)}(A_n))^{-1} A_n) - 1| > \varepsilon\}}{n},
\]
for \(\star \in \{\mathrm{BAS}, \mathrm{BMS}\}\).
{Tables~\ref{tab:cardinal2}--\ref{tab:cardinal4} report the same clustering without normalization
\[
\#\{j : |\lambda_j((P_{\star, n}^{(\nu)}(A_n))^{-1} A_n) - 1| > \varepsilon\},
\]
for \(\star \in \{\mathrm{BAS}, \mathrm{BMS}\}\), considering various values
of \(n\), \(\nu\), and overlap \(o = 5\).}

\begin{table}[H]
\centering
\resizebox{0.7\textwidth}{!}{%
\begin{tabular}{l|lccccccc}
\toprule
$\nu$ / $\varepsilon$ & $n=40$ & $n=80$ & $n=160$ & $n=320$ & $n=640$ & $n=1280$ & $n=2560$ \\
\midrule
$\nu=2$/ $\varepsilon=1.0e^{-01}$ & 0.30 & 0.15 & 0.07 & 0.04 & 0.02 & 0.01 & 0.00 \\
$\nu=2$/ $\varepsilon=5.0e^{-02}$ & 0.30 & 0.15 & 0.07 & 0.04 & 0.02 & 0.01 & 0.00 \\
$\nu=2$/ $\varepsilon=2.5e^{-02}$ & 0.30 & 0.15 & 0.07 & 0.04 & 0.02 & 0.01 & 0.00 \\
\midrule
$\nu=4$/ $\varepsilon=1.0e^{-01}$ & 0.80 & 0.45 & 0.23 & 0.11 & 0.06 & 0.03 & 0.01 \\
$\nu=4$/ $\varepsilon=5.0e^{-02}$ & 0.80 & 0.45 & 0.23 & 0.11 & 0.06 & 0.03 & 0.01 \\
$\nu=4$/ $\varepsilon=2.5e^{-02}$ & 0.80 & 0.45 & 0.23 & 0.11 & 0.06 & 0.03 & 0.01 \\
\midrule
$\nu=8$/ $\varepsilon=1.0e^{-01}$ & 1.00 & 0.89 & 0.53 & 0.26 & 0.13 & 0.07 & 0.03 \\
$\nu=8$/ $\varepsilon=5.0e^{-02}$ & 1.00 & 0.90 & 0.53 & 0.26 & 0.13 & 0.07 & 0.03 \\
$\nu=8$/ $\varepsilon=2.5e^{-02}$ & 1.00 & 0.90 & 0.53 & 0.26 & 0.13 & 0.07 & 0.03 \\
\bottomrule
\end{tabular}}
\caption{
Clustering of the eigenvalues of
\(\left\{ (P_{\mathrm{BAS}, n}^{(\nu)}(A_n))^{-1} A_n\right\}_n\) around $1$, measured by
\(\frac{\#\{j : |\lambda_j((P_{\mathrm{BAS}, n}^{(\nu)}(A_n))^{-1} A_n) - 1| > \varepsilon\}}{n}\),
for various \(n\) and \(\nu\) with overlap $o = 5.$ }

\label{tab:cardinal1}
\end{table}

\begin{table}[H]
\centering
\resizebox{0.7\textwidth}{!}{%
\begin{tabular}{l|lccccccc}
\toprule
$\nu$ / $\varepsilon$ & $n=40$ & $n=80$ & $n=160$ & $n=320$ & $n=640$ & $n=1280$ & $n=2560$ \\
\midrule
$\nu=2$/ $\varepsilon=1.0e^{-01}$ & 12 & 12 & 12 & 12 & 12 & 12 & 12 \\
$\nu=2$/ $\varepsilon=5.0e^{-02}$ & 12 & 12 & 12 & 12 & 12 & 12 & 12 \\
$\nu=2$/ $\varepsilon=2.5e^{-02}$ & 12 & 12 & 12 & 12 & 12 & 12 & 12 \\
\midrule
$\nu=4$/ $\varepsilon=1.0e^{-01}$ & 32 & 36 & 36 & 36 & 36 & 36 & 36 \\
$\nu=4$/$\varepsilon=5.0e^{-02}$ & 32 & 36 & 36 & 36 & 36 & 36 & 36 \\
$\nu=4$/ $\varepsilon=2.5e^{-02}$ & 32 & 36 & 36 & 36 & 36 & 36 & 36 \\
\midrule
$\nu=8$/ $\varepsilon=1.0e^{-01}$ & 40 & 71 & 84 & 84 & 84 & 84 & 84 \\
$\nu=8$/ $\varepsilon=5.0e^{-02}$ & 40 & 72 & 84 & 84 & 84 & 84 & 84 \\
$\nu=8$/ $\varepsilon=2.5e^{-02}$ & 40 & 72 & 84 & 84 & 84 & 84 & 84 \\

\bottomrule
\end{tabular}}
\caption{Clustering of the eigenvalues of
\(\left\{ (P_{\mathrm{BAS}, n}^{(\nu)}(A_n))^{-1} A_n\right\}_n\) around $1$, measured by
$
\#\{j : |\lambda_j((P_{\mathrm{BAS}, n}^{(\nu)}(A_n))^{-1} A_n) - 1| > \varepsilon\},
$
for various values of \(n\) and \(\nu\) with overlap \(o = 5\).}
\label{tab:cardinal2}
\end{table}

\begin{table}[H]
\centering
\resizebox{0.7\textwidth}{!}{%
\begin{tabular}{l|lccccccc}
\toprule
$\nu$ / $\varepsilon$ & $n=40$ & $n=80$ & $n=160$ & $n=320$ & $n=640$ & $n=1280$ & $n=2560$ \\
\midrule
$\nu=2$/ $\varepsilon=1.0e^{-01}$ & 0.03 & 0.01 & 0.01 & 0.00 & 0.00 & 0.00 & 0.00 \\
$\nu=2$/ $\varepsilon=5.0e^{-02}$ & 0.03 & 0.01 & 0.01 & 0.00 & 0.00 & 0.00 & 0.00 \\
$\nu=2$/ $\varepsilon=2.5e^{-02}$ & 0.03 & 0.01 & 0.01 & 0.00 & 0.00 & 0.00 & 0.00 \\
\midrule
$\nu=4$/ $\varepsilon=1.0e^{-01}$ & 0.03 & 0.04 & 0.02 & 0.01 & 0.00 & 0.00 & 0.00 \\
$\nu=4$/ $\varepsilon=5.0e^{-02}$ & 0.03 & 0.04 & 0.02 & 0.01 & 0.00 & 0.00 & 0.00 \\
$\nu=4$/ $\varepsilon=2.5e^{-02}$ & 0.05 & 0.04 & 0.02 & 0.01 & 0.00 & 0.00 & 0.00 \\
\midrule
$\nu=8$/ $\varepsilon=1.0e^{-01}$ & 0.03 & 0.04 & 0.04 & 0.02 & 0.01 & 0.01 & 0.00 \\
$\nu=8$/ $\varepsilon=5.0e^{-02}$ & 0.05 & 0.04 & 0.04 & 0.02 & 0.01 & 0.01 & 0.00 \\
$\nu=8$/ $\varepsilon=2.5e^{-02}$ & 0.05 & 0.04 & 0.04 & 0.02 & 0.01 & 0.01 & 0.00 \\

\bottomrule
\end{tabular}}
\caption{Clustering of the eigenvalues of
\(\left\{ (P_{\mathrm{BMS}, n}^{(\nu)}(A_n))^{-1} A_n\right\}_n\) around $1$, measured by
\(
\frac{\#\{j : |\lambda_j((P_{\mathrm{BMS}, n}^{(\nu)}(A_n))^{-1} A_n) - 1| > \varepsilon\}}{n},
\)
for various values of \(n\) and \(\nu\) with overlap \(o = 5\).
}
\label{tab:cardinal3}
\end{table}

\begin{table}[H]
\centering
\resizebox{0.7\textwidth}{!}{%
\begin{tabular}{l|lccccccc}
\toprule
$\nu$ / $\varepsilon$ & $n=40$ & $n=80$ & $n=160$ & $n=320$ & $n=640$ & $n=1280$ & $n=2560$ \\
\midrule
$\nu=2$/ $\varepsilon=1.0e^{-01}$ & 1 & 1 & 1 & 1 & 1 & 1 & 1 \\
$\nu=2$/ $\varepsilon=5.0e^{-02}$ & 1 & 1 & 1 & 1 & 1 & 1 & 1 \\
$\nu=2$/ $\varepsilon=2.5e^{-02}$ & 1 & 1 & 1 & 1 & 1 & 1 & 1 \\
\midrule
$\nu=4$/ $\varepsilon=1.0e^{-01}$ & 1 & 3 & 3 & 3 & 3 & 3 & 3 \\
$\nu=4$/ $\varepsilon=5.0e^{-02}$ & 1 & 3 & 3 & 3 & 3 & 3 & 3 \\
$\nu=4$/ $\varepsilon=2.5e^{-02}$ & 2 & 3 & 3 & 3 & 3 & 3 & 3 \\
\midrule
$\nu=8$/ $\varepsilon=1.0e^{-01}$ & 1 & 3 & 6 & 7 & 7 & 7 & 7 \\
$\nu=8$/ $\varepsilon=5.0e^{-02}$ & 2 & 3 & 7 & 7 & 7 & 7 & 7 \\
$\nu=8$/ $\varepsilon=2.5e^{-02}$ & 2 & 3 & 7 & 7 & 7 & 7 & 7 \\

\bottomrule
\end{tabular}}
\caption{Clustering of the eigenvalues of
\(\left\{ (P_{\mathrm{BMS}, n}^{(\nu)}(A_n))^{-1} A_n\right\}_n\) around $1$, measured by
\(
\#\{j : |\lambda_j((P_{\mathrm{BMS}, n}^{(\nu)}(A_n))^{-1} A_n) - 1| > \varepsilon\},
\)
for various values of \(n\) and \(\nu\) with overlap \(o = 5\).
}
\label{tab:cardinal4}
\end{table}
\vspace{-0.9cm}

The number $s$ in item~(A) is given by $s = 1$, we follow the program in item~(B). The results are collected in Tables~\ref{FD BAS 1}--~\ref{FD BRMS 1}

\begin{table}[H]
\centering
\resizebox{0.69\textwidth}{!}{%
\begin{tabular}{llccccccc}
\toprule
Method & $\nu$ & $n=40$ & $n=80$ & $n=160$ & $n=320$ & $n=640$ & $n=1280$ & $n=2560$ \\
\midrule

\multirow{4}{*}{PCG}
& 2 & 4 & 4 & 4 & 4 & 4 & 4 & 4 \\
 & 4 & 8 & 8 & 8 & 8 & 8 & 8 & 8 \\
 & 8 & 10 & 14 & 16 & 16 & 16 & 17 & 17 \\
 & 16 & nac & 15 & 22 & 28 & 32 & 33 & 33 \\

\midrule
\multirow{4}{*}{PGMRES}
&2 & 4 & 4 & 4 & 4 & 4 & 4 & 4 \\
 & 4 & 8 & 8 & 8 & 8 & 8 & 8 & 15 \\
 & 8 & 15 & 14 & 16 & 23 & 16 & 21 & 17 \\
 & 16 & nac & 17 & 34 & 60 & 120 & 140 & 125 \\
\bottomrule
\end{tabular}}
\caption{Number of iterations for PCG and PGMRES with $P_{BAS, n}^{(\nu )}(A_n)$, with overlap $o=5$.}
\label{FD BAS 1}
\end{table}

\begin{table}[H]
\centering
\resizebox{0.68\textwidth}{!}{%
\begin{tabular}{llccccccc}
\toprule
\textbf{Method} & $\nu$ & $n=40$ & $n=80$ & $n=160$ & $n=320$ & $n=640$ & $n=1280$ & $n=2560$ \\

\midrule
\multirow{4}{*}{PGMRES}
 &2 & 2 & 2 & 2 & 2 & 2 & 2 & 4 \\
 & 4 & 4 & 4 & 4 & 4 & 4 & 7 & 8 \\
 & 8 & 5 & 8 & 8 & 8 & 8 & 16 & 9 \\
 & 16 & nac & 12 & 16 & 16 & 16 & 17 & 21 \\
\bottomrule
\end{tabular}}
\caption{Number of iterations for PGMRES with $P_{BMS, n}^{(\nu )}(A_n)$, with overlap $o=5$.}
\label{FD BSM1}
\end{table}

\begin{table}[H]
\centering
\resizebox{0.68\textwidth}{!}{%
\begin{tabular}{llccccccc}
\toprule
\textbf{Method} & $\nu$ & $n=40$ & $n=80$ & $n=160$ & $n=320$ & $n=640$ & $n=1280$ & $n=2560$ \\
\midrule

\multirow{4}{*}{PGMRES} & 2 & 3 & 3 & 3 & 3 & 3 & 3 & 3 \\
 & 4 & 7 & 7 & 7 & 7 & 7 & 7 & 14 \\
 & 8 & 16 & 13 & 15 & 15 & 15 & 28 & 16 \\
 &  16 & nac& 29 & 23 & 63 & 104 & 147 & 126 \\
\bottomrule
\end{tabular}}
\caption{Number of iterations PGMRES with $P_{BRAS, n}^{(\nu )}(A_n)$, with overlap $o=5$.}
\label{FD BRAS 1}
\end{table}

\begin{table}[H]
\centering
\resizebox{0.68\textwidth}{!}{%
\begin{tabular}{llccccccc}
\toprule
\textbf{Method} & $\nu$ & $n=40$ & $n=80$ & $n=160$ & $n=320$ & $n=640$ & $n=1280$ & $n=2560$ \\
\midrule

\multirow{4}{*}{PGMRES} & 2 & 2 & 2 & 2 & 2 & 2 & 2 & 4 \\
 & 4 & 4 & 4 & 4 & 4 & 4 & 8 & 8 \\
 & 8 & 10 & 8 & 8 & 8 & 10 & 15 & 9 \\
 & 16 & nac & 17 & 16 & 16 & 18 & 17 & 30 \\

\bottomrule
\end{tabular}}
\caption{Number of iterations PGMRES with $P_{BRMS, n}^{(\nu )}(A_n)$, with overlap $o=5$.}
\label{FD BRMS 1}
\end{table}

\end{example}

\begin{example}[High-order B-spline Finite Element discretization with \(s \ge 2\)]\label{IgA_1d}
We consider again the same model problem as in Example~\eqref{eq:S-L} with $a(x) =1$.
Here, however, instead of the standard hat functions, the basis functions
\(\{\varphi_i\}_{i=1}^n\) are chosen as piecewise polynomials of degree
\(p \ge 1\). More precisely, we employ B-spline basis functions associated with a prescribed
knot vector, which is defined as follows.
\(
\boldsymbol{\Xi} = \{\xi_1, \xi_2, \ldots, \xi_{n+p+1}\},
\)
where repeated knots are allowed. Without loss of generality, we assume in the following that
\(
\xi_1 = 0 \quad \text{and} \quad \xi_{n+p+1} = 1.
\)
We say that the knot vector $\boldsymbol{\Xi}$ is a \emph{$p$-open knot vector} if the first and last knots are repeated $p+1$ times, that is,
\(
\xi_1 = \cdots = \xi_{p+1}
\quad \text{and} \quad
\xi_{n+1} = \cdots = \xi_{n+p+1}.
\)
From the knot vector $\boldsymbol{\Xi}$, B-spline basis functions of degree are defined following the well-known Cox--de Boor recursive formula, according to the setting presented in \cite{Barbarino2020,tom}.

 We begin with the case $p=2$, and according to the notation in \cite{Barbarino2020,tom}, the entries of the stiffness matrix $K_n$ are defined by
\[
(K_n)_{ij}
:= \int_{0}^{1} B'_{i,2}(\xi)\, B'_{j,2}(\xi)\, d\xi,
\qquad i,j = 2,\ldots,2n.
\]
In this setting, the theory of GLT sequences leads to the relation \cite{Barbarino2020,tom}
\begin{equation}\label{GLT:relation5}
\left\{ \frac{1}{n} K_n \right\}_n \sim_{\mathrm{GLT}}
f(\theta)
:= \frac{1}{3}
\begin{bmatrix}
4 & -2 - 2 e^{i\theta} \\[2mm]
-2 - 2 e^{-i\theta} & 8 - 4\cos\theta
\end{bmatrix}.
\end{equation}
The theoretical analysis developed in this paper also confirms that all classical block preconditioners under consideration exhibit the predicted asymptotic behavior. More precisely, for each preconditioner $P_{\star,n}^{(\nu)}$, the associated matrix sequence satisfies
\[
\{P_{\star,n}^{(\nu)}\}_n \sim_{\mathrm{GLT}} f(\theta)
:= \frac{1}{3}
\begin{bmatrix}
4 & -2 - 2 e^{i\theta} \\[2mm]
-2 - 2 e^{-i\theta} & 8 - 4\cos \theta
\end{bmatrix},
\qquad
\star \in \{\mathrm{BJ}, \mathrm{BAS}, \mathrm{BRAS}, \mathrm{BGS},
\mathrm{BMS}, \mathrm{BRMS}\}.
\]
Numerical experiments supporting this theoretical prediction are performed following the procedure described in item~(C). The corresponding results are reported in Figures~\ref{Fig:1d_IgA 1}--\ref{Fig:1d_IgA 3}.

\begin{figure}[H]
    \centering
    \includegraphics[width=0.49\textwidth]{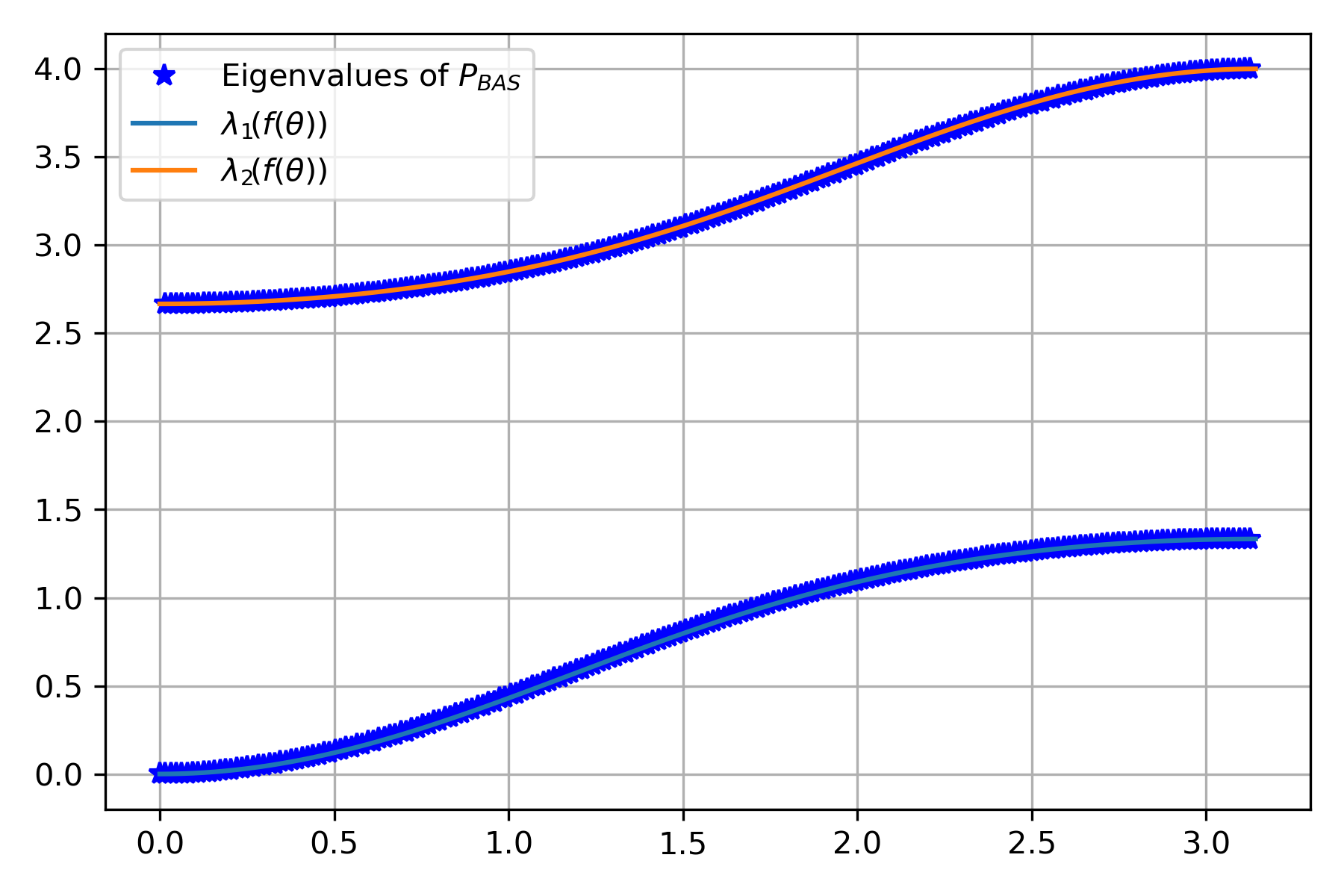}
    \includegraphics[width=0.49\textwidth]{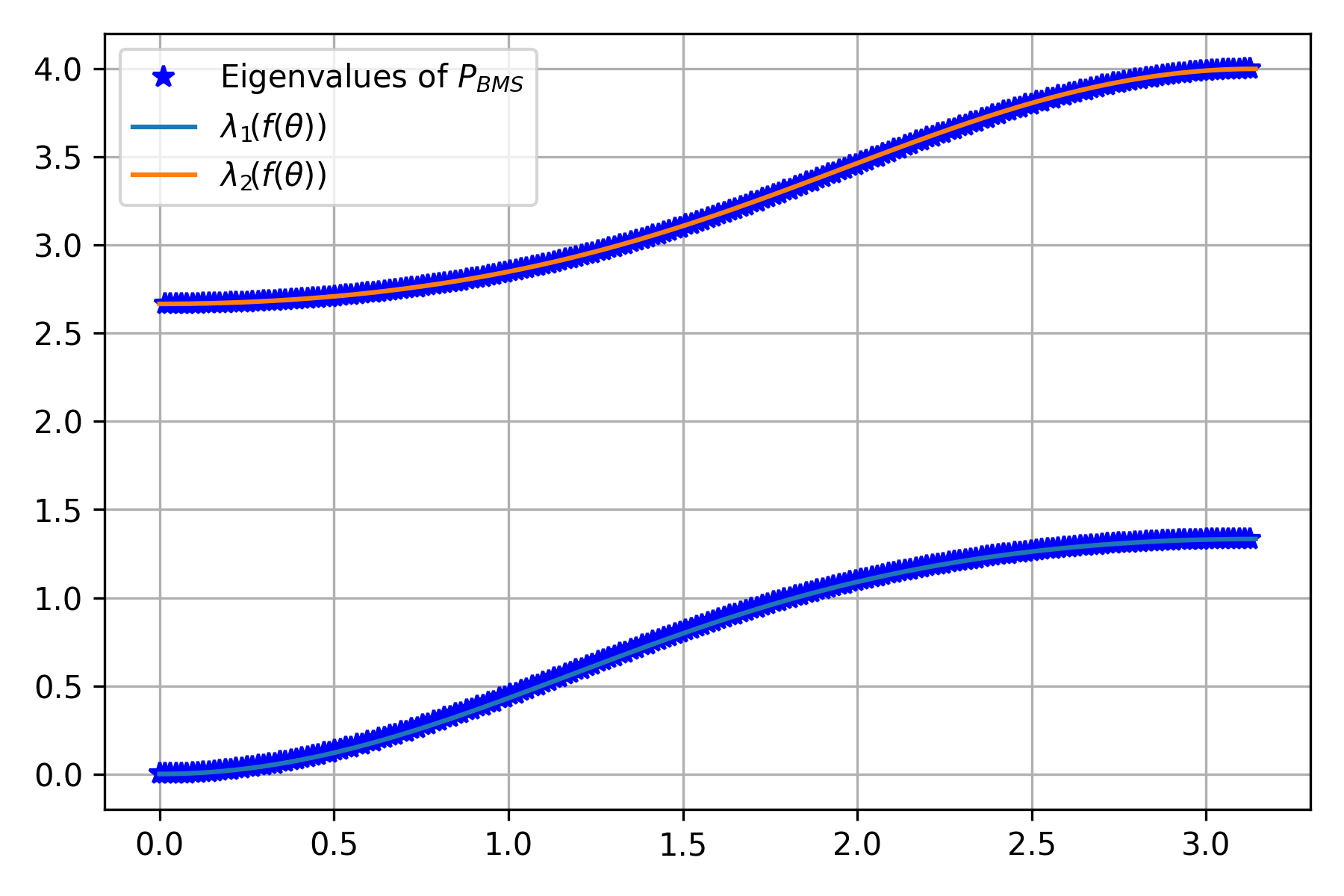}
  \caption{Quadratic $C^{0}$ B-spline discretization: Comparison between the GLT symbol $\textbf{f}(\theta)$ and the eigenvalues of the block Schwarz preconditioners without overlap, $\nu=2$, and $n=200$. Left: additive $P_{\mathrm{BAS},n}^{(\nu)}$; Right: multiplicative $P_{\mathrm{BMS},n}^{(\nu)}$.}

    \label{Fig:1d_IgA 1}
\end{figure}
\vspace{-1.3cm}
\begin{figure}[H]
    \centering
    \includegraphics[width=0.49\textwidth]{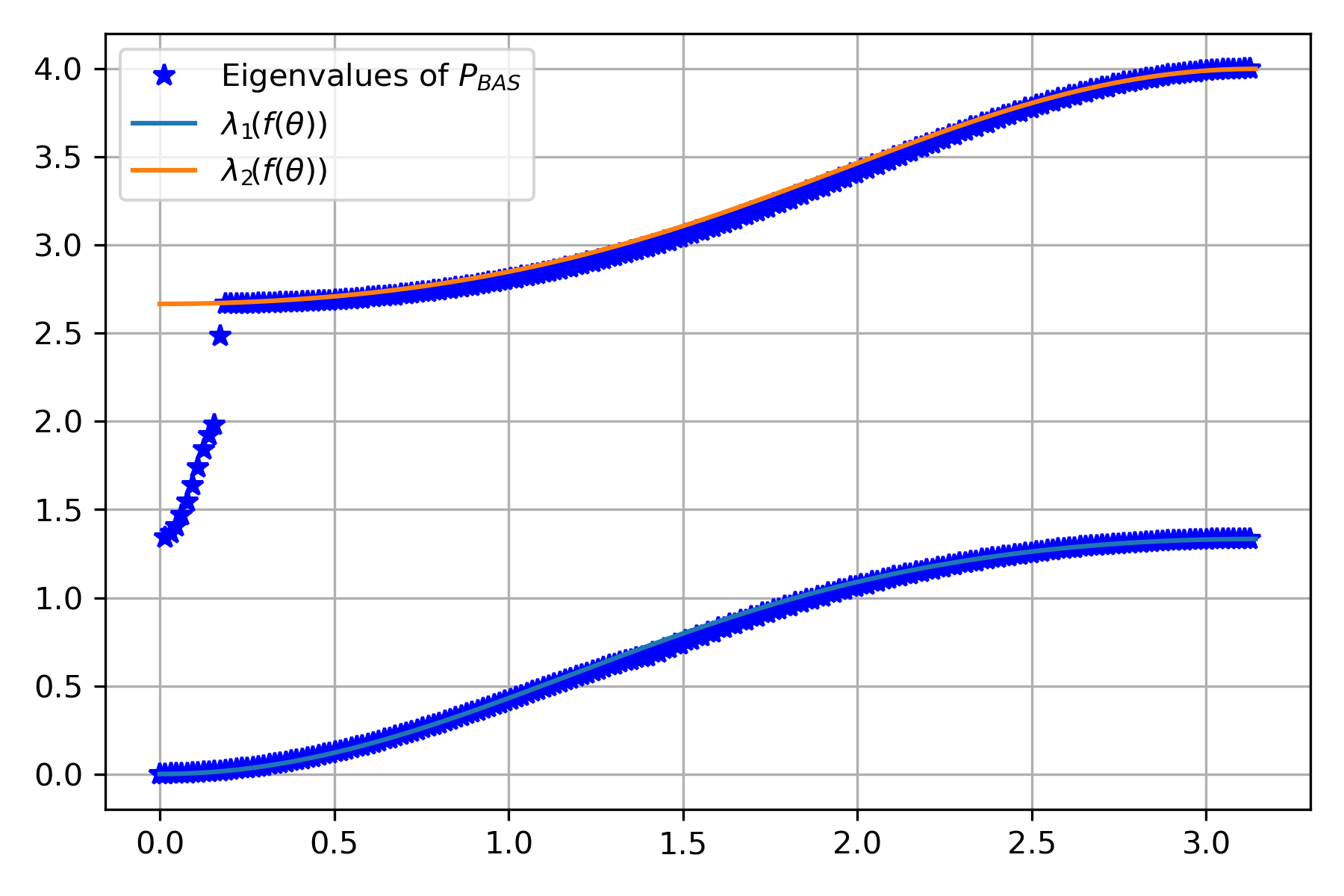}
    \includegraphics[width=0.49\textwidth]{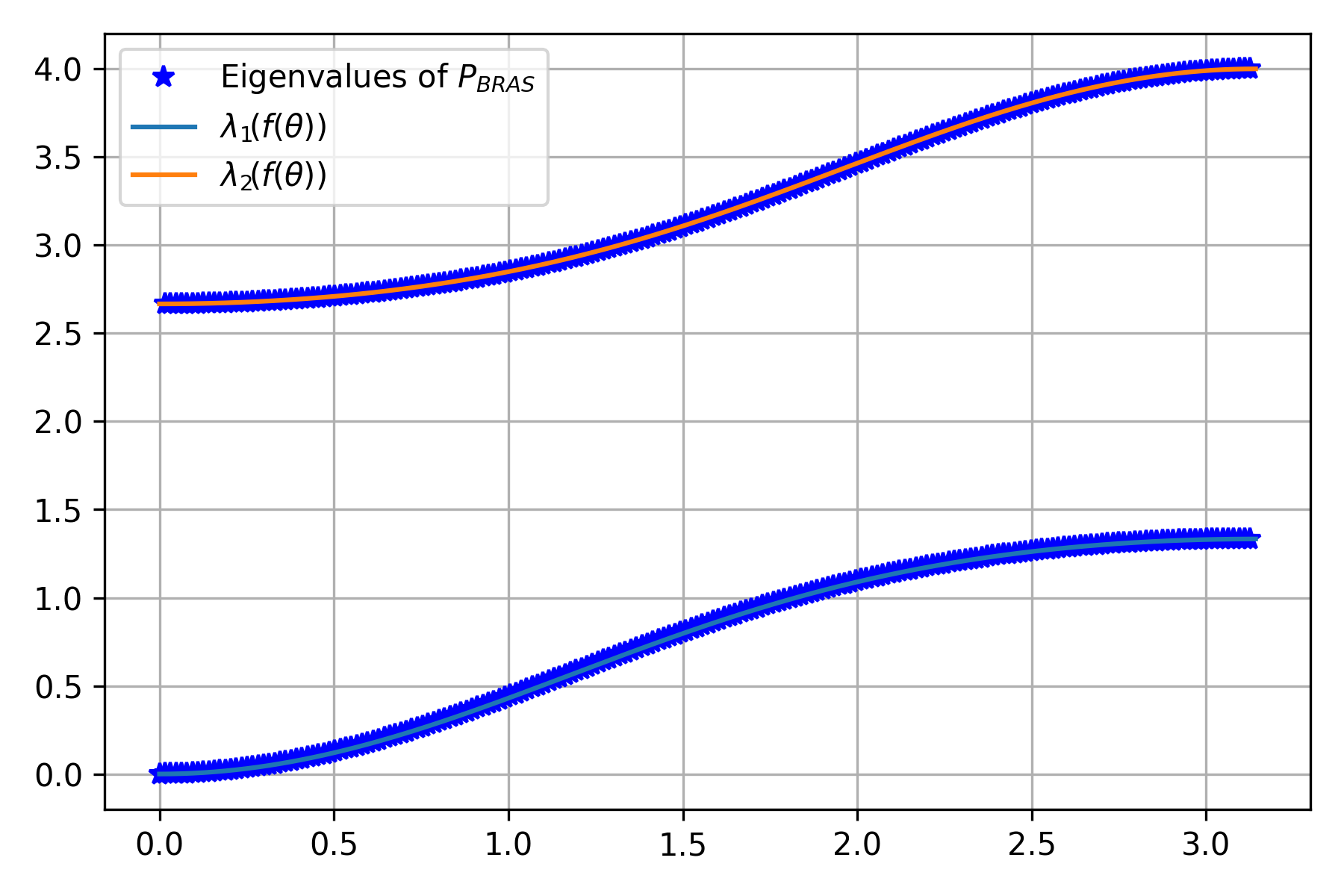}
  \caption{{Quadratic $C^{0}$ B-spline discretization: Comparison between the GLT symbol $\textbf{f}(\theta)$ and the eigenvalues of the block Schwarz preconditioners with overlap $o=10$, $\nu=2$, and $n=200$. Left: additive $P_{\mathrm{BAS},n}^{(\nu)}$; Right: restricted additive $P_{\mathrm{BRAS},n}^{(\nu)}$.}}

    \label{Fig:1d_IgA 2}
\end{figure}
\vspace{-1.3cm}

\begin{figure}[H]
    \centering
    \includegraphics[width=0.49\textwidth]{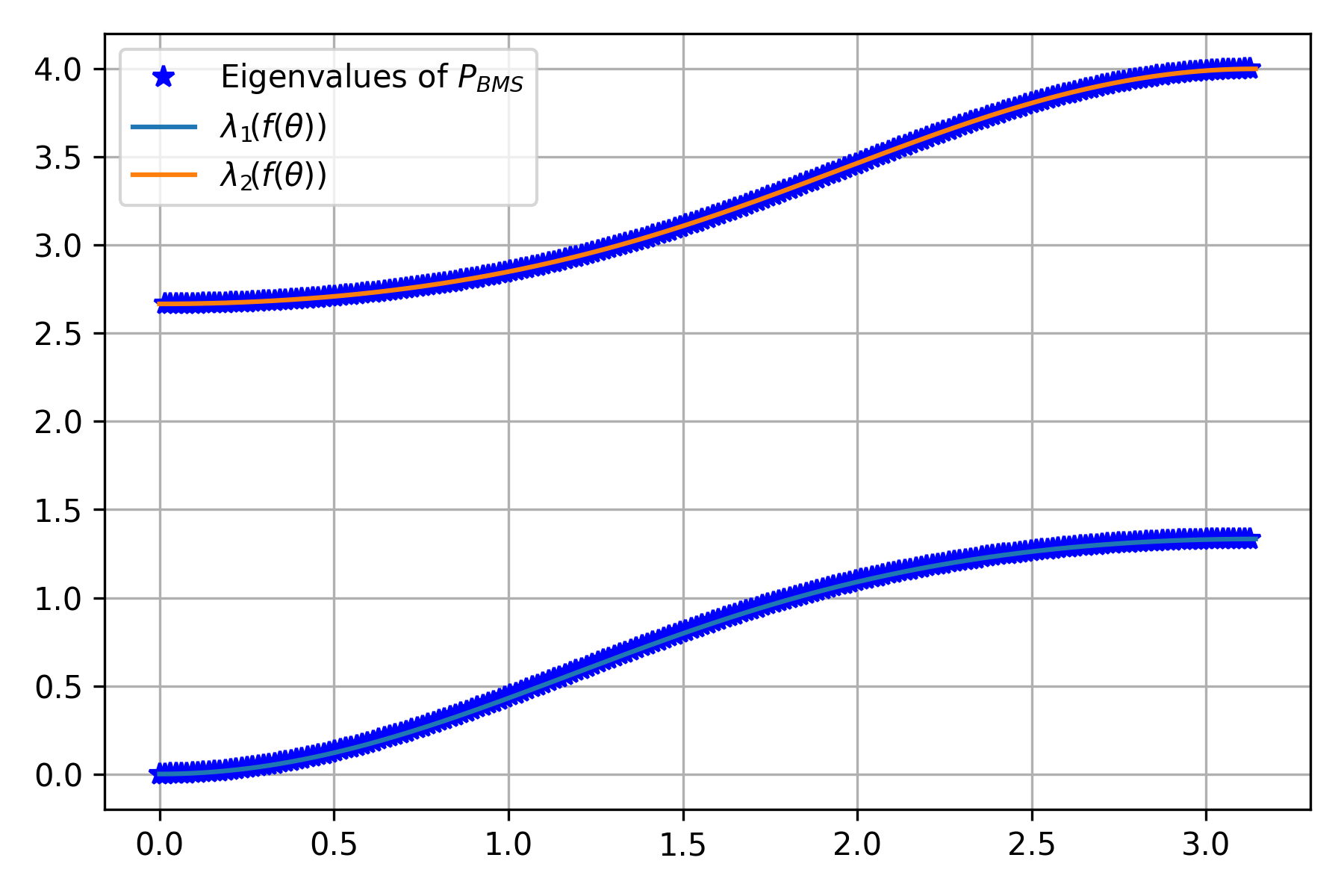}
    \includegraphics[width=0.49\textwidth]{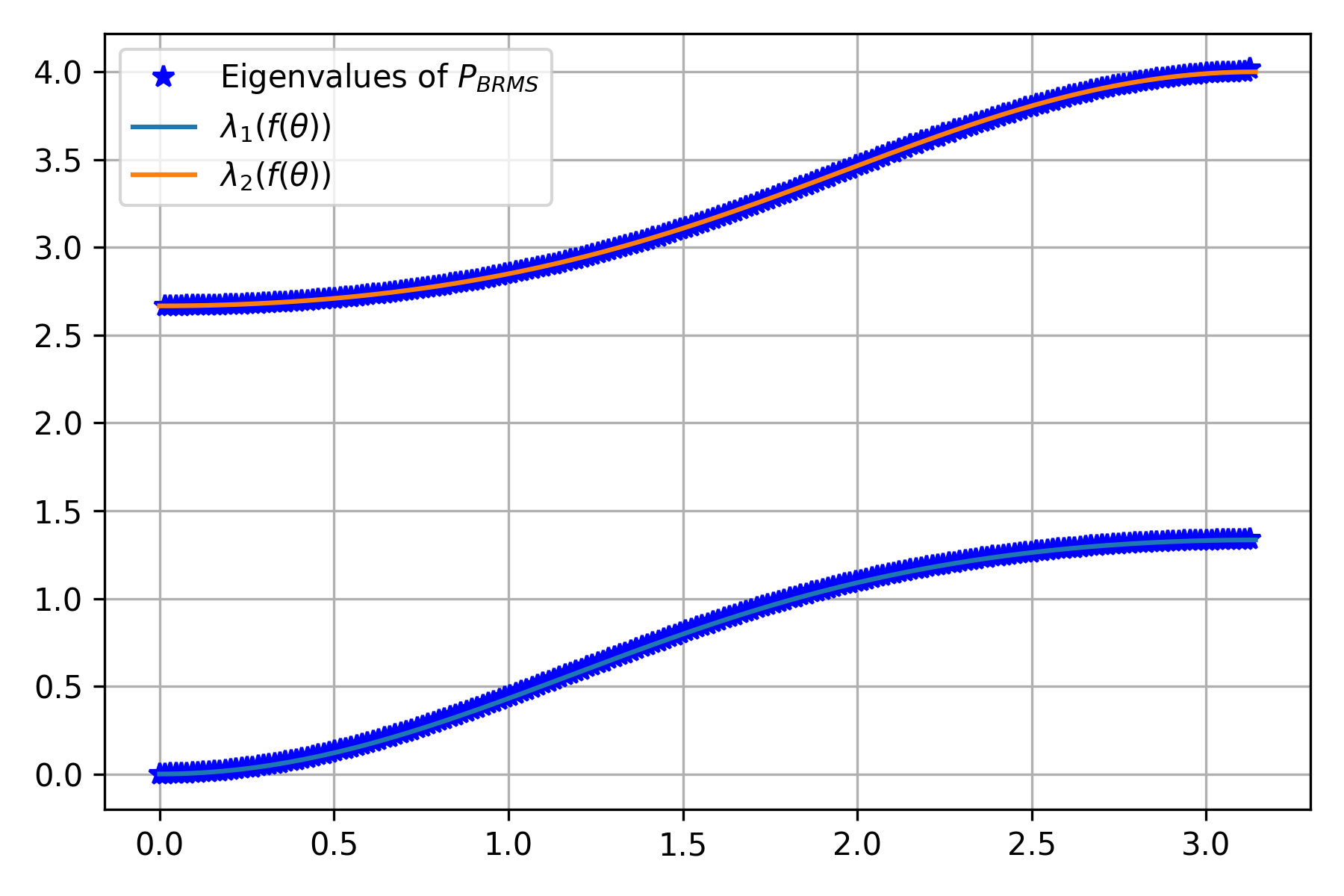}
  \caption{Quadratic $C^{0}$ B-spline discretization: Comparison between the GLT symbol $\textbf{f}(\theta)$ and the eigenvalues of the block Schwarz preconditioners with overlap $o=10$, $\nu=2$, and $n=200$. Left: multiplicative $P_{\mathrm{BMS},n}^{(\nu)}$; Right: restricted multiplicative $P_{\mathrm{BRMS},n}^{(\nu)}$.}

    \label{Fig:1d_IgA 3}
\end{figure}
\vspace{-.6cm}

In the case $p=2$, the parameter $s$ introduced in item~(A) equals $2$,
and $d_n=np+1$. Accordingly, we perform the numerical procedure described in item~(B). The resulting data are reported in Tables~\eqref{tabls:1d_IgA 1}--\eqref{tabls:1d_IgA 4}.

\begin{table}[H]
\centering
\resizebox{0.7\textwidth}{!}{%
\begin{tabular}{llccccccc}
\toprule
Method & $\nu$ & $n=40$ & $n=80$ & $n=160$ & $n=320$ & $n=640$ & $n=1280$ & $n=2560$ \\
\midrule
\multirow{4}{*}{PCG}
& 2 & 4 & 4 & 4 & 4 & 4 & 4 & 4 \\
 &4 & 8 & 8 & 8 & 8 & 8 & 8 & 8 \\
 & 8& 14 & 16 & 16 & 16 & 16 & 17 & 17 \\
 & 16& nac & 22 & 27 & 32 & 33 & 33 & 34 \\

\midrule
\multirow{4}{*}{PGMRES}
&2 & 4 & 4 & 4 & 4 & 4 & 7 & 7 \\
 & 4 & 8 & 8 & 8 & 8 & 8 & 18 & 15 \\
 &8 & 15 & 17 & 16 & 16 & 20 & 38 & 39 \\
 & 16 & nac & 28 & 35 & 51 & 53 & 55 & 67 \\
\bottomrule
\end{tabular}}
\caption{Number of iterations for CG and GMRES with $P_{BAS, n}^{(\nu )}(K_n)$, with overlap $o=5$.}
\label{tabls:1d_IgA 1}
\end{table}

\begin{table}[H]
\centering
\footnotesize
\begin{tabular}{ccccccccc}
\toprule
Method & Metric & $n=40$ & $n=80$ & $n=160$ & $n=320$ & $n=640$ & $n=1280$ & $n=2560$ \\
\midrule
\multirow{4}{*}{PGMRES}
& 2 & 2 & 2 & 2 & 2 & 2 & 2 & 3 \\
 &4 & 4 & 4 & 4 & 4 & 4 & 8 & 8 \\
 &8 & 8 & 8 & 8 & 8 & 13 & 9 & 9 \\
 & 16 & nac & 15 & 16 & 16 & 17 & 17 & 18 \\

\bottomrule
\end{tabular}
\caption{Number of iterations for PGMRES with $P_{BMS, n}^{(\nu )}(K_n)$, with overlap $o=5$.}
\label{tabls:1d_IgA 2}
\end{table}

\begin{table}[H]
\centering
\footnotesize
\begin{tabular}{ccccccccc}
\toprule
Method & Metric & $n=40$ & $n=80$ & $n=160$ & $n=320$ & $n=640$ & $n=1280$ & $n=2560$ \\
\midrule
\multirow{4}{*}{PGMRES}
& 2 & 3 & 3 & 3 & 3 & 3 & 3 & 3 \\
 & 4 & 7 & 7 & 7 & 7 & 7 & 7 & 11 \\
 & 8 & 15 & 16 & 15 & 15 & 21 & 27 & 28 \\
 & 16 & nac & 36 & 49 & 38 & 44 & 72 & 68 \\
\bottomrule
\end{tabular}
\caption{Number of iterations for PGMRES with $P_{BRAS, n}^{(\nu )}( K_n)$, with overlap $o=5$.}
\label{tabls:1d_IgA 3}
\end{table}

\begin{table}[H]
\centering
\footnotesize
\begin{tabular}{ccccccccc}
\toprule
Method & $\nu$ & $n=40$ & $n=80$ & $n=160$ & $n=320$ & $n=640$ & $n=1280$ & $n=2560$ \\

\midrule
\multirow{4}{*}{PGMRES}
&2 & 2 & 2 & 2 & 2 & 2 & 2 & 4 \\
 & 4 & 4 & 4 & 4 & 4 & 4 & 8 & 8 \\
 & 8 & 8 & 8 & 8 & 8 & 16 & 9 & 9 \\
 & 16 & nac & 16 & 16 & 16 & 17 & 17 & 18 \\
\bottomrule
\end{tabular}
\caption{Number of iterations for PGMRES with $P_{BRMS, n}^{(\nu )}( K_n)$, with overlap $o=5$.}
\label{tabls:1d_IgA 4}
\end{table}

We now turn to the cubic case. According to the standard notation introduced above, the entries of the stiffness matrix $K_n$ are given by
\[
(K_n)_{ij}
:= \int_{0}^{1} B'_{i,3}(\xi)\, B'_{j,3}(\xi)\, d\xi,
\qquad i,j = 2,\ldots,3n.
\]
In this case, the corresponding matrix sequence again falls within the GLT class. More precisely, one has
\begin{equation}\label{GLT:relation6}
\left\{ \frac{1}{n} K_n \right\}_n \sim_{\mathrm{GLT}}
f(\theta):=\frac{1}{10}\begin{bmatrix}
 12  & 3  & -6 - 9e^{i\theta}\\
 3   & 12 & -9-6e^{i\theta}\\
 -6 - 9e^{-i\theta} & -9-6e^{-i\theta} &36 - 6\cos \theta
\end{bmatrix}.
\end{equation}
Moreover, the theoretical framework developed in this work applies directly to this setting, implying that all classical block preconditioners considered herein share the same asymptotic spectral behavior. That is,
\[
\{P_{\star,n}^{(\nu)}\}_n \sim_{\mathrm{GLT}} f(\theta)=\frac{1}{10}\begin{bmatrix}
 12  & 3  & -6 - 9 e^{i\theta}\\
 3   & 12 & -9-6e^{i\theta}\\
 -6 - 9 e^{-i\theta} & -9-6e^{-i\theta} &36 - 6\cos \theta
\end{bmatrix},
\qquad
\star \in \{\mathrm{BJ}, \mathrm{BAS}, \mathrm{BRAS}, \mathrm{BGS},
\mathrm{BMS}, \mathrm{BRMS}\}.
\]

Numerical experiments validating these theoretical findings are carried out according to the procedure described in item~(C). The corresponding results are reported in Figures~\ref{Fig:1d_IgA 4}--\ref{Fig:1d_IgA 6}.

\begin{figure}[H]
    \centering
    \includegraphics[width=0.47\textwidth]{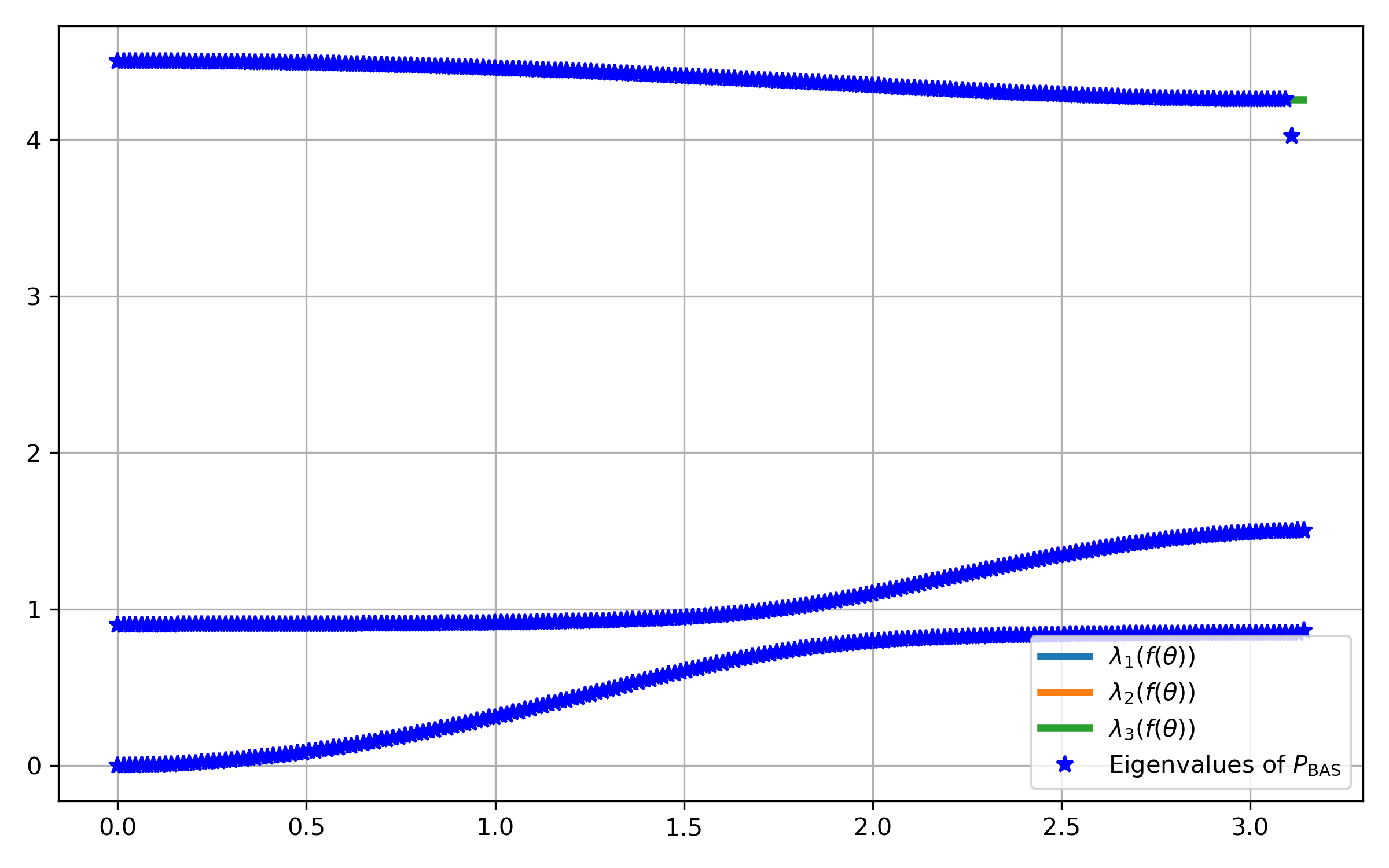}
    \includegraphics[width=0.47\textwidth]{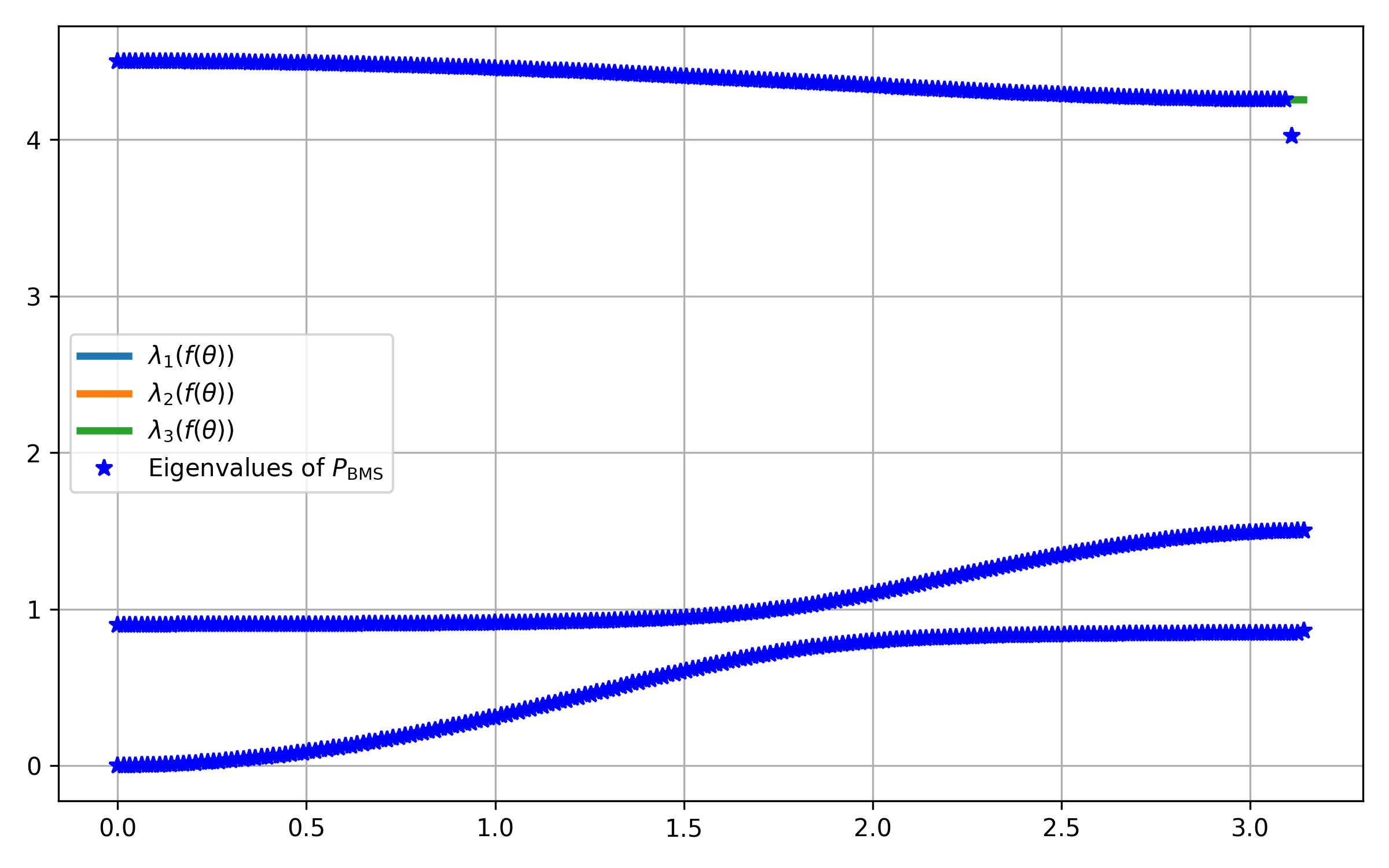}
  \caption{Cubic $C^{0}$ B-spline discretization: Comparison between the GLT symbol $\textbf{f}(\theta)$ and the eigenvalues of the block Schwarz preconditioners without overlap, $\nu=2$, and $n=200$. Left: additive $P_{\mathrm{BAS},n}^{(\nu)}$; Right: multiplicative $P_{\mathrm{BMS},n}^{(\nu)}$.}

    \label{Fig:1d_IgA 4}
\end{figure}

\begin{figure}[H]
    \centering
    \includegraphics[width=0.47\textwidth]{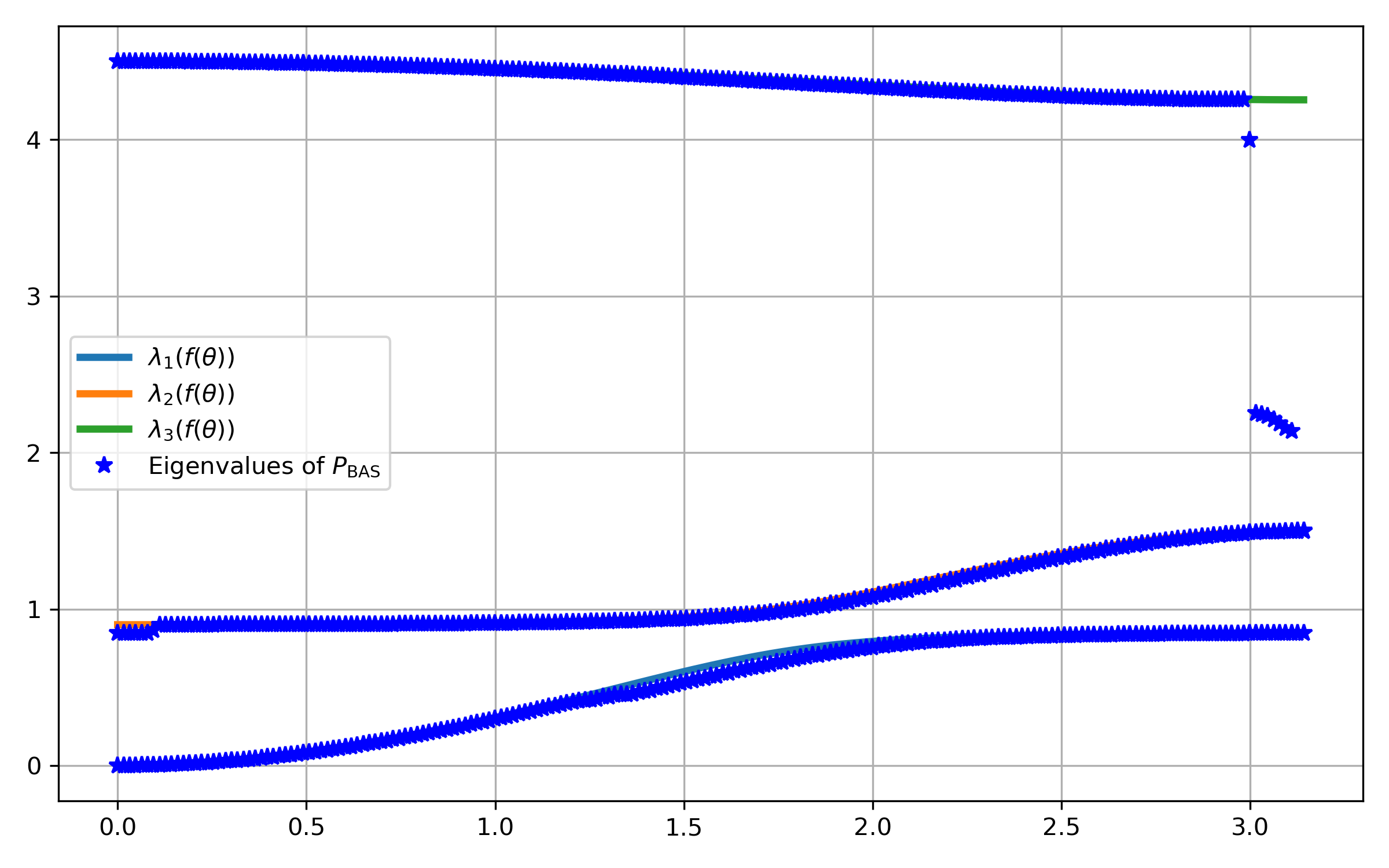}
    \includegraphics[width=0.47\textwidth]{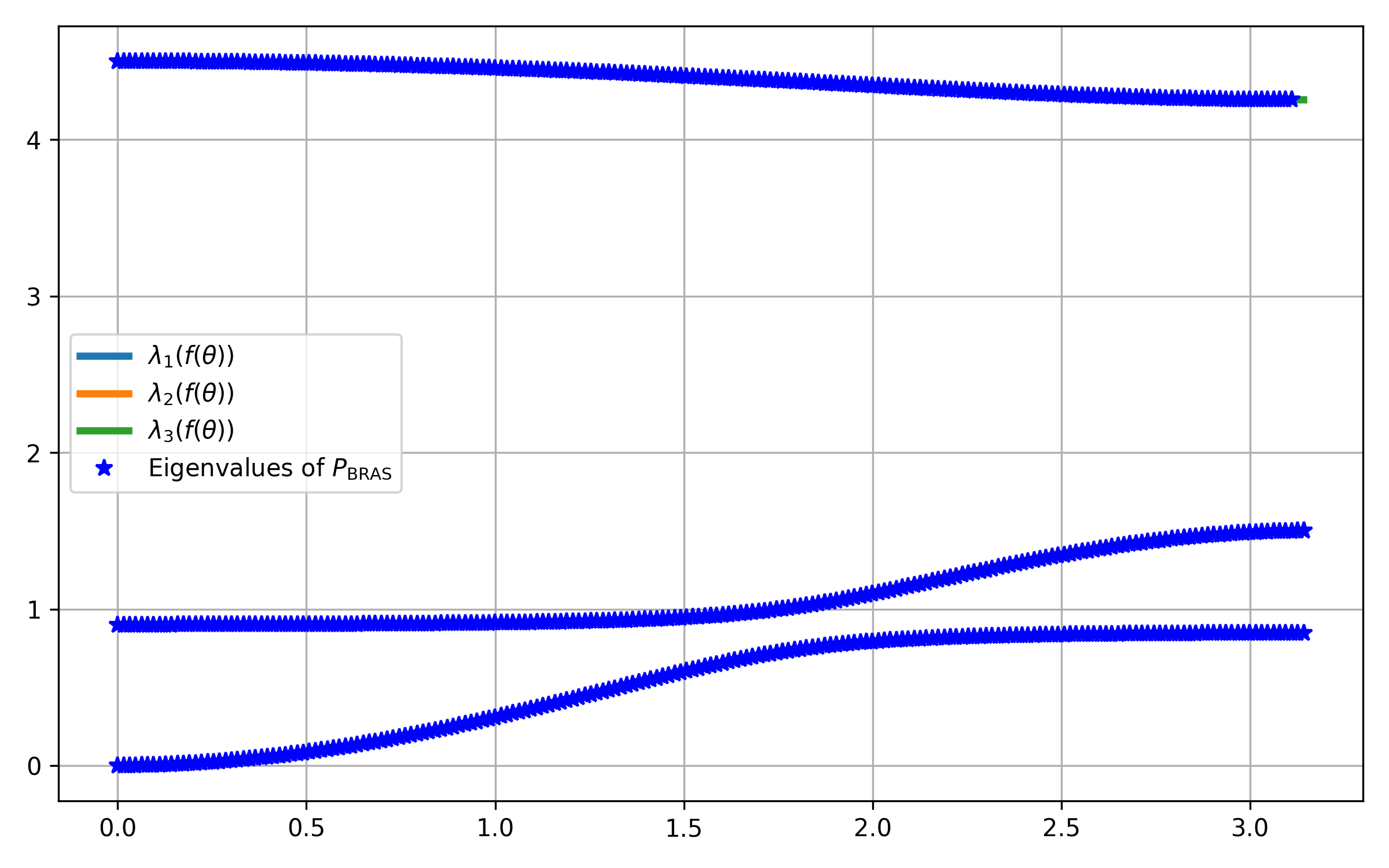}
  \caption{{Cubic $C^{0}$ B-spline discretization: Comparison between the GLT symbol $\textbf{f}(\theta)$ and the eigenvalues of the block Schwarz preconditioners with overlap $o=10$, $\nu=2$, and $n=200$. Left: additive $P_{\mathrm{BAS},n}^{(\nu)}$; Right: restricted additive $P_{\mathrm{BRAS},n}^{(\nu)}$.}}

    \label{Fig:1d_IgA 5}
\end{figure}

\begin{figure}[H]
    \centering
    \includegraphics[width=0.47\textwidth]{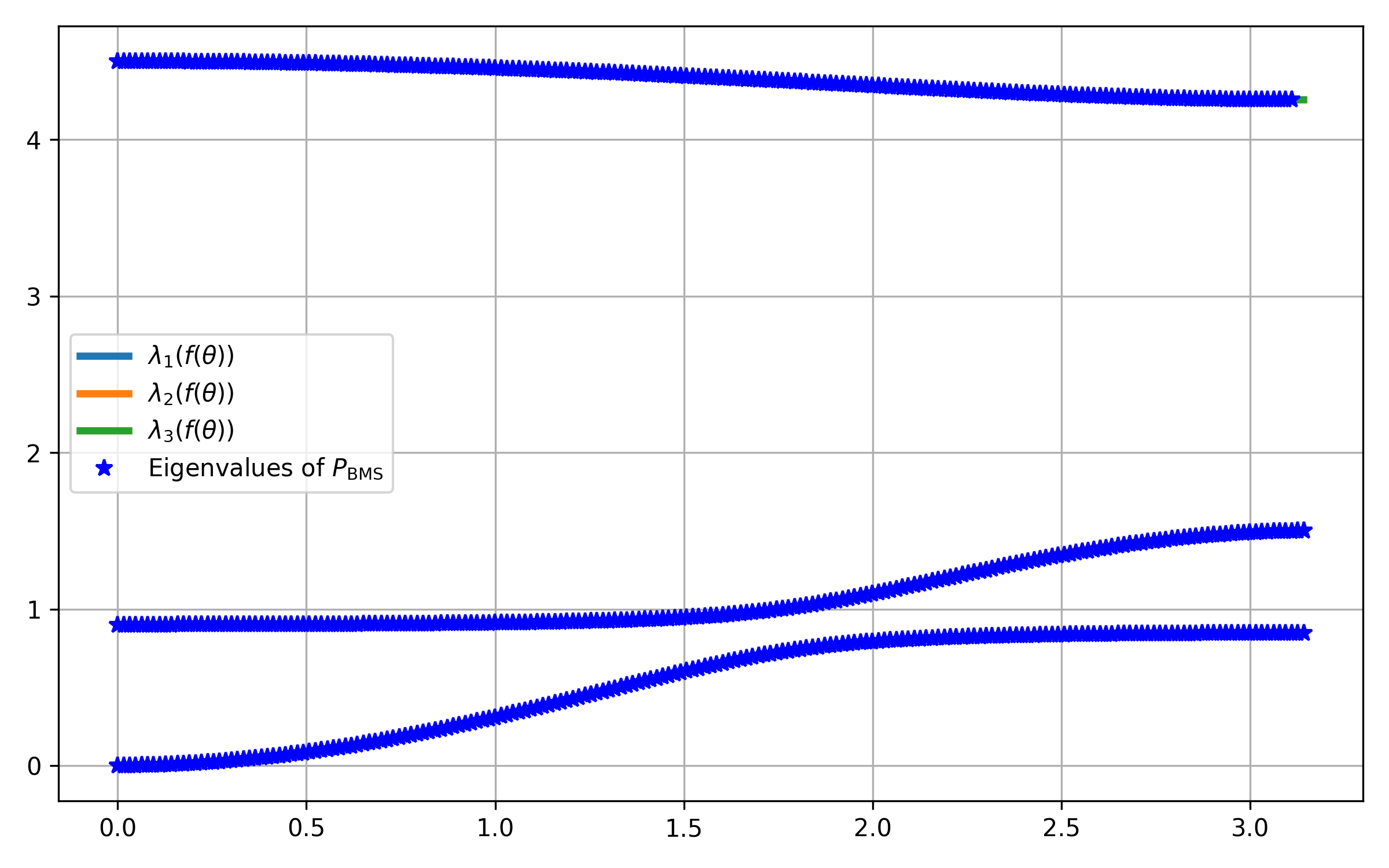}
    \includegraphics[width=0.47\textwidth]{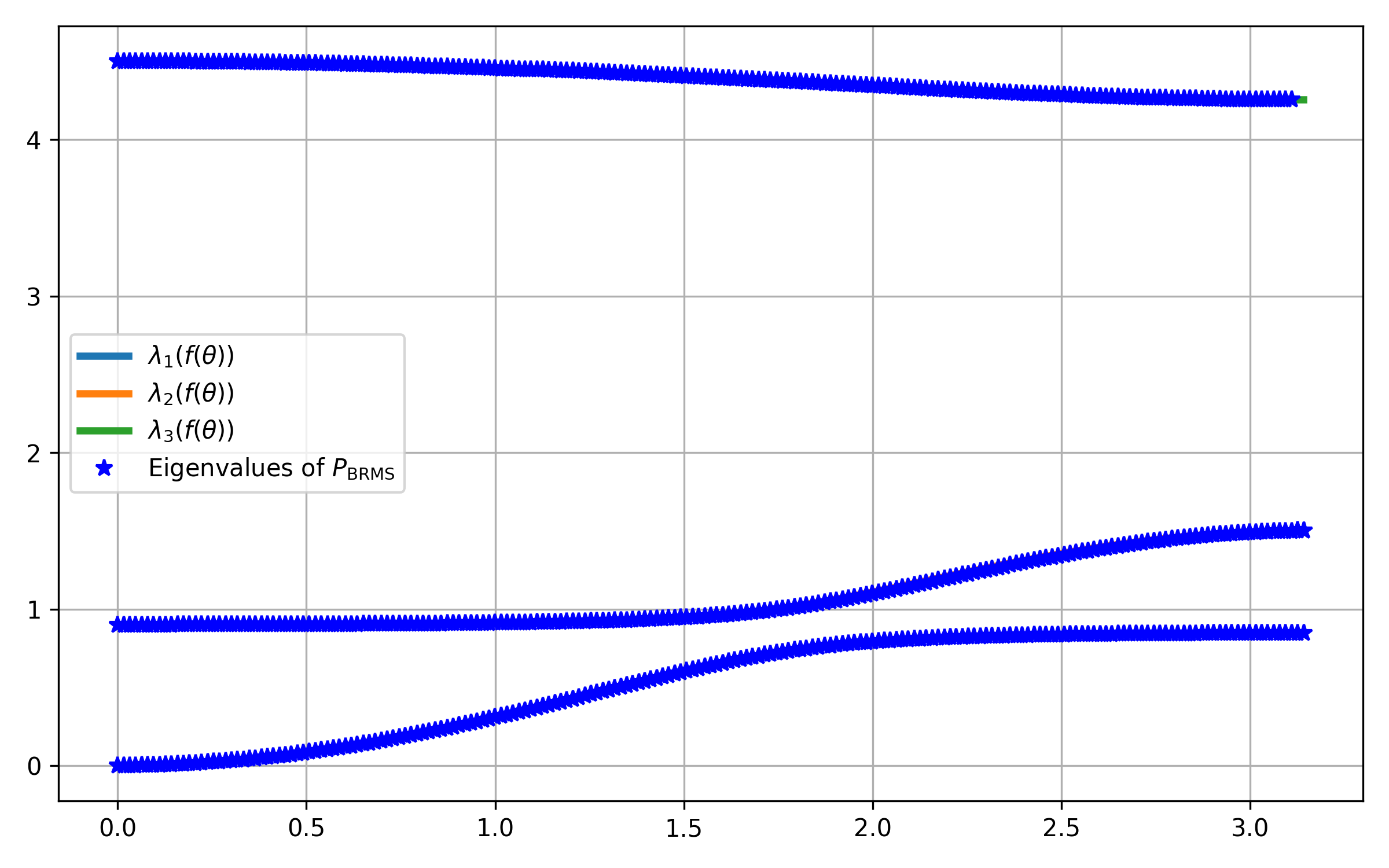}
  \caption{Cubic $C^{0}$ B-spline discretization: Comparison between the GLT symbol $\textbf{f}(\theta)$ and the eigenvalues of the block Schwarz preconditioners with overlap $o=10$, $\nu=2$, and $n=200$. Left: multiplicative $P_{\mathrm{BMS},n}^{(\nu)}$; Right: restricted multiplicative $P_{\mathrm{BRMS},n}^{(\nu)}$.}

    \label{Fig:1d_IgA 6}
\end{figure}

In the case $p=3$, the parameter $s$ introduced in item~(A) equals $3$, and $d_n=np+1$. Accordingly, we perform the numerical procedure described in item~(B). The resulting data are reported in Tables~\eqref{tabls:1d_IgA 5}--\eqref{tabls:1d_IgA 8}.

\begin{table}[H]
\centering
\resizebox{0.7\textwidth}{!}{%
\begin{tabular}{llccccccc}
\toprule
Method & $\nu$ & $n=40$ & $n=80$ & $n=160$ & $n=320$ & $n=640$ & $n=1280$ & $n=2560$ \\
\midrule

\multirow{4}{*}{PCG}
&2 & 4 & 4 & 4 & 4 & 4 & 4 & 4 \\
 & 4 & 8 & 8 & 8 & 8 & 8 & 8 & 9 \\
 & 8 & 14 & 16 & 16 & 16 & 17 & 17 & 17 \\
 & 16 & 19 & 23 & 30 & 32 & 33 & 33 & 34 \\
\midrule
\multirow{4}{*}{PGMRES}
&2 & 4 & 4 & 4 & 4 & 7 & 7 & 7 \\
 & 4 & 8 & 8 & 8 & 8 & 13 & 12 & 13 \\
 & 8 & 19 & 16 & 16 & 16 & 39 & 17 & 33 \\
 & 16 & 20 & 39 & 52 & 53 & 56 & 67 & 65 \\

\bottomrule
\end{tabular}}
\caption{Number of iterations for CG and GMRES with $P_{BAS, n}^{(\nu )}(K_n)$, with overlap $o=5$.}
\label{tabls:1d_IgA 5}
\end{table}

\begin{table}[H]
\centering
\resizebox{0.7\textwidth}{!}{%
\begin{tabular}{llccccccc}
\toprule
Method & $\nu$ & $n=40$ & $n=80$ & $n=160$ & $n=320$ & $n=640$ & $n=1280$ & $n=2560$ \\
\midrule
\multirow{4}{*}{PGMRES}
&2 & 2 & 2 & 2 & 2 & 2 & 2 & 3 \\
 & 4 & 4 & 4 & 4 & 4 & 7 & 8 & 8 \\
 & 8 & 8 & 8 & 8 & 8 & 16 & 9 & 9 \\
 & 16 & 12 & 16 & 16 & 26 & 17 & 30 & 18 \\

\bottomrule
\end{tabular}}
\caption{Number of iterations for PGMRES with $P_{BMS, n}^{(\nu )}(K_n)$, with overlap $o=5$.}
\label{tabls:1d_IgA 6}
\end{table}

\begin{table}[H]
\centering
\resizebox{0.7\textwidth}{!}{%
\begin{tabular}{llccccccc}
\toprule
Method & $\nu $ & $n=40$ & $n=80$ & $n=160$ & $n=320$ & $n=640$ & $n=1280$ & $n=2560$ \\
\midrule
\multirow{4}{*}{PGMRES}
&2 & 3 & 3 & 3 & 3 & 3 & 3 & 5 \\
 & 4 & 7 & 7 & 7 & 7 & 10 & 10 & 12 \\
 & 8 & 14 & 15 & 15 & 15 & 30 & 16 & 16 \\
 & 16 & 32 & 38 & 40 & 47 & 71 & 93 & 66 \\
\bottomrule
\end{tabular}}
\caption{Number of iterations for PGMRES with $P_{BRAS, n}^{(\nu )}(K_n)$, with overlap $o=5$.}
\label{tabls:1d_IgA 7}
\end{table}

\begin{table}[H]
\centering
\resizebox{0.7\textwidth}{!}{%
\begin{tabular}{llccccccc}
\toprule
Method & $\nu$ & $n=40$ & $n=80$ & $n=160$ & $n=320$ & $n=640$ & $n=1280$ & $n=2560$ \\
\midrule

\multirow{4}{*}{PGMRES}
&2 & 2 & 2 & 2 & 2 & 2 & 2 & 3 \\
 & 4 & 4 & 4 & 4 & 4 & 7 & 8 & 8 \\
 & 8 & 8 & 8 & 8 & 11 & 16 & 9 & 9 \\
 & 16 & 15 & 16 & 16 & 29 & 17 & 33 & 18 \\
\bottomrule
\end{tabular}}
\caption{Number of iterations for PGMRES with $P_{BRAS, n}^{(\nu )}(K_n)$, with overlap $o=5$.}
\label{tabls:1d_IgA 8}
\end{table}

\end{example}

\begin{remark}
  Regarding the numerical findings, it is important to note that the block additive Schwarz preconditioner exhibits some outliers in the spectrum. In contrast, the block restricted additive Schwarz preconditioner effectively removes these outliers by using the restricted prolongation operator. This observation provides further evidence, in agreement with GLT theory, that the block additive Schwarz preconditioner is not intended to be used as a stand-alone iterative solver, but rather is designed to act effectively as a preconditioning tool.

\end{remark}

\subsection{The 2D setting}\label{sec:2d}
	Regarding item~$(A)$, we now take $d=2$ (see \cite{garoni2018generalized} for the multilevel GLT
	theory) and, as a test case, we consider the model diffusion problem
	\begin{equation}\label{eq:2d_model}
		\begin{cases}
			-\nabla\cdot\big(a(x)\nabla u(x)\big)=g(x), & x\in\Omega:=(0,1)^2,\\[2pt]
			u(x)=0, & x\in\partial\Omega,
		\end{cases}
	\end{equation}
	with diffusion coefficient $a\in L^\infty(\Omega)$, $a(x)\ge a_{\min}>0$, and source term
	$g\in L^2(\Omega)$. Its weak formulation reads: find $u\in H_0^1(\Omega)$ such that
	\[
	\int_\Omega a(x)\,\nabla u(x)\cdot\nabla v(x)\,dx=\int_\Omega g(x)\,v(x)\,dx
	\qquad\forall v\in H_0^1(\Omega).
	\]
	
	\paragraph{Isogeometric discretization.}
	Problem~\eqref{eq:2d_model} is discretized by isogeometric analysis (IgA)
	\cite{hughes2005,CHB2009}, i.e., by the Galerkin method with B-spline basis functions. We use a
	uniform mesh with $n$ elements in each direction and B-splines of degree $p$ and maximal
	smoothness $C^{p-1}$, i.e., open knot vectors without interior knot repetition. In each direction
	there are $n+p$ univariate B-splines $B_{1,p},\dots,B_{n+p,p}$; since $B_{1,p}$ and $B_{n+p,p}$
	are the only ones that do not vanish at the end points of $[0,1]$, the homogeneous Dirichlet
	condition is imposed by discarding them. The bivariate basis functions are the tensor products
	$B_{\mathbf{j},p}(x):=B_{j_1,p}(x_1)\,B_{j_2,p}(x_2)$, $\mathbf{j}=(j_1,j_2)$, and the discrete
	subspace of $H_0^1(\Omega)$ is
	\[
	V_h:=\mathrm{span}\big\{B_{\mathbf{j},p}\;:\;\mathbf{j}\in\{2,\dots,n+p-1\}^2\big\},
	\qquad \dim V_h=d_n^2,\quad d_n:=n+p-2 .
	\]
	The entries of the stiffness matrix $K_n^a\in\mathbb{R}^{d_n^2\times d_n^2}$ are
	\begin{equation}\label{eq:2d_stiffness}
		\begin{aligned}
			(K_n^{a})_{\mathbf{i},\mathbf{j}}
			=\int_0^1\!\!\int_0^1 a(x_1,x_2)\Big(
			&B_{i_1,p}'(x_1)\,B_{j_1,p}'(x_1)\,B_{i_2,p}(x_2)\,B_{j_2,p}(x_2)\\
			+\,&B_{i_1,p}(x_1)\,B_{j_1,p}(x_1)\,B_{i_2,p}'(x_2)\,B_{j_2,p}'(x_2)\Big)\,dx_1\,dx_2,
		\end{aligned}
	\end{equation}
	$\mathbf{i},\mathbf{j}\in\{2,\dots,n+p-1\}^2$, where the unknowns are ordered lexicographically
	($i_2$ running fastest). The integrals are computed by Gauss quadrature with $p+2$ nodes per
	element and direction, which is exact for the coefficients considered below.
	
	\paragraph{GLT symbol.}
	Denote by $\phi_q$ the cardinal B-spline of degree $q$ with knots $0,1,\dots,q+1$, and set
	\begin{align*}
		f_p(\theta)&:=-\phi_{2p+1}''(p+1)-2\sum_{k=1}^{p}\phi_{2p+1}''(p+1-k)\cos(k\theta),\\
		h_p(\theta)&:=\phi_{2p+1}(p+1)+2\sum_{k=1}^{p}\phi_{2p+1}(p+1-k)\cos(k\theta).
	\end{align*}
	These are the symbols of the (suitably scaled) univariate stiffness and mass matrices of IgA
	\cite{GMPSS2014}. For $a\equiv1$ the spectral symbol of $\{K_n^1\}_n$ is
	$f_p(\theta_1)h_p(\theta_2)+h_p(\theta_1)f_p(\theta_2)$ \cite{GMPSS2014}; for a general
	coefficient (and geometry map), the GLT analysis of \cite{GMSSS2017} gives
	\begin{equation}\label{eq:2d_symbol}
		\{K_n^{a}\}_n\sim_{\mathrm{GLT}}\kappa(x,\theta):=a(x)\big(f_p(\theta_1)\,h_p(\theta_2)
		+h_p(\theta_1)\,f_p(\theta_2)\big),
		\qquad(x,\theta)\in[0,1]^2\times[-\pi,\pi]^2 .
	\end{equation}
	Hence item~$(A)$ holds with $A_n=K_n^a$, $d=2$ and $s=1$. Since $h_p>0$, while $f_p\ge0$ vanishes
	only at $\theta=0$ (where it has a zero of order two) \cite{GMPSS2014}, the symbol $\kappa$ vanishes
	only at $\theta=(0,0)$: the matrices $K_n^a$ are symmetric positive definite with spectral
	condition number growing like $n^2$. Moreover, $f_p(\pi)$ decays exponentially with $p$ relative
	to the maximum of $f_p$ \cite{GMPSS2014,Donatelli2017}, so that high-frequency modes become
	increasingly ill-conditioned for larger degrees.
	
	\paragraph{Preconditioners and solvers.}
	The block partition is the algebraic one of item~$(B)$, applied to the index set
	$\{1,\dots,d_n^2\}$ of the lexicographic ordering: each block is a strip of about $d_n/\nu$
	consecutive grid lines, two neighbouring subdomains share $2o$ unknowns, and a configuration is
	admissible only if $\lfloor d_n^2/\nu\rfloor\ge o$. We take $o=20$; for $n\ge64$ the $2o=40$
	shared unknowns span less than one grid line, so the overlap has width $O(h)$ (minimal overlap).
	We test the preconditioners $P_{\mathrm{BAS},n}^{(\nu)}$, $P_{\mathrm{BMS},n}^{(\nu)}$,
	$P_{\mathrm{BRAS},n}^{(\nu)}$ and $P_{\mathrm{BRMS},n}^{(\nu)}$ of
	Section~\ref{sec2:block prec}, together with the block new RAS preconditioner
	$P_{\mathrm{BNRAS},n}^{(\nu)}$ discussed in~Section~\ref{subsec5:New Block Schwarz},
	i.e.
\begin{equation}\label{eq:BNRAS}
	\big(P_{\mathrm{BNRAS},n}^{(\nu)}\big)^{-1}=\sum_{i=1}^{\nu}R_i^TW_iA_i^{-1}R_i,
\end{equation}
	 where the diagonal weights $W_i$ decrease linearly from $1$ to $0$ across each overlap and satisfy
	$\sum_{i=1}^{\nu}R_i^TW_iR_i=I_{d_n^2}$.
	
\begin{figure}[H]
	\centering
	\includegraphics[width=0.95\textwidth]{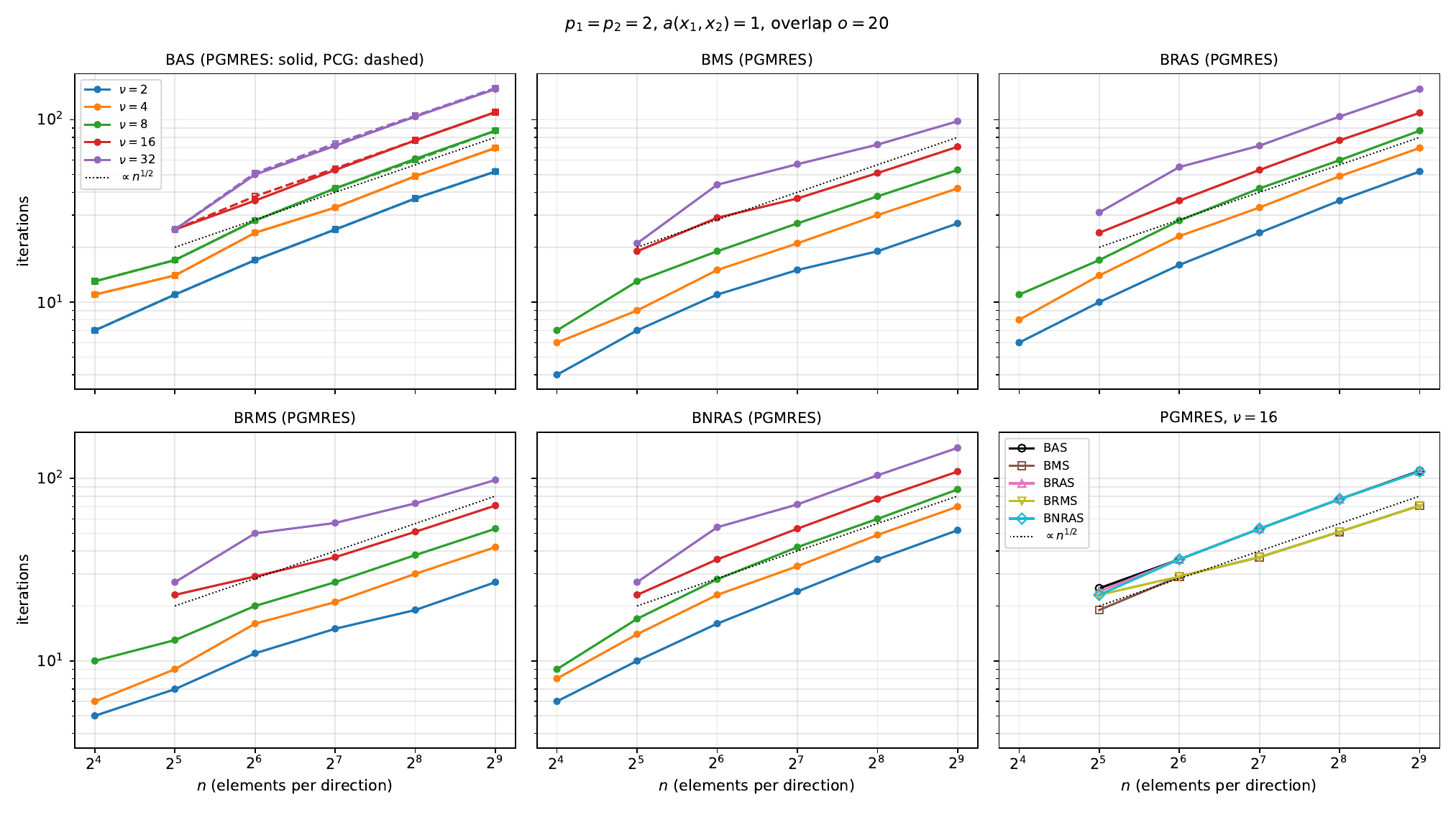}
	\caption{{Number of iterations versus $n$ for $K_n^{1}$, $p=2$, overlap $o=20$,
			in log--log scale. One panel per preconditioner and one line per $\nu$ (solid: PGMRES;
			dashed, open markers: PCG, for $P_{\mathrm{BAS},n}^{(\nu)}$ only); the last panel compares
			the five preconditioners with PGMRES for $\nu=16$. The dotted line is proportional to
			$n^{1/2}$. Missing points correspond to non-admissible configurations.}}
	\label{fig:2d_iter_p2}
\end{figure}

\begin{figure}[H]
	\centering
	\includegraphics[width=0.95\textwidth]{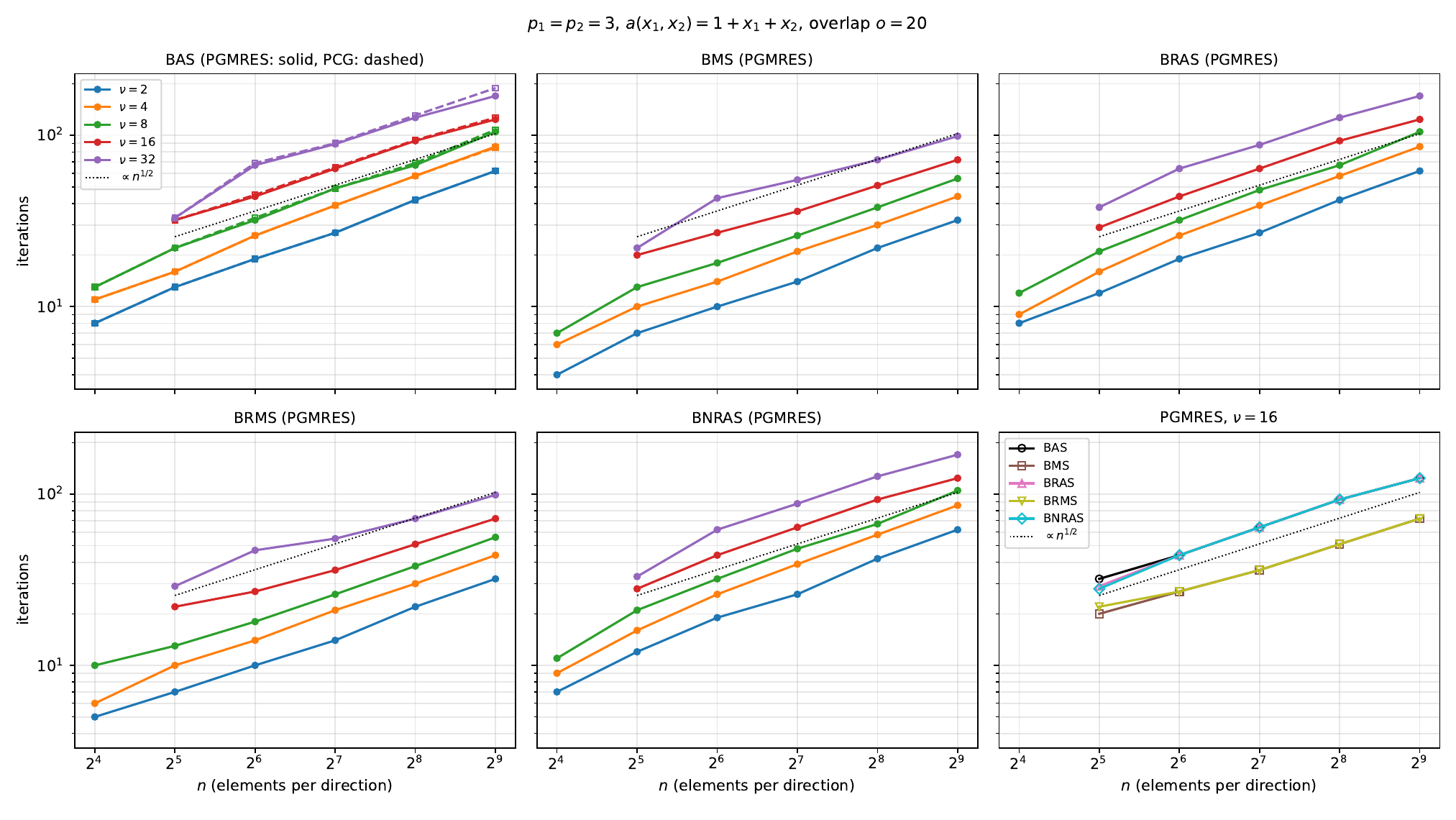}
	\caption{{Number of iterations versus $n$ for $K_n^{1+x_1+x_2}$, $p=3$, overlap
			$o=20$, in log--log scale. One panel per preconditioner and one line per $\nu$ (solid:
			PGMRES; dashed, open markers: PCG, for $P_{\mathrm{BAS},n}^{(\nu)}$ only); the last panel
			compares the five preconditioners with PGMRES for $\nu=16$. The dotted line is proportional
			to $n^{1/2}$. Missing points correspond to non-admissible configurations.}}
	\label{fig:2d_iter_p3}
\end{figure}

	Following the procedure of item~$(B)$, we solve $K_n^a x=\mathbf{1}$ starting from
	$x_0=\mathbf{0}$ until $\|\mathbf{1}-K_n^a x_k\|_2\le10^{-6}\|\mathbf{1}\|_2$. PGMRES is
	applied with left preconditioning and without restarting, and the local systems are solved
	directly by sparse Cholesky factorization (the local matrices, being principal submatrices of
	$K_n^a$, are symmetric positive definite). Since PCG requires a symmetric positive definite
	preconditioner, it is used only with $P_{\mathrm{BAS},n}^{(\nu)}$; the nonsymmetric
	preconditioners $P_{\mathrm{BMS},n}^{(\nu)}$, $P_{\mathrm{BRAS},n}^{(\nu)}$,
	$P_{\mathrm{BRMS},n}^{(\nu)}$ and $P_{\mathrm{BNRAS},n}^{(\nu)}$ are used with PGMRES only. We take
	$n=16,32,\dots,512$, i.e., matrix sizes up to $d_n^2=262\,144$ ($p=2$) and
	$d_n^2=263\,169$ ($p=3$), and $\nu=2,4,\dots,32$. The iteration counts are reported in
	Tables~\ref{table 2d_IgA 1}--\ref{table 2d_IgA 5} for $a\equiv1$, $p=2$, and in
	Tables~\ref{table 2d_IgA 6}--\ref{table 2d_IgA 10} for $a(x_1,x_2)=1+x_1+x_2$, $p=3$; they are
	plotted in Figures~\ref{fig:2d_iter_p2} and~\ref{fig:2d_iter_p3}, respectively.\\
	
	All the preconditioners lead to convergence in every admissible configuration. More precisely,
	we observe the following.
	\begin{itemize}
		\item \emph{Dependence on $n$.} For fixed $\nu$ the number of iterations grows like $n^{1/2}$,
		i.e., by a factor of about $\sqrt2\approx1.4$ each time $n$ is doubled (least-squares slopes in
		the log--log plots over $64\le n\le512$ have median $0.52$ for $p=2$ and $0.55$ for $p=3$). For
		instance, PCG with $P_{\mathrm{BAS},n}^{(8)}$ and $p=2$ requires $42$, $60$ and $87$ iterations for
		$n=128$, $256$ and $512$. This is the behaviour predicted by the classical theory of one-level
		overlapping Schwarz methods \cite{Toselli2005}: without a coarse correction the condition number of
		the preconditioned matrix is bounded by $C\big(1+1/(H\delta)\big)$, where $H$ is the subdomain
		size and $\delta$ the overlap width; with $H$ fixed and $\delta=O(h)$ this gives $O(n)$, hence
		$O(n^{1/2})$ Krylov iterations. This is not in
		contradiction with the clustering at $1$ established by the GLT analysis
		(Theorem~\ref{overlapping theorem - positive} and Section~\ref{subsec5:New Block Schwarz}):
		that clustering holds in the weak sense, i.e., up to $o(d_n^2)$ outliers, and it is the slow
		growth of the outliers that drives the iteration count. An $n$-independent iteration count
		would require a coarse correction, which for IgA discretizations has been constructed and
		analysed in \cite{Beirao2012}.
		
		\item \emph{Dependence on $\nu$.} For fixed $n$ the number of iterations increases with $\nu$, by
		a factor between about $1.2$ and $1.5$ each time $\nu$ is doubled: for $p=2$ and $n=512$, PCG with
		$P_{\mathrm{BAS},n}^{(\nu)}$ requires $52$, $70$, $87$, $110$ and $149$ iterations for
		$\nu=2,4,8,16,32$, i.e., roughly $\nu^{0.4}$.
		
		\item \emph{Multiplicative versus additive.} The multiplicative variants need between one half and
		four fifths of the iterations of the additive ones (for $n\ge128$), the gain being largest for
		small $\nu$. For $p=3$, $\nu=16$ and $n=512$, PGMRES requires $124$ iterations with
		$P_{\mathrm{BAS},n}^{(16)}$, $P_{\mathrm{BRAS},n}^{(16)}$ and $P_{\mathrm{BNRAS},n}^{(16)}$, and
		$72$ with both $P_{\mathrm{BMS},n}^{(16)}$ and $P_{\mathrm{BRMS},n}^{(16)}$. This reduction must be
		weighed against the sequential nature of the multiplicative sweep, whereas the local solves of
		the additive variants can be carried out in parallel.
		
		\item \emph{Restricted versus non-restricted.} The restricted variants behave as the corresponding
		non-restricted ones: for $n\ge128$ the iteration counts of $P_{\mathrm{BRAS},n}^{(\nu)}$ and
		$P_{\mathrm{BAS},n}^{(\nu)}$, and of $P_{\mathrm{BRMS},n}^{(\nu)}$ and
		$P_{\mathrm{BMS},n}^{(\nu)}$, coincide or differ by one iteration, while for small $n$ they differ
		by at most $7$ (e.g., $29$ against $22$ for $P_{\mathrm{BRMS},n}^{(32)}$ and
		$P_{\mathrm{BMS},n}^{(32)}$, $p=3$, $n=32$). This agrees with the GLT analysis of
		Section~\ref{subsec5:New Block Schwarz}, where the restriction operators are shown to preserve
		the partition of unity and hence the GLT symbol of the preconditioner.
		
		\item \emph{The new RAS of Section~\ref{subsec5:New Block Schwarz}.} The preconditioner
		$P_{\mathrm{BNRAS},n}^{(\nu)}$, which replaces the $0/1$ weights of
		$P_{\mathrm{BRAS},n}^{(\nu)}$ by weights decreasing linearly across the overlap, never requires
		more PGMRES iterations than $P_{\mathrm{BRAS},n}^{(\nu)}$. For $n\ge128$ the two counts coincide
		or differ by one iteration (e.g., $124$ for both with $\nu=16$, $p=3$, $n=512$, and $170$ for
		both with $\nu=32$), and they also coincide with those of $P_{\mathrm{BAS},n}^{(\nu)}$ up to one
		iteration, as expected since the three preconditioners share the GLT symbol $\kappa$. For small
		$n$ and many subdomains, where the overlaps occupy a large part of each strip, the smooth weights
		pay off: for $\nu=32$ and $n=32$, $P_{\mathrm{BNRAS},n}^{(32)}$ requires $27$ iterations against
		$31$ for $P_{\mathrm{BRAS},n}^{(32)}$ ($p=2$), and $33$ against $38$ ($p=3$).
		
		\item \emph{PCG versus PGMRES.} With $P_{\mathrm{BAS},n}^{(\nu)}$ the two Krylov methods give the
		same counts up to a few units, except for $\nu=32$ and $p=3$, where PGMRES is somewhat faster
		($170$ against $189$ for $n=512$). Since PGMRES is not restarted, this comes at the price of
		storing the whole Krylov basis, whereas PCG relies on short recurrences.
		
		\item \emph{Coefficient and degree.} For $n\ge128$, the case $a(x_1,x_2)=1+x_1+x_2$, $p=3$
		requires at most $27\%$ more iterations than $a\equiv1$, $p=2$, with the additive
		preconditioners (e.g., $127$ against $110$ for PCG with $P_{\mathrm{BAS},n}^{(16)}$ and $n=512$),
		while with the multiplicative ones the two cases are almost equivalent (for $n=128$ the case
		$p=3$ even needs one or two iterations fewer). Since the coefficient and the degree change at
		the same time, the two effects cannot be separated from these experiments. We note, however,
		that $a$ enters the symbol~\eqref{eq:2d_symbol} only as a bounded positive factor
		($1\le a\le3$), whereas increasing $p$ makes the high-frequency part of the spectrum more
		ill-conditioned, as recalled above.
	\end{itemize}

\begin{table}[H]
	\centering
	\resizebox{0.8\textwidth}{!}{%
		\begin{tabular}{llcccccc}
			\toprule
			Method & $\nu$ & $n=16$ & $n=32$ & $n=64$ & $n=128$ & $n=256$ & $n=512$ \\
			\midrule
			\multirow{5}{*}{PCG}
			& 2  & 7   & 11 & 17 & 25 & 37  & 52  \\
			& 4  & 11  & 14 & 24 & 33 & 49  & 70  \\
			& 8  & 13  & 17 & 28 & 42 & 60  & 87  \\
			& 16 & nac & 25 & 38 & 54 & 77  & 110 \\
			& 32 & nac & 25 & 51 & 74 & 105 & 149 \\
			\midrule
			\multirow{5}{*}{PGMRES}
			& 2  & 7   & 11 & 17 & 25 & 37  & 52  \\
			& 4  & 11  & 14 & 24 & 33 & 49  & 70  \\
			& 8  & 13  & 17 & 28 & 42 & 61  & 87  \\
			& 16 & nac & 25 & 36 & 53 & 77  & 110 \\
			& 32 & nac & 25 & 50 & 72 & 104 & 147 \\
			\bottomrule
	\end{tabular}}
	\caption{{Iterations of PCG and PGMRES with $P_{\mathrm{BAS},n}^{(\nu)}$ for
			$K_n^{1}$, $p=2$, $o=20$. nac: not admissible.}}
	\label{table 2d_IgA 1}
\end{table}

\begin{table}[H]
	\centering
	\resizebox{0.8\textwidth}{!}{%
		\begin{tabular}{llcccccc}
			\toprule
			Method & $\nu$ & $n=16$ & $n=32$ & $n=64$ & $n=128$ & $n=256$ & $n=512$ \\
			\midrule
			\multirow{5}{*}{PGMRES}
			& 2  & 4   & 7  & 11 & 15 & 19 & 27 \\
			& 4  & 6   & 9  & 15 & 21 & 30 & 42 \\
			& 8  & 7   & 13 & 19 & 27 & 38 & 53 \\
			& 16 & nac & 19 & 29 & 37 & 51 & 71 \\
			& 32 & nac & 21 & 44 & 57 & 73 & 98 \\
			\bottomrule
	\end{tabular}}
	\caption{{Iterations of PGMRES with $P_{\mathrm{BMS},n}^{(\nu)}$ for $K_n^{1}$,
			$p=2$, $o=20$. nac: not admissible.}}
	\label{table 2d_IgA 2}
\end{table}

\begin{table}[H]
	\centering
	\resizebox{0.8\textwidth}{!}{%
		\begin{tabular}{llcccccc}
			\toprule
			Method & $\nu$ & $n=16$ & $n=32$ & $n=64$ & $n=128$ & $n=256$ & $n=512$ \\
			\midrule
			\multirow{5}{*}{PGMRES}
			& 2  & 6   & 10 & 16 & 24 & 36  & 52  \\
			& 4  & 8   & 14 & 23 & 33 & 49  & 70  \\
			& 8  & 11  & 17 & 28 & 42 & 60  & 87  \\
			& 16 & nac & 24 & 36 & 53 & 77  & 109 \\
			& 32 & nac & 31 & 55 & 72 & 104 & 147 \\
			\bottomrule
	\end{tabular}}
	\caption{{Iterations of PGMRES with $P_{\mathrm{BRAS},n}^{(\nu)}$ for $K_n^{1}$,
			$p=2$, $o=20$. nac: not admissible.}}
	\label{table 2d_IgA 3}
\end{table}

\begin{table}[H]
	\centering
	\resizebox{0.8\textwidth}{!}{%
		\begin{tabular}{llcccccc}
			\toprule
			Method & $\nu$ & $n=16$ & $n=32$ & $n=64$ & $n=128$ & $n=256$ & $n=512$ \\
			\midrule
			\multirow{5}{*}{PGMRES}
			& 2  & 5   & 7  & 11 & 15 & 19 & 27 \\
			& 4  & 6   & 9  & 16 & 21 & 30 & 42 \\
			& 8  & 10  & 13 & 20 & 27 & 38 & 53 \\
			& 16 & nac & 23 & 29 & 37 & 51 & 71 \\
			& 32 & nac & 27 & 50 & 57 & 73 & 98 \\
			\bottomrule
	\end{tabular}}
	\caption{{Iterations of PGMRES with $P_{\mathrm{BRMS},n}^{(\nu)}$ for $K_n^{1}$,
			$p=2$, $o=20$. nac: not admissible.}}
	\label{table 2d_IgA 4}
\end{table}

\begin{table}[H]
	\centering
	\resizebox{0.8\textwidth}{!}{%
		\begin{tabular}{llcccccc}
			\toprule
			Method & $\nu$ & $n=16$ & $n=32$ & $n=64$ & $n=128$ & $n=256$ & $n=512$ \\
			\midrule
			\multirow{5}{*}{PGMRES}
			& 2  & 6   & 10 & 16 & 24 & 36  & 52  \\
			& 4  & 8   & 14 & 23 & 33 & 49  & 70  \\
			& 8  & 9   & 17 & 28 & 42 & 60  & 87  \\
			& 16 & nac & 23 & 36 & 53 & 77  & 109 \\
			& 32 & nac & 27 & 54 & 72 & 104 & 147 \\
			\bottomrule
	\end{tabular}}
	\caption{{Iterations of PGMRES with $P_{\mathrm{BNRAS},n}^{(\nu)}$ for
			$K_n^{1}$, $p=2$, $o=20$. nac: not admissible.}}
	\label{table 2d_IgA 5}
\end{table}

\begin{table}[H]
	\centering
	\resizebox{0.8\textwidth}{!}{%
		\begin{tabular}{llcccccc}
			\toprule
			Method & $\nu$ & $n=16$ & $n=32$ & $n=64$ & $n=128$ & $n=256$ & $n=512$ \\
			\midrule
			\multirow{5}{*}{PCG}
			& 2  & 8   & 13 & 19 & 27 & 42  & 62  \\
			& 4  & 11  & 16 & 26 & 39 & 58  & 85  \\
			& 8  & 13  & 22 & 33 & 49 & 69  & 108 \\
			& 16 & nac & 32 & 45 & 65 & 94  & 127 \\
			& 32 & nac & 33 & 69 & 90 & 131 & 189 \\
			\midrule
			\multirow{5}{*}{PGMRES}
			& 2  & 8   & 13 & 19 & 27 & 42  & 62  \\
			& 4  & 11  & 16 & 26 & 39 & 58  & 86  \\
			& 8  & 13  & 22 & 32 & 49 & 67  & 105 \\
			& 16 & nac & 32 & 44 & 64 & 93  & 124 \\
			& 32 & nac & 33 & 67 & 89 & 127 & 170 \\
			\bottomrule
	\end{tabular}}
	\caption{{Iterations of PCG and PGMRES with $P_{\mathrm{BAS},n}^{(\nu)}$ for
			$K_n^{1+x_1+x_2}$, $p=3$, $o=20$. nac: not admissible.}}
	\label{table 2d_IgA 6}
\end{table}

\begin{table}[H]
	\centering
	\resizebox{0.8\textwidth}{!}{%
		\begin{tabular}{llcccccc}
			\toprule
			Method & $\nu$ & $n=16$ & $n=32$ & $n=64$ & $n=128$ & $n=256$ & $n=512$ \\
			\midrule
			\multirow{5}{*}{PGMRES}
			& 2  & 4   & 7  & 10 & 14 & 22 & 32 \\
			& 4  & 6   & 10 & 14 & 21 & 30 & 44 \\
			& 8  & 7   & 13 & 18 & 26 & 38 & 56 \\
			& 16 & nac & 20 & 27 & 36 & 51 & 72 \\
			& 32 & nac & 22 & 43 & 55 & 72 & 99 \\
			\bottomrule
	\end{tabular}}
	\caption{{Iterations of PGMRES with $P_{\mathrm{BMS},n}^{(\nu)}$ for
			$K_n^{1+x_1+x_2}$, $p=3$, $o=20$. nac: not admissible.}}
	\label{table 2d_IgA 7}
\end{table}

\begin{table}[H]
	\centering
	\resizebox{0.8\textwidth}{!}{%
		\begin{tabular}{llcccccc}
			\toprule
			Method & $\nu$ & $n=16$ & $n=32$ & $n=64$ & $n=128$ & $n=256$ & $n=512$ \\
			\midrule
			\multirow{5}{*}{PGMRES}
			& 2  & 8   & 12 & 19 & 27 & 42  & 62  \\
			& 4  & 9   & 16 & 26 & 39 & 58  & 86  \\
			& 8  & 12  & 21 & 32 & 48 & 67  & 105 \\
			& 16 & nac & 29 & 44 & 64 & 93  & 124 \\
			& 32 & nac & 38 & 64 & 88 & 127 & 170 \\
			\bottomrule
	\end{tabular}}
	\caption{{Iterations of PGMRES with $P_{\mathrm{BRAS},n}^{(\nu)}$ for
			$K_n^{1+x_1+x_2}$, $p=3$, $o=20$. nac: not admissible.}}
	\label{table 2d_IgA 8}
\end{table}

\begin{table}[H]
	\centering
	\resizebox{0.8\textwidth}{!}{%
		\begin{tabular}{llcccccc}
			\toprule
			Method & $\nu$ & $n=16$ & $n=32$ & $n=64$ & $n=128$ & $n=256$ & $n=512$ \\
			\midrule
			\multirow{5}{*}{PGMRES}
			& 2  & 5   & 7  & 10 & 14 & 22 & 32 \\
			& 4  & 6   & 10 & 14 & 21 & 30 & 44 \\
			& 8  & 10  & 13 & 18 & 26 & 38 & 56 \\
			& 16 & nac & 22 & 27 & 36 & 51 & 72 \\
			& 32 & nac & 29 & 47 & 55 & 72 & 99 \\
			\bottomrule
	\end{tabular}}
	\caption{{Iterations of PGMRES with $P_{\mathrm{BRMS},n}^{(\nu)}$ for
			$K_n^{1+x_1+x_2}$, $p=3$, $o=20$. nac: not admissible.}}
	\label{table 2d_IgA 9}
\end{table}

\begin{table}[H]
	\centering
	\resizebox{0.8\textwidth}{!}{%
		\begin{tabular}{llcccccc}
			\toprule
			Method & $\nu$ & $n=16$ & $n=32$ & $n=64$ & $n=128$ & $n=256$ & $n=512$ \\
			\midrule
			\multirow{5}{*}{PGMRES}
			& 2  & 7   & 12 & 19 & 26 & 42  & 62  \\
			& 4  & 9   & 16 & 26 & 39 & 58  & 86  \\
			& 8  & 11  & 21 & 32 & 48 & 67  & 105 \\
			& 16 & nac & 28 & 44 & 64 & 93  & 124 \\
			& 32 & nac & 33 & 62 & 88 & 127 & 170 \\
			\bottomrule
	\end{tabular}}
	\caption{{Iterations of PGMRES with $P_{\mathrm{BNRAS},n}^{(\nu)}$ for
			$K_n^{1+x_1+x_2}$, $p=3$, $o=20$. nac: not admissible.}}
	\label{table 2d_IgA 10}
\end{table}

\section{Conclusions and perspectives}\label{sec7:end}

Our main results establish that for any GLT sequence \(\{A_n\}_n \sim_{\mathrm{GLT}} \kappa\), any block additive or multiplicative preconditioned sequence, with or without overlap, \(\{P_n^{-1} A_n\}_n\) forms a GLT sequence with symbol \(1\), provided that the number of blocks \(\nu\) remains fixed independently of \(n\). This provides a unified theoretical justification for the effectiveness of Schwarz-type preconditioners in the GLT framework.

Beside the new proposals to be investigated in the light of the guiding procedure in Section \ref{subsec5:New Block Schwarz}, these results open several avenues for future research.
\begin{itemize}
	\item First, it is important to extend these theorems to the multidimensional case for general domains and graded meshes, where the underlying GLT sequences correspond to higher-dimensional discretizations of partial differential operators.
	\item Second, the behavior of optimized Schwarz methods \cite{GanderLoiselSzyld2012} in the GLT setting remains to be investigated, particularly regarding how the choice of optimized transmission conditions affects the spectral properties of the preconditioned matrix-sequences.
	\item Third, understanding the continuous-level counterpart of these results, i.e., the link between GLT symbols and the associated continuous operators, could provide deeper insights into the convergence and efficiency of domain decomposition methods.
	\item Fourth, the present work has a lot of relations with the open problems concerning the blocking idea as proposed and studied in \cite{JNUN - rational,JNUN - irrational,blocking first,blocking num,physical DD}; for future steps see in particular the Research Project 8 in \cite{visionary} and references therein.
	\item Finally, in the context of IgA, where parametrization introduces additional structure and coupling in the system matrices \cite{Laayouni}, it is crucial to examine how these preconditioners behave and whether GLT-based spectral predictions remain valid.
\end{itemize}
Addressing the questions listed above will broaden the applicability of GLT-based analysis to a wider class of preconditioning strategies and discretization methods.



\section*{Conflict of interest}
The authors declare no potential conflict of interests.




\begin{thebibliography}{99}
	
	\bibitem{JNUN - rational} A.~Adriani, I.~Furci, C.~Garoni, S.~Serra-Capizzano.
	\newblock Spectral and singular value distribution of sequences of block matrices with rectangular Toeplitz blocks. Part I: Asymptotically rational block size ratios.
	\newblock {\em Journal of Numerical Mathematics}, in press.
	
	\bibitem{JNUN - irrational} A.~Adriani, C.~Garoni, S.~Serra-Capizzano.
	\newblock Spectral and singular value distribution of sequences of block matrices with rectangular Toeplitz blocks. Part II: Asymptotically irrational block size ratios.
	\newblock {\em Journal of Numerical Mathematics}, in press.
	
	\bibitem{gacs}
	{A. Adriani, A.J.A. Schiavoni-Piazza, S. Serra-Capizzano, C. Tablino-Possio.}
	\newblock {Revisiting the notion of approximating class of sequences for handling approximated PDEs on moving or unbounded domains}.
	\newblock {\em Electronic Transactions on Numerical Analysis,} {63}:424--451, 2025.
	
	\bibitem{blocking num} N.~Barakitis, M.~Donatelli, S.~Ferri, V.~Loi, S. Serra-Capizzano, R.~L.~Sormani.
	\newblock Blocking structures, approximation, and preconditioning.
	\newblock {\em Numerical Algorithms}, 100(4):1893--1927, 2025.
	
	\bibitem{blocking first} N.~Barakitis, P.~Ferrari, I.~Furci, S.~Serra-Capizzano.
	\newblock An extradimensional approach for distributional results: the case of 2$\times$2 block Toeplitz structures.
	\newblock {\em Mathematical modeling with modern applications}, 61--78, Springer Proceedings in Mathematics \& Statistics, 497, Springer, Cham, 2025.
	
	\bibitem{barbarino2022systematic}
	G.~Barbarino.
	\newblock A systematic approach to reduced GLT.
	\newblock {\em BIT Numerical Mathematics}, 62(3):681--743, 2022.
	
	\bibitem{Barbarino2022}
	G. Barbarino, C. Garoni, M. Mazza, S. Serra-Capizzano.
	\newblock Rectangular GLT sequences.
	\newblock {\em Electronic Transactions on Numerical Analysis}, 55:585--617, 2022.
	
	\bibitem{Barbarino2020}
	G. Barbarino, C. Garoni, S. Serra-Capizzano.
	\newblock Block generalized locally Toeplitz sequences: theory and applications in the unidimensional case.
	\newblock {\em Electronic Transactions on Numerical Analysis}, 53:28--112, 2020.
	
	\bibitem{Barbarino2020-bis}
	G. Barbarino, C. Garoni, S. Serra-Capizzano.
	\newblock Block generalized locally Toeplitz sequences: theory and applications in the multidimensional case.
	\newblock {\em Electronic Transactions on Numerical Analysis}, 53:113--{216}, 2020.
	
	\bibitem{G.Barbarino}
	G.Barbarino, S. Serra-Capizzano.
	\newblock Non-Hermitian perturbations of Hermitian matrix-sequences and applications to the spectral analysis of the numerical approximation of partial differential equations.
	\newblock {\em Numerical Linear Algebra with Applications}, 27:e2286, 2020.
	
	\bibitem{superlinear-potential1} B. Beckermann, A.B.J. Kuijlaars.
	\newblock Superlinear convergence of conjugate gradients.
	\newblock {\em SIAM Journal on Numerical Analysis}, 39:300--329, 2001.
	
	\bibitem{graded meshes on nonrect} B. Beckermann, S. Serra-Capizzano.
	\newblock On the asymptotic spectrum of finite element matrix sequences.
	\newblock {\em SIAM Journal on Numerical Analysis}, 45:746--769, 2007.
	
	\bibitem{Beirao2012} {
		L.~Beir\~ao da Veiga, D.~Cho, L.~F.~Pavarino, S.~Scacchi.
		\newblock Overlapping Schwarz methods for isogeometric analysis.
		\newblock {\em SIAM Journal on Numerical Analysis}, 50(3):1394--1416, 2012.}
	
	\bibitem{physical DD}
	P. Benedusi, P. Ferrari, M.E. Rognes, S. Serra-Capizzano.
	\newblock Modeling excitable cells with the EMI equations: spectral analysis and iterative solution strategy.
	\newblock {\em Journal of Scientific Computing}, 98(3):paper58, 23 pp., 2024.
	
	\bibitem{Benzi2001}
	M. Benzi, A. Frommer, R. Nabben, D.B. Szyld.
	\newblock Algebraic theory of multiplicative Schwarz methods.
	\newblock {\em Numerische Mathematik}, 89:605--639, 2001.
	
	\bibitem{bhatia} R. Bhatia.
	\newblock {\em Matrix analysis}.
	\newblock vol. 169 of Graduate Texts in Mathematics, Springer-Verlag, New York, 1997.
	
	\bibitem{bianchi2021spectral}
	D.~Bianchi.
	\newblock Analysis of the spectral symbol associated to discretization schemes of linear self-adjoint differential operators.
	\newblock {\em Calcolo}, 58:paper38, 2021.
	
	\bibitem{BianchiSerraCapizzano2018}
	D. Bianchi, S. Serra-Capizzano.
	\newblock Spectral analysis of finite-dimensional approximations of 1D waves in non-uniform grids.
	\newblock {\em Calcolo}, 55:paper47, 2018.
	
	\bibitem{BG-book}
	A. B{\"o}ttcher, S.M. Grudsky.
	\newblock {\em Toeplitz Matrices, Asymptotic Linear Algebra, and Functional Analysis}.
	\newblock Birkh{\"a}user Verlag, Basel, 2000.
	
	\bibitem{Buffa2017}
	A.~Buffa, H.~Harbrecht, A.~Kunoth, G.~Sangalli.
	\newblock BPX-preconditioning for isogeometric analysis.
	\newblock {\em Computer Methods in Applied Mechanics and Engineering},
	305:231--244, 2017.
	
	\bibitem{CaiSarkis1999}
	X.-C.~Cai, M.~Sarkis.
	\newblock A restricted additive Schwarz preconditioner for general sparse systems.
	\newblock {\em SIAM Journal on Scientific Computing}, 21(2):792--797, 1999.
	
	\bibitem{Collieretall}
	N.~Collier, L.~Dalcin, D.~Pardo, V.~Calo.
	\newblock The cost of continuity: performance of iterative solvers on isogeometric finite elements.
	\newblock {\em SIAM Journal on Scientific Computing}, 35(2):A767--A784, 2013.
	
	\bibitem{CHB2009} {
		J.~A.~Cottrell, T.~J.~R.~Hughes, Y.~Bazilevs.
		\newblock {\em Isogeometric Analysis: Toward Integration of CAD and FEA}.
		\newblock John Wiley \& Sons, Chichester, 2009.}
	
	\bibitem{Donatelli2017}
	M. Donatelli, C. Garoni, C. Manni, S. Serra-Capizzano, H. Speleers.
	\newblock Symbol-Based Multigrid Methods for Galerkin B-Spline Isogeometric Analysis.
	\newblock {\em SIAM Journal on Numerical Analysis}, 55(1):31--62, 2017.
	
	\bibitem{doro} A.~Dorostkar, M.~Neytcheva, S.~Serra-Capizzano.
	\newblock Spectral analysis of coupled PDEs and of their Schur complements via generalized locally Toeplitz sequences in 2D.
	\newblock {\em Computer Methods in Applied Mechanics and Engineering}, 309:74--105, 2016.
	
	\bibitem{dumbser} M. Dumbser, F. Fambri, I.Furci,  M.Mazza, S. Serra-Capizzano, M. Tavelli.
	\newblock Staggered discontinuous Galerkin methods for the incompressible Navier-Stokes equations: spectral analysis and computational results.
	\newblock {\em Numerical Linear Algebra with Applications}, 25(5):e2151, 2018.
	
	\bibitem{GanderRas}
	E. Efstathiou, M.J. Gander.
	\newblock Why restricted additive Schwarz converges faster than additive Schwarz.
	\newblock {\em BIT Numerical Mathematics}, 43(5):945--959, 2003.
	
	\bibitem{frommer_nabben_szyld_2008} A. Frommer, R. Nabben, and D. B. Szyld.
	\newblock Convergence of stationary iterative methods for Hermitian semidefinite linear systems and applications to Schwarz methods.
	\newblock \textit{SIAM Journal on Matrix Analysis and Applications}, 30(2):925--938, 2008.
	
	\bibitem{Frommer1999}
	A. Frommer, D.B. Szyld.
	\newblock Weighted max norms, splittings, and overlapping additive Schwarz iterations.
	\newblock {\em Numerische Mathematik}, 83:259--278, 1999.
	
	\bibitem{frommer2001algebraic}
	A. Frommer, D.B. Szyld.
	\newblock An algebraic convergence theory for restricted additive Schwarz Methods using weighted max norms.
	\newblock {\em SIAM Journal on Numerical Analysis}, 39(2):463--479, 2001.
	
	\bibitem{GanderLoiselSzyld2012}
	M.J. Gander, S. Loisel, D.B. Szyld.
	\newblock An optimal block iterative method and preconditioner for banded matrices.
	\newblock {\em SIAM Journal on Matrix Analysis and Applications}, 33(2):653--680, 2012.
	
	\bibitem{garoni2025introduction}
	C. Garoni.
	\newblock Introduction to the theory of generalized locally Toeplitz sequences and its applications.
	\newblock {\em Mathematical Notes (in press);  arXiv:2506.02151}, 2025.
	
	\bibitem{GMPSS2014} {
		C.~Garoni, C.~Manni, F.~Pelosi, S.~Serra-Capizzano, H.~Speleers.
		\newblock On the spectrum of stiffness matrices arising from isogeometric analysis.
		\newblock {\em Numerische Mathematik}, 127(4):751--799, 2014.}
	
	\bibitem{GMSSS2017} {
		C.~Garoni, C.~Manni, S.~Serra-Capizzano, D.~Sesana, H.~Speleers.
		\newblock Spectral analysis and spectral symbol of matrices in isogeometric Galerkin methods.
		\newblock {\em Mathematics of Computation}, 86(305):1343--1373, 2017.}
	
	
	{
		\bibitem{GRS2026}
		C.~Garoni, A.~Rifqui, S.~Serra-Capizzano.
		Analysis of Block Jacobi/Gauss--Seidel and additive/multiplicative Schwarz preconditioning through the theory of GLT sequences, with applications to domain decomposition discretizations.
		arXiv:2608.15183, 2026.}
	
	\bibitem{garoni2017generalized}
	C.~Garoni, S.~Serra-Capizzano.
	\newblock {\em Generalized locally Toeplitz sequences: theory and applications. Volume 1.}
	\newblock  Springer, Cham, 2017. DOI: 10.1007/978-3-319-53679-8.
	
	\bibitem{garoni2018generalized}
	C.~Garoni, S.~Serra-Capizzano.
	\newblock {\em Generalized locally Toeplitz sequences: theory and applications. Volume 2.}
	\newblock Springer, Cham, 2018. DOI: 10.1007/978-3-030-02233-4.
	
	\bibitem{glt-tutorial}
	C. Garoni, S. Serra-Capizzano.
	\newblock \emph{Generalized locally Toeplitz sequences: a spectral analysis tool for discretized differential equations}.
	\newblock Splines and PDEs: from approximation theory to numerical linear algebra, 161--236, Lecture Notes in Mathematics, 2219, Fondazione CIME / CIME Foundation Subseries, Springer, Cham, 2018.
	
	\bibitem{garoni2019multilevel}
	C.~Garoni, S.~Serra-Capizzano.
	\newblock Multilevel generalized locally Toeplitz sequences: an overview.
	\newblock {\em AIP Conference Proceedings}, 2116:020003, 2019.
	
	\bibitem{GLH}
	C. Garoni, S. Serra-Capizzano.
	\newblock \emph{Block Jacobi/Gauss--Seidel preconditioning for GLT sequences, and GLH sequences}.
	\newblock Submitted, 2025.
	
	\bibitem{GSS}
	C. Garoni, S. Serra-Capizzano, D. Sesana.
	\newblock \emph{Spectral analysis and spectral symbol of $d$-variate $Q_p$ Lagrangian FEM stiffness matrices}.
	\newblock {\em SIAM Journal on Matrix Analysis and Applications}, 36(3):1100--1128, 2015.
	
	\bibitem{tom}
	C.~Garoni, H.~Speleers, S-E.~Ekstr{\"o}m, A.~Reali, S.~Serra-Capizzano, and T.~J.~R.~Hughes.
	\newblock Symbol-based analysis of finite element and isogeometric B-spline discretizations of eigenvalue problems: exposition and review.
	\newblock \emph{Archives of Computational Methods in Engineering}, 26(5):1639--1690, 2019, DOI 10.1007/s11831-018-9295-y.
	
	\bibitem{Golub2013}
	G.~H. Golub, C.~F. Van Loan.
	\newblock {\em Matrix Computations, 4th edition.}
	\newblock Johns Hopkins University Press, Baltimore, 2013.
	
	\bibitem{Griebel1995}
	M. Griebel, P. Oswald.
	\newblock On the abstract theory of additive and multiplicative Schwarz algorithms.
	\newblock {\em Numerische Mathematik}, 70:163--180, 1995.
	
	\bibitem{Higham2008}
	N.J. Higham.
	\newblock {\em Functions of Matrices: Theory and Computation}.
	\newblock SIAM, Philadelphia, 2008.
	
	\bibitem{Takacs2015}
	C. Hofreither, S. Takacs.
	\newblock Robust multigrid for isogeometric analysis based on stable splittings of spline spaces.
	\newblock {\em SIAM Journal on Numerical Analysis}, 55(4):2004--2024, 2017.
	
	\bibitem{hughes2005}
	T.J.R. Hughes, J.A. Cottrell, Y. Bazilevs.
	\newblock Isogeometric analysis: CAD, finite elements, NURBS, exact geometry and mesh refinement.
	\newblock {\em Computer Methods in Applied Mechanics and Engineering}, 194:4135--4195, 2005.
	
	\bibitem{superlinear-potential2} A.B.J. Kuijlaars.
	\newblock Convergence analysis of Krylov subspace iterations with methods from potential theory.
	\newblock {\em SIAM Review}, 48: 3--40, 2006.
	
	\bibitem{Laayouni}
	L. Laayouni, A. Ratnani, A. Rifqui.
	\newblock Optimized Schwarz Methods for Isogeometric Analysis.
	\newblock In {\em Domain Decomposition Methods in Science and Engineering XXVII}, pp. 335--342, Springer Nature Switzerland, Cham, 2024.
	
	\bibitem{Mathew2008}
	T. Mathew.
	\newblock {\em Domain Decomposition Methods for the Numerical Solution of Partial Differential Equations}.
	\newblock Lecture Notes in Computational Science and Engineering, 61, 2008.
	
	\bibitem{glt-ratnani} M. Mazza, A. Ratnani, S. Serra-Capizzano.
	\newblock Spectral analysis and spectral symbol for the 2D curl-curl (stabilized) operator with applications to the related iterative solutions.
	\newblock \textit{Mathematics of Computation}, 88(317):1155--1188, 2019.
	
	\bibitem{nabben2002convergence}
	R. Nabben, D.B. Szyld,
	\newblock Convergence Theory of Restricted Multiplicative Schwarz Methods.
	\newblock {\em SIAM Journal on Numerical Analysis}, 40(6):2318--2336, 2002.
	
	\bibitem{nabben_szyld_2007} R. Nabben, D.B. Szyld.
	\newblock Schwarz iterations for symmetric positive semidefinite problems.
	\newblock \textit{SIAM Journal on Matrix Analysis and Applications}, 29(1):98--116, 2007.
	
	\bibitem{quarteroni1999domain}
	A. Quarteroni, A. Valli.
	\newblock {\em Domain Decomposition Methods}.
	\newblock Clarendon Press, Oxford, 1999.
	
	\bibitem{RymaNLAA}
	R. Rahla, S. Serra-Capizzano, C. Tablino-Possio.
	\newblock \emph{Spectral analysis of $P_k$ finite element matrices in the case of Friedrichs-Keller triangulations via generalized locally Toeplitz technology}.
	\newblock {\em Numerical Linear Algebra with Applications}, 27(4):e2302, 2020.
	
	\bibitem{twin}
	A. Rifqui, A. Ratnani, S. Serra-Capizzano.
	\newblock \emph{Block Schwarz methods and preconditioning strategies using Generalized locally Toeplitz tools - part I: analysis of the preconditioners and numerical validation}.
	\newblock {\em Bolet\'in de la Sociedad Matemática Mexicana}, 32(4):154, 2026.
	
	\bibitem{Sangalli2016}
	G. Sangalli, M. Tani.
	\newblock Isogeometric Preconditioners Based on Fast Solvers for the Sylvester Equation.
	\newblock {\em SIAM Journal on Scientific Computing}, 38:A3644--A3671, 2016.
	
	\bibitem{acs} S. Serra-Capizzano.
	\newblock Distribution results on the algebra generated by Toeplitz sequences: a finite-dimensional approach.
	\newblock {\em Linear Algebra and its Applications}, 328(1-3):121--130, 2001.
	
	\bibitem{SerraCapizzano2003}
	S. Serra-Capizzano.
	\newblock Generalized locally Toeplitz sequences: spectral analysis and applications to discretized partial differential equations.
	\newblock {\em Linear Algebra and its Applications}, 366:371--402, 2003.
	
	\bibitem{SerraCapizzano2006}
	S. Serra-Capizzano.
	\newblock The GLT class as generalized Fourier analysis and applications.
	\newblock {\em Linear Algebra and its Applications}, 419:180--233, 2006.
	
	\bibitem{visionary} S. Serra-Capizzano.
	\newblock Spectral theory of matrix-sequences: perspectives of the GLT analysis and beyond.
	\newblock Proceedings of Numerical Analysis and Applications to Data Science-N2ADS 2025,
	Springer Proceedings on Mathematics and Statistics, in press.
	
	\bibitem{Smith1996}
	B.F. Smith, P.E. Bjorstad, W.D. Gropp.
	\newblock \emph{Domain Decomposition: Parallel Multilevel Methods for Elliptic Partial Differential Equations}.
	\newblock Cambridge University Press, Cambridge, UK, 1996.
	
	\bibitem{Tang1992}
	W.P. Tang.
	\newblock Generalized Schwarz splittings.
	\newblock {\em SIAM Journal on Scientific and Statistical Computing}, 13(2):573--595, 1992.
	
	\bibitem{Toselli2005}
	A. Toselli, O. Widlund.
	\newblock \emph{Domain Decomposition Methods -- Algorithms and Theory}.
	\newblock {\em Springer Series in Computational Mathematics}, 34, 2005.
	
\end{thebibliography}
\end{document}